\documentclass[11pt,reqno]{amsart}
\usepackage[T1]{fontenc}
\usepackage{lmodern,amsmath,amssymb}
\usepackage[expansion=false]{microtype}
\usepackage[letterpaper,margin=0.945in,headheight=14pt,headsep=16pt]{geometry}
\usepackage{array,tikz}
\usetikzlibrary{arrows.meta}
\definecolor{SGblue}{HTML}{1667DC}
\definecolor{SGred}{HTML}{E52640}
\definecolor{SGgreen}{HTML}{079456}
\definecolor{SGturq}{HTML}{00B8BC}
\definecolor{SGpink}{HTML}{E63894}
\definecolor{SGpurple}{HTML}{8344D8}
\definecolor{SGink}{HTML}{182B46}
\definecolor{SGguide}{HTML}{9BACC2}
\definecolor{citation}{HTML}{144FB5}
\tikzset{
  sg/.style={x=1cm,y=1cm,>=Stealth,line join=round,line cap=round,
     every node/.style={font=\small,text=SGink,inner sep=2pt}},
  sghead/.style={-{Stealth[length=5.1pt,width=4.4pt]}},
  sgguide/.style={SGguide,line width=.46pt},
  sgback/.style={line width=.55pt,dash pattern=on 2.2pt off 1.6pt},
  sghalo/.style={preaction={draw=white,line width=4.6pt}},
  sgn/.style={circle,minimum size=13.6pt,inner sep=.3pt,fill=SGred!93!black,
              draw=SGred!80!black,text=white,line width=.7pt},
  sgc/.style={sgn,fill=SGblue,draw=SGblue!85!black},
  sgd/.style={sgn,fill=SGturq!12,draw=SGturq!85!black,text=SGink},
  sgb/.style={sgn,fill=SGpurple!9,draw=SGpurple!80,text=SGink}
}
\usepackage[colorlinks=true,linkcolor=citation,citecolor=citation,urlcolor=citation,bookmarksnumbered=true]{hyperref}
\usepackage{bookmark}
\hypersetup{pdftitle={Absolutely Exotic Stein Domains and the Smooth Four-Dimensional Poincar\'e Conjecture},
pdfauthor={Selman Akbulut, Anar Akhmedov, and Eylem Zeliha Yildiz}}
\newtheorem{mainthm}{Theorem}

\newtheorem{theorem}{Theorem}[section]
\newtheorem{lemma}[theorem]{Lemma}
\newtheorem{prop}[theorem]{Proposition}
\newtheorem{cor}[theorem]{Corollary}
\theoremstyle{remark}
\newtheorem{remark}[theorem]{Remark}
\newcommand{\bd}{\partial}
\newcommand{\Int}{\operatorname{int}}
\newcommand{\id}{\mathrm{id}}
\newcommand{\Z}{\mathbb Z}
\newcommand{\D}{\mathcal D}
\newcommand{\Sph}{S^4}
\newcommand{\bs}{\mathbin{\natural}}
\newcommand{\ns}{\mathbin{\#}}
\newcommand{\copyof}[2]{#1^{\natural #2}}

\newcommand{\hyp}[2]{\href{#1}{\emph{#2}}}
\title[Stein domains and the smooth Poincar\'e conjecture]{Absolutely Exotic Stein Domains\\
and the Smooth Four-Dimensional Poincar\'e Conjecture}
\author[S. Akbulut]{Selman Akbulut}
\address{G\"okova Geometry Topology Institute, Akyaka, Ula, Mu\u gla, T\"urkiye}
\author[A. Akhmedov]{Anar Akhmedov}
\address{School of Mathematics, University of Minnesota, Minneapolis, Minnesota 55455, USA}
\curraddr{Department of Mathematics, Harvard University, Cambridge, Massachusetts 02138, USA}
\author[E. Z. Y{\i}ld{\i}z]{Eylem Zeliha Y{\i}ld{\i}z}
\address{G\"okova Geometry Topology Institute, Akyaka, Ula, Mu\u gla, T\"urkiye}
\date{December 13, 2026}
\begin{document}
\lefthyphenmin=3\relax
\righthyphenmin=3\relax

\begin{abstract}
Every smooth homotopy four-sphere can be obtained by cutting
$S^4$ along an integral homology three-sphere and regluing by a
free involution. We choose the two pieces to be $P$ and $-Q$,
where $P$ and $Q$ are homeomorphic contractible Stein domains
which are nondiffeomorphic in either orientation. More generally,
given $S^4=\Sigma_0,\Sigma_1,\ldots,\Sigma_{m-1}$, we realize
these spheres in the prescribed order by the powers of a generator
of a free $\Z/m$-action on the common boundary. The $m$ gluings
are inequivalent under diffeomorphisms of the two pieces, even
when every $\Sigma_k$ is standard. Under the geometric and
analytic hypotheses specified
for the construction of Alp\"oge-Claude, we can
prescribe exactly which powers give spheres admitting no metric of
nonnegative scalar curvature.

For a fixed gluing, we characterize a prescribed connected-sum
inverse by the exterior of a system of disks bounded by the dual
attaching link. In particular, the gluing is standard if and only
if the residual exterior admits a Stein structure compatible
with its orientation for some such disk system. We also embed
a fixed braided Stein domain smoothly in a pair of absolutely
exotic Mazur-type manifolds. Enlarging this domain by an invertible
homology cobordism gives homeomorphic complements which remain
nondiffeomorphic after forgetting the boundary markings.

We realize the marked torus filling by two surgeries on braided
tori in the standard four-sphere. Under the geometric and analytic hypotheses above, its
puncture is an exotic four-ball obtained also by regluing along
a homology sphere in the standard four-ball.
\end{abstract}
\maketitle

\section{Introduction}

Suppose $S^4=P\cup_M(-Q)$, where $P$ and $Q$ are contractible
Stein domains. If a diffeomorphism of $M$ extends over either
side, cutting along $M$ and regluing by this map gives back
$S^4$. What can we obtain if we vary the identification of the
two boundaries while keeping $P$ and $Q$ fixed?

We give $P$ and $Q$ their complex orientations. For an
orientation-preserving diffeomorphism
$g\colon\partial P\to\partial Q$ we write
\[
                     X_g(P,Q)=P\cup_g(-Q).
\]
By van Kampen's theorem, the Mayer-Vietoris sequence, and the
Hurewicz and Whitehead theorems, $X_g(P,Q)$ is a homotopy
four-sphere. We impose no condition on $g$ with respect to the
induced contact structures.

The first author and Matveyev \cite[Theorem~5]{AM} showed that,
given any smooth homotopy four-sphere $\Sigma$, one can choose
$P,Q$ so that two gluings yield $S^4$ and $\Sigma$. The first author
asked whether we could choose $P,Q$ to be \emph{absolutely
exotic} as in \cite{AY},
that is, homeomorphic but nondiffeomorphic in either orientation
even after we forget the boundary markings.

\bookmark[level=2,dest=mainthm.1]{Theorem A. Two gluings of an absolutely exotic pair}
\begin{mainthm}\label{thm:main}
For every oriented smooth homotopy four-sphere $\Sigma$ there are
absolutely exotic contractible Stein domains $P,Q$ and two
orientation-preserving boundary identifications $g_0,g_1$ such that
\[
              X_{g_0}(P,Q)\cong \Sph,\qquad
              X_{g_1}(P,Q)\cong \Sigma .
\]
\end{mainthm}

The pair can be chosen in advance for a whole finite list of spheres.

\bookmark[level=2,dest=mainthm.2]{Theorem B. Finite collections}
\begin{mainthm}\label{thm:list}
Given a finite collection of oriented smooth homotopy four-spheres,
there are infinitely many absolutely exotic pairs of compact
contractible Stein domains with pairwise nonhomeomorphic common
boundaries. Each pair realizes the entire collection and $\Sph$ by
varying only the boundary identification.
\end{mainthm}

Two boundary identifications $g,g'\colon\bd P\to\bd Q$ are
\emph{equivalent} if
\[
             g'=(\bd h_Q)\,g\,(\bd h_P)^{-1}
\]
for orientation-preserving self-diffeomorphisms $h_P,h_Q$ of the
respective fillings. Thus an equivalence class is a double coset
under the two groups of extendible boundary maps. Equivalent maps
give diffeomorphic closed manifolds. The converse can fail even
when all the closed manifolds are standard.

\bookmark[level=2,dest=mainthm.3]{Theorem C. A free cyclic action}
\begin{mainthm}\label{thm:cyclic}
Fix $m\ge2$ and choose oriented smooth homotopy four-spheres
$\Sigma_0=\Sph,\allowbreak\Sigma_1,\ldots,\Sigma_{m-1}$, allowing repetitions.
There are absolutely exotic contractible Stein domains $P,Q$,
orientation-preserving markings
$\alpha\colon\bd P\to M$, $\beta\colon\bd Q\to M$, and a free
orientation-preserving action of $\Z/m$ on $M$ with generator $f$ such that
\begin{equation}\label{eq:cyclic}
       X_{\beta^{-1}f^k\alpha}(P,Q)\cong\Sigma_{k\bmod m}
       \qquad(k\in\Z).
\end{equation}
The $m$ maps $g_k=\beta^{-1}f^k\alpha$, $0\le k<m$, represent
distinct double cosets. In particular, no nonidentity power of $f$
extends smoothly as a diffeomorphism over either filling in its
marking. There are infinitely many such pairs with pairwise
nonhomeomorphic common boundaries.
\end{mainthm}

For example, take $\Sigma_k=S^4$ for every $k$. We then obtain
$m$ smoothly inequivalent splittings of the standard sphere with
the same two pieces. The distinction comes from how the prime
summands of $\bd P$ meet those of $\bd Q$.

\bookmark[level=2,dest=theorem.1.1]{Corollary 1.1. The smooth four-dimensional Poincar\'e conjecture}
\begin{cor}\label{cor:poincare}
The smooth four-dimensional Poincar\'e conjecture is equivalent
to the following assertion. Whenever $S^4=P\cup_M(-Q)$, where
$P,Q$ are an absolutely exotic pair of contractible Stein domains,
regluing along $M$ by any free orientation-preserving involution
gives a manifold diffeomorphic to $S^4$.
\end{cor}
\begin{proof}
One implication follows since every such regluing is a homotopy
four-sphere. Conversely, let $\Sigma$ be any smooth homotopy
four-sphere and apply Theorem~\ref{thm:cyclic} to $(S^4,\Sigma)$ with $m=2$. The marking $\beta^{-1}\alpha$
gives $S^4$. Cutting along $M$ and regluing by the free involution
$f$ replaces this marking by $\beta^{-1}f\alpha$, giving $\Sigma$.
\end{proof}

Theorem~\ref{thm:cyclic} applies to any prescribed homotopy
spheres. For the next application we use the marked torus filling
$X_L$ of Alp\"oge-Claude \cite{AC}. We verify its homotopy type in
Lemma~\ref{lem:XL-homotopy-sphere}. Under the hypotheses in
Table~\ref{tab:inputs}, the companion appendix
\cite[Proposition~B.7]{AAYAnalyticAppendix} gives the
scalar curvature obstruction. Neither the conclusion of
\cite[Corollary~26.2]{AC} nor the exoticity of $X_L$ is assumed.
We read $k$ modulo $m$.

\bookmark[level=2,dest=mainthm.4]{Theorem D. The scalar curvature obstruction}
\begin{mainthm}\label{thm:scalar}
Assume the geometric and analytic hypotheses \textup{(H1)-(H5)}
of \cite{AAYAnalyticAppendix}, summarized in Table~\ref{tab:inputs}.
Fix the thresholds of Proposition~\ref{prop:test} as in the
proof below and one marked datum of Lemma~\ref{lem:neck} for
sufficiently large $L$. Write $X_L$ for this filling.
Let $m\ge2$ and let $J$ be a nonempty
subset of $(\Z/m)\setminus\{0\}$. There are infinitely many pairs
as in Theorem~\ref{thm:cyclic}, with pairwise nonhomeomorphic
common boundaries, for which
\[
  X_{\beta^{-1} f^k\alpha}(P,Q)\cong
     \begin{cases}
        S^4,& k\notin J,\\
        X_L,& k\in J .
     \end{cases}
\]
Here $X_L$ is a smooth homotopy four-sphere admitting no metric of
nonnegative scalar curvature. In particular it is homeomorphic
and not diffeomorphic to $S^4$. The maps $g_k$ remain pairwise
inequivalent for every choice of $J$.
\end{mainthm}

For instance, let $m=4$ and $J=\{1,3\}$. Translation by two
preserves the entire list of closed manifolds. Nevertheless,
$f^2$ extends over neither side. The same conclusion holds for
the constant list by Theorem~\ref{thm:cyclic}, independently of
\textup{(H1)-(H5)}.

The braided surface bundle $\mathcal E=\mathcal E_1$ of
\cite[\S5]{AAPY} leads to a separate, unconditional result.
Its fiber is a four-holed sphere and its base is a pair of pants.
One monodromy is the full twist of \cite[Lemma~5.1]{AkStein}.
By \cite[Proposition~5.2]{AAPY}, $\mathcal E$ is an aspherical Stein
domain which embeds smoothly in $B^4$, with
\[
 H_1(\mathcal E;\Z)\cong\Z^4,\qquad H_2(\mathcal E;\Z)\cong\Z^5 .
\]
We place a marked copy in a ball in the common cobordism of the
Akbulut-Y{\i}ld{\i}z pair. A homeomorphism between the two Mazur-type
manifolds fixes this ball pointwise
(Corollary~\ref{cor:commonbraid}). To distinguish the complements
without specifying their boundary maps, we enlarge $\mathcal E$
by an invertible homology cobordism. The new boundary is chiral
and has first homology $\Z^9$. The complements of the enlarged
domain are homeomorphic but admit no diffeomorphism in either
orientation (Theorem~\ref{thm:rigidified-complements}).

The same ball construction embeds $\mathcal E$ smoothly in each
of the pairs $P,Q$ in Theorem~\ref{thm:cyclic}. We make no assertion that these embeddings are Stein,
that they recover a distinguished subdomain of $X_L$, or that
the unmarked complements of $\mathcal E$ itself are exotic.

We next ask how much of $-Q$ we can attach to $P$ inside $S^4$
with a prescribed marking $g$. For this question we need no
Stein structure. Let $P,Q$ be compact oriented contractible smooth
four-manifolds and let
$g\colon\bd P\to\bd Q$ be an orientation-preserving
diffeomorphism. All codimension-zero embeddings into $S^4$
occurring in this criterion and its corollaries are understood to
preserve orientation. Suppose $Q$ is built from a single zero-handle
by attaching one- and two-handles. Turning $-Q$ upside down,
we obtain a framed attaching link $\Lambda\subset\bd Q$ for its
dual two-handles. Put $\Lambda_g=g^{-1}\Lambda$ and
$\Sigma=X_g(P,Q)$. For an embedding $i\colon P\hookrightarrow S^4$
let $E_i=S^4\setminus\Int i(P)$. By a \emph{coordinate puncture}
we mean the complement of the interior of a smoothly parametrized
closed ball.

Let $\ell$ be the number of one-handles of $Q$. Contractibility shows
that $Q$ has the same number of two-handles. Put
\[
                 H_\ell=\copyof{(S^1\times B^3)}{\ell},
                 \qquad H_0=B^4.
\]
For an embedding $i\colon P\hookrightarrow S^4$ and a correctly framed
system $\Delta$ of disjoint properly embedded smooth disks in $E_i$ bounded by
$i(\Lambda_g)$, let
\[
 D(i,\Delta)=i(P)\cup\nu(\Delta),\qquad
 R(i,\Delta)=\overline{S^4\setminus\Int D(i,\Delta)}.
\]
Thus $D(i,\Delta)$ is a copy of $P$ with the dual two-handles
attached. The next theorem strengthens the usual trace-embedding
criterion by retaining the complementary manifold and hence a
prescribed connected-sum inverse. We write
$T^\circ=T\setminus\Int B^4$.

\bookmark[level=2,dest=mainthm.5]{Theorem E. Prescribed inverses and residual exteriors}
\begin{mainthm}\label{thm:disk}
For every oriented smooth homotopy four-sphere $T$, the following are
equivalent:
\begin{enumerate}
\item $\Sigma\ns T\cong S^4$ by an orientation-preserving
diffeomorphism;
\item there are an embedding $i\colon P\hookrightarrow S^4$ and a
correctly framed disk system $\Delta$ for $i(\Lambda_g)$ such that
\[
              R(i,\Delta)\cong T^\circ\bs H_\ell
\]
by an orientation-preserving diffeomorphism.
\end{enumerate}
\end{mainthm}

Bruce Trace's embedding theorem applied to the dual handle
decomposition gives the corresponding existential criterion
\cite[Theorem~2]{Trace}; its interpretation in terms of units is the
compact form of Gompf's description of the invertible elements in the
connected-sum monoid of $S^4$-homeomorphs
\cite[\S2, especially the discussion preceding Theorem~2.3]{GompfActions}.
The additional content of
Theorem~\ref{thm:disk} is the marked residual identification for a
specified inverse $T$.

Allowing $T$ to vary recovers invertibility. Taking $T=S^4$ says that
$\Sigma$ is standard precisely when there is such a disk system whose
residual exterior is diffeomorphic to $H_\ell$.
Corollary~\ref{cor:residual} replaces this explicit diffeomorphism
requirement by the condition that the residual exterior admit an
orientation-compatible Stein structure. The multi-marking form in
Corollary~\ref{cor:multimarking} detects connected-sum relations among
the spheres produced by the cyclic construction.  None of these
criteria uses smooth Schoenflies or cancellation of connected
summands.

\medskip
Consider first the pair constructed by the first and third
authors in \cite{AY}. With the natural marking a concordance
exterior meets its reflection and the two form a product.
We prove in Section~\ref{sec:reflect} that this gluing and all
its twists supported in a collar of the separating torus give
$S^4$.

In proving Theorem~\ref{thm:main} we start with $\Sigma$. Write
$\langle F,G\rangle=F\cup_Y(-G)$ for fillings marked by $Y$.
We construct four contractible
Stein fillings of a homology sphere $Y$ for which
\[
 \langle N,C\rangle\cong\Sigma,\qquad
 \langle N,B\rangle\cong\langle D,B\rangle
                   \cong\langle D,C\rangle\cong S^4 .
\]
Now form the boundary connected sums $N\bs D$ and $B\bs C$.
Matching $N$ with $B$ and $D$ with $C$ gives $S^4\ns S^4$.
Interchanging the two summands on the right gives $\Sigma\ns S^4$
(Figure~\ref{fig:match}). More generally, we place $N$ and $C$
at positions $0$ and $j$ in corresponding orbits of length $m$ and put
copies of $D$ and $B$ in the remaining positions. Then $N$
meets $C$ precisely when the exponent of the rotation is $j$
modulo $m$ (Figure~\ref{fig:orbit}).

A tight simple cork gives the four smooth fillings
\cite[Theorem~1.16]{MS}. Three of them are differently labeled
copies of the same manifold. In correcting a Legendrian framing
on one filling by the method of Akbulut and Matveyev
\cite[\S\S2-4]{AM}, we attach the same cobordism to the other
three. Its double along the outgoing boundary is a product
relative to both ends. This
allows us to make all four fillings Stein without changing any
of the four gluings.

It remains to distinguish the two boundary sums. We enlarge
them by a pair of Mazur-type manifolds $U,V$ whose mixed gluing is
standard. Even if a diffeomorphism of the enlarged manifolds
matches the boundary summands, capping off the other summands
gives only
\[
                          U\cong V\ns T
\]
for some homotopy sphere $T$ (Lemma~\ref{lem:cap}). To avoid
any cancellation assumption, we attach a two-handle on each side
and exhibit a surface on the $V$ side whose genus is one less
than the Stein adjunction bound on the $U$ side. We take the
sum with $T$ away from this surface. The adjunction inequality
is applied only to the original Stein trace
(Proposition~\ref{prop:stable}). The same capping argument shows
that a self-diffeomorphism of either enlarged filling must preserve
the set of prime summands filled by $U$. We arrange the number of
these summands meeting a copy of $U$ on the other side to be
exactly $k$ for the $k$th gluing, $0\le k<m$.

On $X_L$ a local K\"ahler form changes sign along certain loops.
For Theorem~\ref{thm:scalar} we use a family of these loops to
bound the phase energy from below (Lemma~\ref{lem:phase}).
Under \textup{(H1)-(H5)} this bound enters the calculation of
the monopole degree, which is two modulo four. A metric of nonnegative scalar curvature would
force this degree to vanish. We then apply Theorem~\ref{thm:cyclic}
to the two prescribed diffeomorphism types.

The exchange of two sheets in the braided bundle already
occurs in the work of Akhmedov and Park on small
exotic four-manifolds. They constructed symplectic four-manifolds
homeomorphic but not diffeomorphic to $\mathbb{CP}^2\ns k\,\overline{\mathbb{CP}}^{\,2}$
for $k=3$ in \cite{APsmall} and for $k=2$ in \cite{APodd}.
For $k=2$ the Euler characteristic is five, the smallest then
known for a closed simply connected four-manifold admitting more
than one smooth structure \cite[\S1]{APodd}.

For the two-point blowup, Akhmedov and Park used the symplectic
torus $T_\beta=\beta\times S^1\subset T^2\times T^2$, where
$\beta$ is the closure of a generator of the two-strand braid
group of a disk. The torus is a double section over the second
factor. Of the two intersections with a fiber they smoothed one
and blew up the other. The resulting genus-two surface of square
zero is the summing surface in \cite[\S\S3,9]{APodd}.

In the four-holed sphere bundle of OpenAI \cite[\S2.1]{Geom},
one generator interchanges $p$ and $q$ by a half-twist.
The other carries $q$ once around the fixed puncture $y$.
For a closed surface $F_g$ of genus $g$, Akhmedov used this
full twist to vary a braided multisection in $F_g\times S^2$
while fixing the marked contact boundary \cite[\S5]{AkStein}.
His other generator cycles all four holes. Our smooth
gluings need not preserve the contact structure, so we do not
decide whether the contact manifold of \cite[Question~7.4]{AkStein}
admits homeomorphic but nondiffeomorphic Stein fillings.

In Sections~\ref{sec:corner} and~\ref{sec:comparison} we compare $X_L$ with the polygon
construction $X_{5,7}$ of \cite{Geom}. Ordering the two moving
sheets in the bundle of $X_{5,7}$ \cite{AAPY} gives a double
cover of its interior isomorphic to
$\mathcal M_{0,5}$ minus one fiber
(Proposition~\ref{prop:configuration}). In
Subsection~\ref{subsec:compact}
we show how the twist in \cite[Lemma~5.1]{AkStein} arises at
faces $13$ and $23$ of the Alp\"oge-Claude surface.
The corner filling has a complete K\"ahler metric of volume
$8\pi^2$. A lift of the corner meridian represents
$2[z]\ne0$ in $H_1(E_F;\Z)$, obstructing extension of the comparison
map (Theorem~\ref{prop:chart}).  Theorem~\ref{thm:cuspfull} gives an
explicit projective compactification with $L^2=4$, and
Proposition~\ref{prop:tail} computes the leading cusp-volume tail.

In the versions we consulted, neither the OpenAI preprint
\cite[pp.~175-177]{Geom} nor the Alp\"oge-Claude manuscript
\cite[pp.~258-259]{AC} cites Anar~Akhmedov's papers on braided
surfaces and multisections \cite{AkRuled,AkBraids,AkStein} or
his joint work with B.~Doug~Park on small exotic four-manifolds
\cite{APsmall,APodd}.

In Section~\ref{sec:braided-balls} we realize the filling slope
of $X_L$ by opposite twists on two braided tori in $S^4$.
The starting sphere is the meridional filling of
\cite[Theorem~G.1]{AC}. The slope depends
only on the degrees and the twists. Varying the braid gives
infinitely many torus pairs with distinct exterior groups.
In particular, the twist knots $J(2,-2r)$ and $J(2,2r)$ give
such a pair for each $r\ge1$, beginning with the figure-eight
and trefoil, followed by the stevedore and $5_2$.
Puncturing away from the tori gives a relative construction of a
four-ball, exotic under the hypotheses of Theorem~\ref{thm:scalar}.
The same puncture is
obtained by cutting the standard four-ball along a homology sphere
and regluing by a free involution.

We write $\bs$ for boundary connected sum. Unless otherwise
specified, diffeomorphisms preserve orientation and connected
sums are taken in the oriented category.

\section{Standard gluings of absolutely exotic Stein domains}\label{sec:reflect}

Let $L=S^1\times\{p\}\subset S^1\times S^2$, and let $F$ be the
ribbon concordance from $L$ to $K$ constructed in \cite{AY}. Denote
by $E_J$ the exterior of a knot $J$ and by $X_F$ the exterior of $F$.
The handle calculation in the proof of \cite[Theorem~3,
pp.~44-45]{AY} gives a diffeomorphism
\begin{equation}\label{eq:ribbon-double}
                X_F\cup_{\id_{E_K}}(-X_F)\cong E_L\times I
\end{equation}
relative to both incoming ends. To see this, start at $E_L$.
The $m$ births give one-handles with meridians
$x_1,\ldots,x_m$. The old meridian $x_0$ bounds a disk in $E_L$.
The $m$ bands join the $m+1$ components in a tree, since the
concordance is a connected annulus. Root the tree at $L$.
A band from the parent $p$ to the child $i$ identifies their
meridians along a push-off of its core. Thus, up to inversion
and conjugacy, the complementary two-handle has word
$x_i w_i x_p^{\pm1}w_i^{-1}$. Starting at the root, cancel the
parent term using a conjugate of the already isolated relator
$x_p$ whenever $p\ne0$. Lemma~\ref{lem:interval} below gives
\eqref{eq:ribbon-double}, with the product side fixed as well.

For other choices of the side identification we need a further
observation.
A diffeomorphism of $T^2\times I$ fixed near its boundary need not be
isotopic to the identity relative to the boundary. By
\cite[\S3, proof of Theorem~A]{AR}, its relative mapping class is
represented by
\[
 (s,z,t)\longmapsto
 \big(e^{2\pi i a\rho(t)}s,e^{2\pi i b\rho(t)}z,t\big),
 \qquad a,b\in\Z,
\]
where $\rho\colon I\to I$ is zero near $0$ and one near $1$.
The same formula extends over $S^1\times D^2\times I$, fixing both
end solid tori. A relative isotopy from this representative to the
given diffeomorphism extends in a collar by isotopy extension. Thus
every such side diffeomorphism extends over the solid-torus product
relative to its ends.

Let $\eta$ be a framed knot in a closed oriented three-manifold $M$,
and put $P_\eta=M\setminus\Int\nu\eta$. Consider the cobordism of
\cite[Lemma~8]{AY},
\[
                    H=(P_\eta\times I)\cup_\varphi X_F,
\]
where we write the peripheral identification from the concordance
side to $\bd P_\eta\times I$. Its incoming restriction $\varphi_0$
takes $\mu_L$ to $\pm\mu_\eta$. Let $Y$ be the outgoing boundary.

Since $E_L\cong S^1\times D^2$ has disk slope $\mu_L$, the incoming
restriction $\varphi_0$ extends over the solid torus, identifying
$P_\eta\cup_{\varphi_0}E_L$ with $M$. Using
\eqref{eq:ribbon-double}, we obtain
\[
 H\cup_{\id_Y}(-H)\cong(P_\eta\times I)\cup_\psi(E_L\times I).
\]
With the same incoming marking on both copies, the discrepancy
\[
                  (\varphi_0\times\id_I)^{-1}\psi
\]
is a diffeomorphism of $T^2\times I$ fixed near both ends. By the
preceding extension argument, it can be absorbed on $E_L\times I$
without changing the end markings. Consequently,
\begin{equation}\label{eq:reflected-product}
                     H\cup_{\id_Y}(-H)\cong M\times I
\end{equation}
relative to both ends.

\begin{prop}\label{prop:pair}
There are absolutely exotic compact contractible Stein domains $U,V$
with a common oriented boundary $Y$ and an identification
$b\colon\bd U\to\bd V$ such that
\[
                    X_b(U,V)\cong X_{\id}(V,V)\cong\Sph .
\]
\end{prop}

\begin{proof}
We use the construction of \cite[Theorem~1 and \S3.1]{AY}.
Let $(W,\tau)$ be the Akbulut cork and let $H$ be the cobordism
above with incoming boundary $M=\bd W$. With the incoming marking
of $H$ fixed, the two manifolds are
\[
                  U=W\cup_{\id}H,\qquad V=W\cup_\tau H.
\]
Both outgoing markings come from the same parametrized cobordism $H$.
Let $b$ be their identification.

For $i,j\in\{0,1\}$, put $U_i=W\cup_{\tau^i}H$. By
\eqref{eq:reflected-product},
\begin{equation}\label{eq:cut}
       U_i\cup_{\id_Y}(-U_j)
          \cong W\cup_{(\tau^j)^{-1}\tau^i}(-W).
\end{equation}
Indeed, starting at $x\in\bd W$, one enters the product at
$\tau^i(x)$ and leaves it at the same point of $M$. The second
attaching map is traversed backwards, giving $(\tau^j)^{-1}\tau^i(x)$.
For $(i,j)=(0,1)$ this is the twisted double of $W$, and for
$(i,j)=(1,1)$ it is the ordinary double. Both are diffeomorphic to
$\Sph$ by \cite[Lemma~2.6]{AYasui}. The Steinness, contractibility and
absolute exoticity of $U,V$ follow from \cite{AY}.
\end{proof}

Both $U$ and $V$ are of \emph{Mazur type} \cite[Remark~1]{AY}.
Each is obtained from a four-ball by attaching one $1$-handle
and one algebraically canceling $2$-handle. This terminology
describes the handlebody. The Akbulut cork is the pair $(W,\tau)$,
where $\tau$ extends over $W$ homeomorphically but does not extend
diffeomorphically. We call analogous Stein corks given by a
dot-zero exchange \emph{Akbulut-type corks}.

\begin{cor}\label{cor:commonbraid}
Let $\mathcal E=\mathcal E_1$ be the marked four-holed-sphere bundle
over a pair of pants from \cite[\S5]{AAPY}. The Mazur-type manifolds
$U,V$ in Proposition~\ref{prop:pair} admit smooth embeddings
\[
             j_U\colon\mathcal E\hookrightarrow\Int U,
             \qquad
             j_V\colon\mathcal E\hookrightarrow\Int V
\]
with the following properties.
\begin{enumerate}
\item There is an orientation-preserving homeomorphism
\[
       h\colon (U,j_U(\mathcal E))\longrightarrow
                (V,j_V(\mathcal E))
\]
which is the identity on the common outer boundary and, under the
chosen markings, on $\mathcal E$. There is no diffeomorphism between
these decorated pairs in either orientation.
\item One can choose a second coordinate ball $B_1$ disjoint from
$j_U(\mathcal E)=j_V(\mathcal E)$ in the common region. The punctured
manifolds
\[
             U^\circ=U\setminus\Int B_1,
             \qquad V^\circ=V\setminus\Int B_1
\]
are simply connected integral homology cobordisms from $S^3$ to their
common outer boundary. They are homeomorphic relative to both
boundary components, still contain the fixed braided block, and admit
no diffeomorphism carrying the distinguished $S^3$ boundary of one to
that of the other.
\item Put
\[
 R_U=U\setminus\Int j_U(\mathcal E),\qquad
 R_V=V\setminus\Int j_V(\mathcal E).
\]
Then $R_U$ and $R_V$ are homeomorphic relative to their marked copy of
$\partial\mathcal E$. There is no diffeomorphism $R_U\to R_V$ whose
restriction to this boundary extends to a self-diffeomorphism of
$\mathcal E$.
\end{enumerate}
The two standard gluing identities in Proposition~\ref{prop:pair}
are unchanged.
\end{cor}

\begin{proof}
In the notation of Proposition~\ref{prop:pair}, let $T\colon W\to W$
be a homeomorphism extending the boundary involution $\tau$ of the
Akbulut cork. Since
$\tau^2=\id$, the map
\[
                         h=T\cup\id_H
\]
descends from $U=W\cup_{\id}H$ to $V=W\cup_\tau H$ with the gluing
convention above. It is the identity on the cobordism $H$, including
its outgoing boundary.

By \cite[Proposition~5.2]{AAPY}, there is a smooth embedding
$\mathcal E\hookrightarrow\Int B^4$. Choose a parametrized
coordinate ball $B_0\subset\Int H$ and use the same composite
embedding into $U$ and $V$. Thus $h\circ j_U=j_V$, with all bundle and
peripheral markings fixed. A diffeomorphism of the decorated pairs
would in particular be a diffeomorphism $U\to V$, contrary to their
absolute exoticity.

Choose a second coordinate ball $B_1\subset\Int H$ disjoint from
$B_0$. The restriction of $h$ gives the stated relative
homeomorphism of $U^\circ$ and $V^\circ$. Van Kampen's theorem and
Mayer-Vietoris show that they are simply connected and have the
homology of $S^3$; the two boundary inclusions are homology
isomorphisms. If a diffeomorphism $U^\circ\to V^\circ$ carried the
distinguished sphere to the distinguished sphere, its boundary value
would extend over $B_1\cong B^4$ by Cerf's theorem \cite{Cerf}, after
composing with a reflection in the orientation-reversing case. Capping
would give a diffeomorphism $U\to V$, again a contradiction.

Finally, $h$ restricts to a homeomorphism $R_U\to R_V$ fixed on the
marked boundary of $\mathcal E$. A diffeomorphism with extendable
boundary value could be glued to the corresponding diffeomorphism of
$\mathcal E$, producing a diffeomorphism $U\to V$. This proves the
last assertion.
\end{proof}

\begin{lemma}\label{lem:braided-boundary-homology}
Put $M_{\mathcal E}=\bd\mathcal E$. Then $M_{\mathcal E}$ is connected
and
\[
                 H_1(M_{\mathcal E};\Z)\cong\Z^9.
\]
\end{lemma}

\begin{proof}
This is also proved in \cite[Corollary~6.2]{AAPY}; we recall the
argument needed below. The horizontal boundary of $\mathcal E$ has
three components, corresponding to the three monodromy orbits of the
four fiber-boundary circles. One vertical face meets all three
horizontal components, and each of the other two vertical faces also
meets the horizontal boundary. Hence $M_{\mathcal E}$ is connected.

By \cite[Proposition~5.2]{AAPY},
\[
 H_1(\mathcal E;\Z)\cong\Z^4,\qquad
 H_2(\mathcal E;\Z)\cong\Z^5.
\]
Since $\mathcal E$ embeds in $\Int B^4$, the intersection
number of any two classes in $H_2(\mathcal E)$ can be computed
in $B^4$ and is zero. As $H_1(\mathcal E)$ is free, duality and
the universal coefficient theorem identify the natural map
$H_2(\mathcal E)\to H_2(\mathcal E,M_{\mathcal E})$ with the
adjoint of this pairing. Thus the map vanishes.
The two-dimensional model for $\mathcal E$ in
\cite[\S5.1]{AAPY} gives $H_3(\mathcal E;\Z)=0$. Poincar\'e-Lefschetz
duality and the universal coefficient theorem therefore give
\[
 H_2(\mathcal E,M_{\mathcal E};\Z)\cong\Z^5,
 \qquad H_1(\mathcal E,M_{\mathcal E};\Z)=0.
\]
The long exact sequence of the pair reduces to
\[
 0\longrightarrow\Z^5\longrightarrow H_1(M_{\mathcal E};\Z)
   \longrightarrow\Z^4\longrightarrow0.
\]
Since the quotient is free, this sequence splits, and therefore
$H_1(M_{\mathcal E};\Z)\cong\Z^9$.
\end{proof}

\begin{theorem}
\label{thm:rigidified-complements}
There exist a connected closed oriented three-manifold $N_{\mathcal E}$
and a compact smooth four-manifold $\widehat{\mathcal E}$ with
$\bd\widehat{\mathcal E}=N_{\mathcal E}$ and
$\mathcal E\subset\widehat{\mathcal E}$ such that $U$ and $V$ admit
decompositions
\[
 U\cong\widehat R_U\cup_{N_{\mathcal E}}\widehat{\mathcal E},
 \qquad
 V\cong\widehat R_V\cup_{N_{\mathcal E}}\widehat{\mathcal E}.
\]
The manifolds $\widehat R_U$ and $\widehat R_V$ are homeomorphic
relative to their common outer boundary, but there is no
diffeomorphism between them, orientation-preserving or
orientation-reversing. Thus they are nondiffeomorphic as unmarked
manifolds. Moreover,
\[
 H_1(N_{\mathcal E};\Z)\cong\Z^9,
\]
and $N_{\mathcal E}$ admits no orientation-reversing
self-diffeomorphism.
\end{theorem}

\begin{proof}
Apply the Akbulut-Ruberman construction to $M_{\mathcal E}$
\cite[Lemma~2.3, Proposition~2.4, Corollary~2.5, and the proof of
Theorem~A]{AR}. Together with its chirality refinement from
\cite[Lemma~2.1]{AAPY}, it gives invertible homology cobordisms
\[
 \mathcal X\colon M_{\mathcal E}\longrightarrow N_{\mathcal E},
 \qquad
 \mathcal X'\colon N_{\mathcal E}\longrightarrow M_{\mathcal E}
\]
such that
\begin{equation}\label{eq:braided-rigidification}
 \mathcal X\cup_{N_{\mathcal E}}\mathcal X'
       \cong M_{\mathcal E}\times I
\end{equation}
relative to both copies of $M_{\mathcal E}$. Every
orientation-preserving self-diffeomorphism of $N_{\mathcal E}$ extends
over $\mathcal X$ by a diffeomorphism equal to the identity on
$M_{\mathcal E}$, after a collar isotopy, and $N_{\mathcal E}$ is
chiral. Although \cite[Lemma~2.1]{AAPY} is stated there for an
integral homology sphere, its construction, extension argument and
chirality proof use only that the incoming three-manifold is closed
and oriented; the arbitrary orientable case is precisely the setting
of \cite[Proposition~2.4 and Corollary~2.5]{AR}. The homology-sphere
hypothesis is used there only to conclude that the outgoing end is
also a homology sphere.

Choose arbitrary framings on an Akbulut-Ruberman link
with at least four components and use identically oriented copies
of the Kinoshita-Terasaka knot exterior, as in
\cite[Lemma~2.1]{AAPY}. Here the disk slope of the incoming
unknot exterior is its longitude. It goes to the link meridian,
and the unknot meridian goes to the framed link longitude, with
signs chosen for the oriented gluing. In \eqref{eq:ribbon-double}
the disk slope was $\mu_L$. The Akbulut-Ruberman link exterior used here
and the Kinoshita-Terasaka exteriors are finite-volume hyperbolic
manifolds with incompressible torus boundary. Hence their gluing tori
are precisely the JSJ tori of $N_{\mathcal E}$. The link-exterior
piece is uniquely characterized among the JSJ pieces by having at
least four boundary tori, whereas each Kinoshita-Terasaka exterior
has one. After isotopy every self-diffeomorphism preserves the first
piece and permutes the latter pieces. An orientation-reversing
self-diffeomorphism would restrict to an orientation-reversing
self-diffeomorphism of the Kinoshita-Terasaka exterior. The
meridional-slope and Jones-polynomial argument in the proof of
\cite[Lemma~2.1]{AAPY} rules this out. This proves chirality without
using the homology of $M_{\mathcal E}$.

Orient the cobordisms so that
$\bd\mathcal X=M_{\mathcal E}\sqcup(-N_{\mathcal E})$ and
$\bd\mathcal X'=N_{\mathcal E}\sqcup(-M_{\mathcal E})$.
The inner boundary of each complement is $-M_{\mathcal E}$. Put
\[
 \widehat R_U=R_U\cup_{M_{\mathcal E}}\mathcal X,
 \qquad
 \widehat R_V=R_V\cup_{M_{\mathcal E}}\mathcal X,
 \qquad
 \widehat{\mathcal E}=\mathcal X'\cup_{M_{\mathcal E}}\mathcal E.
\]
Equation~\eqref{eq:braided-rigidification} gives the two displayed
decompositions of $U$ and $V$. In particular, the same abstract cap
$\widehat{\mathcal E}$ occurs in both decompositions and contains the
original marked braided block. The relative homeomorphism
$R_U\to R_V$ in Corollary~\ref{cor:commonbraid} glues to
$\id_{\mathcal X}$, producing the asserted homeomorphism
$\widehat R_U\to\widehat R_V$.

Since $\mathcal X$ is a homology cobordism,
Lemma~\ref{lem:braided-boundary-homology} gives
\[
 H_1(N_{\mathcal E};\Z)\cong H_1(M_{\mathcal E};\Z)
       \cong\Z^9.
\]
The other boundary component is the common outer boundary
$Y=\bd U=\bd V$, which is an integral homology sphere because $U$ and
$V$ are contractible. Thus a diffeomorphism
$F\colon\widehat R_U\to\widehat R_V$ must carry
$N_{\mathcal E}$ to $N_{\mathcal E}$. Chirality of
$N_{\mathcal E}$ also forces $F$ to preserve orientation.

Put $f=F|_{N_{\mathcal E}}$. Choose an extension
$\Phi\colon\mathcal X\to\mathcal X$ with
$\Phi|_{N_{\mathcal E}}=f$ and
$\Phi|_{M_{\mathcal E}}=\id$. Then
\[
 (\id_{R_V}\cup\Phi^{-1})\circ F
\]
is a diffeomorphism $\widehat R_U\to\widehat R_V$ equal to the
identity on $N_{\mathcal E}$. Attach $\mathcal X'$ to both sides and
extend this map by $\id_{\mathcal X'}$. Canceling
\eqref{eq:braided-rigidification} relative to its two ends produces a
diffeomorphism $R_U\to R_V$ equal to the identity on
$M_{\mathcal E}$. Its boundary value extends across $\mathcal E$,
contradicting Corollary~\ref{cor:commonbraid}(3). Hence no such $F$
exists.
\end{proof}

\begin{remark}\label{rem:commonbraid-scope}
Corollary~\ref{cor:commonbraid}(3) rules out a diffeomorphism
$R_U\to R_V$ whose restriction to $\bd\mathcal E$ extends
over $\mathcal E$. This leaves open the possibility of a diffeomorphism
with a nonextendible boundary map.
To dispense with the boundary condition in
Theorem~\ref{thm:rigidified-complements}, we enlarge the domain
\[
 \mathcal E\subset\widehat{\mathcal E}
      =\mathcal X'\cup_{\bd\mathcal E}\mathcal E.
\]
The embeddings are smooth. Placing $\mathcal E$ in a coordinate
ball does not show that it is a Stein, Weinstein or holomorphic
subdomain for the given ambient structures. We assert no Stein,
Weinstein or holomorphic structure on $\widehat{\mathcal E}$,
$\mathcal X$ or $\mathcal X'$. The smooth distinction between $U$ and $V$ comes from the
construction of Akbulut and Y{\i}ld{\i}z.
\end{remark}

Only the fixed Stein pair of \cite{AY} is used here. The product
formula \eqref{eq:reflected-product} is independent of the choice of
the framed knot $\eta$, but we make no assertion about Steinness after
changing that knot or its framing.

We next vary the outgoing marking. Use $b$ to identify both boundaries
with $Y=P_\eta\cup E_K$. Let $\mathcal T$ be the subgroup of the
oriented mapping class group of $Y$ represented by diffeomorphisms
supported in a product neighborhood of the joining torus and equal to
the identity near its ends.

\begin{prop}\label{prop:torustwists}
For every $[g]\in\mathcal T$,
\[
                         X_{gb}(U,V)\cong\Sph .
\]
\end{prop}

\begin{proof}
Because the closed gluing depends only on $[g]$, we may replace $g$ by
an isotopic representative and move its support into $P_\eta$. On a
collar $T^2\times[0,1]$ of $\bd P_\eta$, in additive coordinates, take
\[
             (z,r)\longmapsto(z+\chi(r)v,r),\qquad v\in\Z^2,
\]
where $\chi$ is one near $0$ and zero near $1$. Replacing $v$ by $sv$,
for $s\in I$, gives an isotopy $g_s$ from the identity to $g$ on
$P_\eta$. This isotopy is not fixed on $\bd P_\eta$; its restriction
there is the loop of translations $z\mapsto z+sv$, whose endpoints
agree because $v\in\Z^2$.

In $H\cup_g(-H)$, use this isotopy on the first copy of
$P_\eta\times I$ and the identity on the returning copy. With the
gluing map directed from the first copy to the second, use $g_s$ at
height $s$, with the parameter constant near the ends. These maps
agree across the identified outgoing faces.

The concordance exteriors are still glued by the identity on $E_K$.
By \eqref{eq:ribbon-double}, their union is $E_L\times I$ relative to
both incoming ends. The only change is in the lateral identification,
whose discrepancy from the product identification is a diffeomorphism
of $T^2\times I$ fixed near both ends. It therefore extends over
$E_L\times I$, fixing both end solid tori. Hence
\[
                         H\cup_g(-H)\cong M\times I
\]
relative to both ends. As in \eqref{eq:cut}, the resulting mixed gluing
is the twisted double of $W$, and is therefore diffeomorphic to $\Sph$.
\end{proof}

\section{Separating boundary summands}\label{sec:sums}

To make the fillings absolutely exotic we shall enlarge them by
boundary connected sum. We first compute the effect on the closed
gluing. For orientation-preserving diffeomorphisms
$a\colon\bd A\to\bd B$ and $b\colon\bd U\to\bd V$ we have
\begin{equation}\label{eq:factor}
       X_{a\ns b}(A\bs U,B\bs V)
               \cong X_a(A,B)\ns X_b(U,V).
\end{equation}
Indeed, we isotope the maps to respect the parametrized attaching
balls. The joining one-handles then fit together along
$I\times S^2$ to give $I\times S^3$. Cutting this neck and
capping its ends gives the two summands on the right. We can
do this for any tree of boundary sums.

A diffeomorphism between the enlarged fillings presents a
different problem. Even if it matches the separating spheres
in the boundary, we have no control over the cocores in the
interior. We cap off the complementary summands as follows.

\begin{lemma}\label{lem:cap}
Suppose $F\colon U\bs C\to V\bs D$ is an orientation-preserving
diffeomorphism whose restriction takes the punctured $\bd U$ onto
the punctured $\bd V$. Let $c\colon\bd C\to\bd D$ extend its restriction
to the complementary punctured boundaries. Let $R$ be a compact oriented four-manifold and let
$d\colon\bd C\to\bd R$ be an orientation-preserving diffeomorphism.
Then
\[
       U\ns X_d(C,R)\ \cong\ V\ns X_{dc^{-1}}(D,R).
\]
\end{lemma}
\begin{proof}
Straighten the boundary map near the separating sphere. Its
restriction to the sphere extends across a three-ball, giving $c$.
If $B_C,B_D$ are the missing balls, take $c(B_C)=B_D$ and omit
$d(B_C)$ from $\bd R$. Attach the same $-R$ along the punctured
complementary boundaries by $d$ on the source and $dc^{-1}$ on
the target. Since $(dc^{-1})c=d$ there, $F$ extends by the
identity on $-R$ after straightening collars.

The union of $C$ and the attached $-R$ is a coordinate puncture
of $X_d(C,R)$. The omitted ball is a three-ball times a short
normal interval with corners rounded. Joining this puncture to $U$
by the original one-handle gives $U\ns X_d(C,R)$. The same
description on the target gives $V\ns X_{dc^{-1}}(D,R)$.
\end{proof}

To arrange the boundary condition in Lemma~\ref{lem:cap}, we
first decompose the Stein fillings along the prime factors of
their boundaries. Stein fillability implies tightness. Apply
the tight contact decomposition theorem \cite[Theorem~4]{DG},
using Colin's existence result, and then Eliashberg's splitting
theorem \cite[Theorem~2.6]{LS}. If the filling is contractible,
so is each summand, by the free-product formula for $\pi_1$ and
the direct-sum formula for reduced homology. A Stein filling of
$S^3$ is a standard four-ball \cite{Eli} and may be omitted. Thus the
boundary $Y$ in Proposition~\ref{prop:pair} has at least one
nontrivial prime factor.

\begin{lemma}\label{lem:slides}
Let two compact oriented four-manifolds be presented as boundary
connected sums of fillings of at least three nontrivial prime integral
homology spheres each.
Given an orientation-preserving diffeomorphism between the sums,
one can compose it with a self-diffeomorphism of the target so that
on the boundary it permutes the punctured prime factors. Once this
permutation is fixed, a chosen collection of source factors and its
image may be grouped on corresponding sides of a separating sphere.
\end{lemma}
\begin{proof}
Present each sum by attaching its summands to a central four-ball with
one-handles. In the boundary this gives punctured prime factors joined
by a punctured three-sphere. There are no $S^1\times S^2$ factors.
Use the symmetric sphere system cutting off the punctured primes. First identify the boundaries by any map matching their oriented prime
decompositions. This reference map is used only on the boundary.
The mapping class exact sequence of
\cite[Proposition~1.7 and Theorem~1.8]{Oer} records the permutation
and the mapping classes of the capped prime factors. In particular
the induced bijection of the prime factors is independent of the
straightening and respects composition. The kernel of the map
to the mapping class group of the disjoint union of capped factors
is generated by slides of summands and twists about separating
spheres. See also the factorization into summand maps, interchanges
and slides in \cite[Theorem~3.1 and (3.1)]{Neo}. We use the standard
identification of smooth and topological mapping classes for closed
three-manifolds; see the discussion following Theorem~2.3 of
\cite{Smooth}.

Choose a boundary representative for the induced maps of the closed
prime factors by matching a parametrized ball on each factor. The
resulting punctured maps can be joined across the central punctured
three-sphere by moving the attaching balls. For a prescribed grouping
place the selected balls in one hemisphere and the remaining balls in
the other, on both sides. The central map can then be chosen to take
equator to equator. In the central four-ball the equator bounds the
standard flat three-ball, so this realizes the required grouping by a
boundary sum. These choices also follow by moving a finite collection
of disjoint parametrized balls by isotopy.

The difference on the target between the chosen boundary representative
and the given restriction lies in the kernel above. A slide of one
summand extends over the target by pushing the attaching ball of its
one-handle around the given loop in the boundary of the remaining
sum. Either foot may be pushed, so this includes sliding the
complementary group of summands around a single prime.
Use a loop of parametrized balls slightly larger than the attaching
ball, extend the motion by isotopy, and extend its end map through
a collar of the remaining sum. The end map fixes a neighborhood
of the attaching ball, so the identity on the handle and the
sliding summand completes the extension. A sphere twist extends by a
loop of rotations of the three-ball fibers of the handle. Boundary
isotopies extend through a collar. Composing these extensions realizes
the chosen restriction without having to extend the permutation of
the factors over their fillings.
\end{proof}

\section{Prescribing the gluings of a fixed pair}\label{sec:proof}

We first realize all the prescribed gluings with two fixed
contractible Stein domains. To distinguish the domains we then
take boundary sums with an auxiliary pair whose mixed gluing
is $S^4$.

We use a form of \cite[Remark~1.2(b)]{MS} that preserves the product
structure on the vertical boundary. For a cobordism $H$ from $M$
to $N$, write its ordinary double along $N$ as
\[
                       \D_N H=H\cup_{\id_N}(-H).
\]
The two copies of $M$ retain their original parametrizations. If
$\bd M\ne\varnothing$, the two vertical faces are concatenated at
$\bd N$.

\begin{lemma}\label{lem:interval}
Suppose $H$ is obtained from $M\times I$ by attaching $k$ one-handles
and $k$ two-handles away from the vertical boundary, where $M$ is a
compact connected oriented three-manifold. Suppose that in
$\pi_1(M)*F(x_1,\ldots,x_k)$ the attaching words of the two-handles
can be changed to $x_1,\ldots,x_k$ by reordering, inversion, conjugation
and multiplication of one word by a conjugate of a different word.
Here $x_i$ are the generators given by the new one-handles, with
a choice of paths in the old face to and from their feet. Then
$\D_N H$ is diffeomorphic to $M\times I$ relative to both copies of $M$.
For product vertical boundary the identification can also be made
relative to that boundary, with the two intervals concatenated.
\end{lemma}

\begin{proof}
Put $H_0=M\times I$ and take a second interval $J$. In the
boundaries of $H_0\times J$ and $H\times J$ mark the common face
\[
                    R\times J,\qquad
                    R=(M\times\{0\})\cup(\bd M\times I).
\]
After rounding corners, the closure of its complement in
$\bd(H_0\times J)$ is
\[
       S_0=(H_0\times\bd J)\cup ((M\times\{1\})\times J).
\]
This is $M$ times three sides of a square. Its inclusion into
$H_0\times J$ is a homotopy equivalence.

Crossing the relative handles with $J$ gives five-dimensional handles
of the same indices. Their attaching regions are disjoint from
$R\times J$. We work on the complementary four-dimensional face,
rounding corners and shrinking the attaching regions there. After the
one-handles this face is obtained from $S_0$ by replacing $k$ pairs of
interior four-balls by tubes $S^3\times I$. Its inclusion into the
five-dimensional one-handle stage induces an isomorphism on fundamental
groups. On each side van Kampen gives $\pi_1(M)*F(x_1,\ldots,x_k)$,
with matching generators through the tubes and the handles. The
attaching circles of the thickened two-handles have the original
words, as seen in a middle $J$-slice.

Orientations and basing paths account for inversion and conjugation. A
slide of a two-handle over another realizes multiplication by a
conjugate of the latter word. The band can follow any prescribed path,
since its core can be placed away from the attaching circles in the
four-dimensional level.

After these moves the link of attaching circles is freely homotopic
component by component to disjoint circles each passing just once
through its own one-handle and missing all others. The homotopies can
be made an isotopy of the link in the interior of the level. Indeed,
for a generic one-parameter family the space of pairs of source points
at equal parameter has dimension three, less than the codimension four
of the diagonal. The derivative in the circle direction can also be
kept nonzero by transversality. Isotopy extension transports the
attaching framings. After the isotopy, the attaching circle of each
two-handle meets the belt sphere of its corresponding one-handle
transversely once and misses all the other belt spheres. Any discrepancy
in the transported framing can be absorbed by twisting the $D^4$-factor
of that five-dimensional one-handle. The standard handle-cancellation
theorem therefore cancels the handles in pairs.

The resulting diffeomorphism $H\times J\to H_0\times J$ fixes
$R\times J$ pointwise. Restrict it to the complementary faces to get
\[
             (H\times\bd J)\cup(N\times J)\longrightarrow S_0.
\]
The domain is the ordinary double $\D_N H$ with a collar at $N$.
The restriction fixes $R\times\bd J$ and $\bd R\times J$. These are
precisely the two incoming copies of $M$ together with the concatenated
vertical boundary, including the inserted collar. Parametrizing the
three sides of the square by one interval finishes the proof.
\end{proof}

\subsection{Simultaneous Stein structures and prescribed gluings}
We mark each filling $F$ by an orientation-preserving identification
$\partial F\to Y$ and write $\langle F,G\rangle=F\cup_Y(-G)$.
The induced contact structures may differ. We give distinct
labels to different copies of the same filling.

In the move of Akbulut and Matveyev \cite[\S\S2-4]{AM} a disk
neighborhood passes across a separating hypersurface. We start
on the side receiving the two-handle. We use their notation $P_j$
for the positive Whitehead multiple, with the disk framing for
the boundary of a disk.

\begin{lemma}\label{lem:passive}
Let $Y$ be a connected closed oriented three-manifold. Attach a
two-handle $T$ to the outgoing end of $Y\times I$ along a framed
knot $\ell$ and drill out the multiple $P_k(C)$ of its cocore $C$,
where $k$ is odd. Denote the resulting cobordism by $H$ and its
outgoing boundary by $Y'$. Then
\[
                 H\cup_{\id_{Y'}}(-H)\cong Y\times I
\]
relative to the two incoming markings. Also $Y\to H$ is a
homotopy equivalence.
\end{lemma}
\begin{proof}
In the handle $D^2\times D^2$ take $C=\{0\}\times D^2$ and let
$S=\partial D^2\times D^2$ be the attaching solid torus. The pair
of coordinate disks with a multiple on one member is equivalent
to the pair with that multiple on the other member
\cite[\S2, property 4]{AM}. Forgetting the other disk gives
\[
       L=T\setminus\Int\nu P_k(C)\cong S^1\times B^3 .
\]
The core of $S$ represents a generator of $\pi_1 L$. Indeed its
winding is the algebraic intersection of $D^2\times\{0\}$ with
$P_k(C)$, equal to $\pm1$ since the $k$ parallel disks have
alternating orientations. The bands can be kept off the core disk.
Thus $S\to L$ is a homotopy equivalence between spaces of the
homotopy type of a circle. The collared gluing gives the last
assertion.

For the smooth assertion insert a bridge $S\times I$ between
$Y\times I$ and $L$ along the two copies of $S$. A zero-handle
and a one-handle of $S$, crossed with the interval relative to
its ends, give a joining one-handle and a two-handle identifying
the two core curves. Cancel the joining handle against the
zero-handle of $L$, taking its foot in a ball in that zero-handle.
There remain just one new one-handle and one two-handle. Up to
inversion and conjugation its word in $\pi_1Y*\langle x\rangle$
is $g x^{\pm1}$, where $g$ represents $\ell$ with a choice of
basing path. The attaching circle goes out along one core and returns
along the other across the bridge. Reverse $x$ if necessary and
precede its incoming foot path by $g$. In this basis the word is
the new generator. Lemma~\ref{lem:interval} gives the required
relative product. In particular $\ell$ need not be nullhomotopic
in $Y$.
\end{proof}

If we correct a framing on a third filling, both members of a
given pair acquire $H$. Their gluing then contains two copies
of $H$ joined along $Y'$, precisely the product of
Lemma~\ref{lem:passive}.

\begin{figure}[htbp]
\centering
\begin{tikzpicture}[sg,line width=1.25pt]
  \foreach \e/\cc in {-1/SGblue,1/SGpurple}{
    \draw[\cc] plot[variable=\t,domain=-1:1,samples=51]
     ({-3.15+\e*(.28+1.44*\t*\t)},{.52*\t*\t*\t});}
  \draw[SGink,line width=.85pt,sghead] (-.72,0)--(.72,0);
  \foreach \e in {-1,1}{
    \draw[SGblue] (1.43,{.52*\e}) .. controls (1.87,{.28167*\e}) and
      (2.14,{.20*\e}) .. (2.56,{.20*\e});
    \draw[SGgreen!90!black] (2.56,{.20*\e})--(3.74,{.20*\e});
    \draw[SGpurple] (3.74,{.20*\e}) .. controls (4.16,{.20*\e}) and
      (4.43,{.28167*\e}) .. (4.87,{.52*\e});}
\end{tikzpicture}
\caption{The Legendrian sum removes two cusps without adding a crossing.}\label{fig:front}
\end{figure}
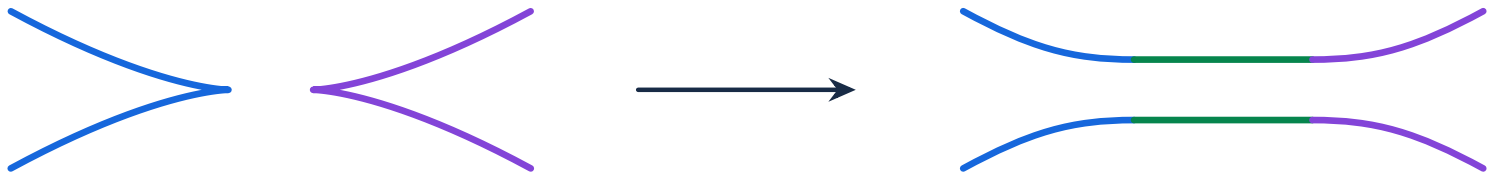

\begin{prop}\label{prop:simultaneous}
Let $F_1,\ldots,F_s$, $s\ge2$, be compact contractible oriented
four-manifolds marked by a common oriented boundary $Y$. Assume
each is built with handles of index at most two. There are compact
contractible Stein domains $F'_i$ marked by a common $Y'$ such
that
\[
            \langle F'_i,F'_j\rangle\cong
            \langle F_i,F_j\rangle\qquad(i\ne j).
\]
\end{prop}
\begin{proof}
Give each zero- and one-handle stage a Stein structure and
realize its attaching link as a Legendrian link. A Stein
two-handle attaches with framing one less than the contact
framing \cite[pp.~5-6]{Gompf}. For smooth framing $f$, write
$\mathrm{tb}-f$ for the relative contact framing. A stabilization
lowers this difference by one. Thus every excess over one can
be removed locally, and the amount still to be gained is the
defect $\max\{0,1-(\mathrm{tb}-f)\}$. We induct on the sum of
these defects over all labels.

\smallskip
\noindent\emph{The change of marked boundary.}
Choose one label $A$ with a handle of positive defect. By
stabilizing its attaching knot first, make its defect an odd
integer $n\ge3$, retaining the smooth framing. The whole move
will reduce this defect to zero. Let $D$ be its cocore. In the common $Y$ set $\ell=P_n(\partial D)$
with its disk framing. Take a small meridian $m$ of $\ell$ and
a trivial spanning disk $F$ pushed into a collar beyond $A$.
Use the positive patterns in the oriented $Y$ throughout.
In $A\cup_Y(-B)$, with $B$ any other label, insert the sleeve
$Y\times[0,1]$ from $A$ at $0$ to $-B$ at $1$, oriented by
$dt\wedge\operatorname{or}_Y$. Put $T=\nu_A P_n(D)$ and
$R=\nu P_k(F)$, where $k\ge3$ is odd and will be chosen below.
Their attaching tori in $Y$ are disjoint. With corners rounded set
\[
 A'=(A\setminus\Int T)\cup R,\qquad
 H=-\bigl((Y\times[0,1]\setminus\Int R)\cup T\bigr).
\]
The sign on $H$ makes $Y$ at $1$ its incoming end and
$Y'=\partial A'$ its outgoing end. This construction uses only
$A$ and the marked sleeve. Give every other label the new filling
$B'=B\cup_Y H$ with this same outgoing marking.

Viewed from $B$, the handle $T$ is attached along $\ell$. The
disk $F$ is the small meridian disk pushed into the incoming
collar of this handle. It is isotopic to its cocore after the
attachment, with the disk framing. In product coordinates the
meridian disk runs across a normal disk of the attaching solid
torus and has a short annular collar out to $m$. In $T=D^2_u\times D^2_v$
flatten the push into a normal disk at $u=e^{i\theta_0}$, then
move it through $\{s e^{i\theta_0}\}\times D^2_v$, $1\ge s\ge0$.
In rounding the corner the two normal vectors to the meridian
become a constant basis in the $u$-plane along the belt circle,
so the framing has no added winding. The identification preserves
the outgoing boundary orientation away from the attachment.
Consequently the positive bands follow the isotopy with their
original sign. This is the cocore
description of \cite[proof of Theorem~5, Step~2]{AM}. Thus $H$
is the cobordism of Lemma~\ref{lem:passive}.

By cutting along $Y'$ we have
$\langle A',B'\rangle\cong\langle A,B\rangle$.
Reversing orientation gives the reverse order. For any two other
labels $B,E$ the new gluing is
\[
      B\cup_Y H\cup_{\id_{Y'}}(-H)\cup_Y(-E)
                         \cong \langle B,E\rangle .
\]
The common parametrization identifies the two copies of $Y'$ by
the identity. This accounts for every pair of distinct labels.

\smallskip
\noindent\emph{Handle presentations.}
The integer $n$ depends on the chosen handle of $A$. The
integer $k$ must work simultaneously in all the other diagrams.
To choose it, use the local calculation of \cite[\S\S2-4]{AM}.
In each $B$ isotope $\ell$ off the
belt circles of its two-handles. Outside small neighborhoods of
those circles it lifts to the attaching level of the old link,
with the transported framing. Take a Legendrian approximation
there disjoint from the old link. Record the isotopy in the
collar so the marking above stays fixed. Let $b_B$ be the defect
of attaching $T$ along this representative, before drilling.
Choose one odd $k\ge3$ with $k\ge b_B$ for every $B$.

Recall the local framed link calculation. In the exterior of a
standard disk the product longitude $\gamma$ of the one-handle
has contact framing equal to its product framing. Replacing the
disk by $P_j$ of the disk changes the other attaching core to
$P_j(\gamma)$, by the two-disk description used above. We use only odd $j$, so the
framing is the product framing transported by the pattern
\cite[\S2, properties 1-4]{AM}.
In the handle description with a bridge the attaching knot is
the framed sum of the old attaching knot with this pattern.
The product band introduces no framing twist. Read the smooth
reference framing by putting the solid torus back in $S^3$ with
its zero framing before drilling. The $j-1$ positive bands
increase the contact framing relative to this framing by $j-1$
\cite[\S2, property 2]{AM}. The remaining unit comes from
the Legendrian sum (Figure~\ref{fig:front}). Away from the
joining arcs the relative windings add. The correction depends
only on the two front germs and the untwisted band, so we may
close the germs separately to standard Legendrian unknots in
$S^3$. In the front formula $\operatorname{tb}=w-c/2$, the
writhe $w$ is unchanged by the join and the cusp count $c$
drops by two. Thus the correction is $+1$, and the total gain
is $j$. This computation uses no Seifert framing for an
essential attaching circle.

For $B$ this gives gain $k$ on the new handle and leaves the old
link unchanged. For $A$ the gain on the chosen handle is $n$.
In the disk interchange of \cite[\S3, Figures~3-4]{AM}
straighten the drilled disk to $\{u=0\}$ in $D^2_u\times D^2_v$.
The old longitude $|u|=1,\ v=0$ and the small meridian
$|u|=\delta,\ v=e^{i\phi_0}$ both run in the $\arg u$ direction,
over distinct boundary points of $[\epsilon,1]\times D^2_v$,
where $\epsilon<\delta<1$. Their normal framings are constant
in these coordinates. Round the three-ball and take both points
to the equator of its boundary.
In the standard
one-handle boundary model $S^1\times S^2$ with contact form
$z\,dt+x\,dy-y\,dx$, the longitudes at distinct fixed points of
the equator $z=0$ are Legendrian with product contact framing.
They admit disjoint pattern neighborhoods. The $P_k$ of the
return longitude
has relative contact framing $k-1$ for the zero framing of the
return handle. Thus that handle also has zero defect. All these
calculations take place in the separate diagrams. No equality of
the contact structures on the new boundary is required.

The same locality identifies the attaching word. The return pattern
lies in the standard boundary of the new one-handle and is disjoint
from the old attaching link. For odd $k$, property~1 and
Figures~3 and~4 of \cite[\S\S2-3]{AM} show that $P_k$ of this product
longitude is homotopic to the product longitude in that neighborhood.
After choosing a path to a foot of the one-handle, its word is
therefore conjugate to $x^{\pm1}$.

Contractibility of each $B'$ follows from the
homotopy equivalence in Lemma~\ref{lem:passive}. On $A$, let $Z$
denote the stage with the chosen handle omitted and $a$ its
attaching word. Drilling $P_n(D)$ replaces that handle by a copy
of $S^1\times B^3$. If $x$ is the meridian of the drilled disk,
the group is
\[
        (\pi_1 Z * \langle x\rangle)/
                      \langle\!\langle a x^{-d}\rangle\!\rangle ,
        \qquad d=\pm1,
\]
by the winding calculation for $n$ parallel disks. The return
handle therefore kills $x$. Eliminating $x$ gives
\[
          \pi_1Z/\langle\!\langle a\rangle\!\rangle=\pi_1A=1.
\]
The net change is one handle of each index $1,2$, so
$\chi(A')=1$. Since $A'$ has the homotopy type of a two-complex,
$H_2(A';\Z)$ is free and of rank zero. Hence $A'$ is contractible.
Each step strictly decreases the total defect, proving the proposition.
\end{proof}

Up to interchanging rows and columns and relabeling the fillings,
the smooth gluing table below is the one we used with Park in
\cite[\S4.1, equation~(5)]{AAPY}. The same simple cork is twisted
in $S^4$ in the first row and in its ordinary double in the second.
Proposition~\ref{prop:simultaneous} allows us to make all four
fillings Stein while preserving every entry.

\begin{lemma}\label{lem:four}
For every oriented smooth homotopy four-sphere $\Sigma$ there
are four contractible Stein domains $N,D,B,C$, marked by the
same oriented boundary, with
\begin{equation}\label{eq:triplegluing}
 \begin{array}{c|cc}
 \langle\,\cdot\,,\,\cdot\,\rangle & B & C\\ \hline
 N & \Sph & \Sigma\\
 D & \Sph & \Sph
 \end{array}
\end{equation}
\end{lemma}
\begin{proof}
Take oriented coordinate balls $K_0\subset S^4$ and
$K_1\subset\Sigma$. The punctures $X_0,X_1$ are contractible
by van Kampen, Mayer-Vietoris and Whitehead's theorem, and
$X_0$ is a standard four-ball. Apply the relative involutory cork
theorem of Melvin and Schwartz \cite[Theorem~1.16]{MS} to
$X_0,X_1$ with the boundary map induced by the oriented ball
coordinates. It preserves both puncture orientations and extends
over the caps. This gives a tight simple involutory cork
$(T,\tau)\subset\Int B^4$. Capping, let $N_0=S^4\setminus\Int T$.
Tightness gives a presentation of $N_0$ by a ball and handles of
indices one and two, with trivial fundamental group
\cite[Definition~1.8 and Remark~1.9]{MS}. The ball caps the
incoming $S^3$ of the relative presentation. Since $\partial T$
is a homology sphere, Mayer-Vietoris gives $H_2(N_0;\Z)=0$,
so $N_0$ is contractible as well.

Mark $N_0$ by its own boundary $Y=\partial(-T)$. Take three
separately labeled copies $D_0,B_0,C_0$ of $-T$, marking
the first two by the identity and the third by $\tau$.
The first row of \eqref{eq:triplegluing} is the original gluing
and the twist, since $\tau^{-1}=\tau$. The second row gives the
ordinary and twisted doubles of the simple cork
\cite[Remark~1.2(b), Definitions~1.3 and~1.10]{MS}. These
are standard in either orientation. Simplicity also supplies a
handle presentation of $T$ with indices at most two, which
persists on reversing orientation. Apply
Proposition~\ref{prop:simultaneous} to these four labels.
Every entry pairs distinct labels. In particular the proof
never requires the ordinary double of a filling to remain standard
when we modify a handle of that filling.
\end{proof}

\begin{figure}[htbp]
\centering
\begin{tikzpicture}[sg]
  \foreach \i in {0,1}{
    \begin{scope}[shift={({6.4*\i},0)}]
      \foreach \h in {0,1.48}{
        \draw[SGguide!90,line width=.85pt] (0,\h)--(2.85,\h);
        \node[fill=white] at (1.425,\h) {$\bs$};}
      \ifnum\i=0
        \draw[SGgreen,line width=1.25pt] (0,0)--(0,1.48) (2.85,0)--(2.85,1.48);
        \node[fill=white] at (0,.74) {$S^4$};
        \node[fill=white] at (2.85,.74) {$S^4$};
        \node[left] at (-.41,.74) {$u_j$};
      \else
        \draw[SGgreen,line width=1.25pt] (0,0)--(2.85,1.48);
        \draw[SGpink,sghalo,line width=1.65pt] (0,1.48)--(2.85,0);
        \node[fill=white,inner sep=1.15pt] at (2.16,1.12) {$S^4$};
        \node[fill=white,inner sep=1.15pt] at (.69,1.12) {$\Sigma_j$};
        \node[left] at (-.41,.74) {$v_j$};
      \fi
      \node[sgn] at (0,1.48) {$N$}; \node[sgd] at (2.85,1.48) {$D$};
      \node[sgb] at (0,0) {$B$}; \node[sgc] at (2.85,0) {$C$};
    \end{scope}
  }
\end{tikzpicture}
\caption{The gluing $v_j$ pairs $N$ with $C$, replacing one $S^4$ summand by $\Sigma_j$.}\label{fig:match}
\end{figure}
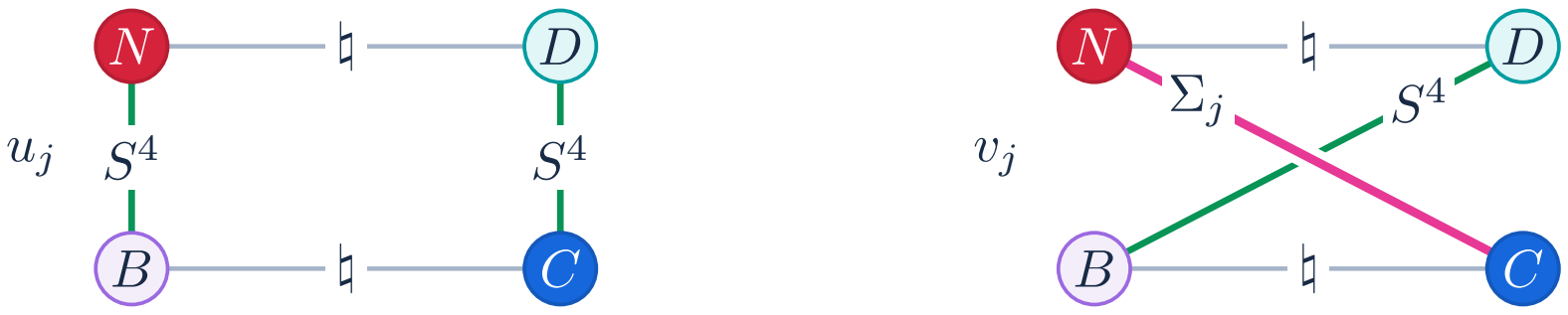

Taking the connected sum along either diagonal of
\eqref{eq:triplegluing} gives $S^4$ or $\Sigma$
(Figure~\ref{fig:match}). We use one such table for each sphere.

\begin{lemma}\label{lem:finite}
For a finite list $\Sigma_0=\Sph,\Sigma_1,\ldots,\Sigma_\ell$ of
oriented smooth homotopy four-spheres there are compact contractible
Stein domains $A,B$ and maps $a_i\colon\bd A\to\bd B$ such that
$X_{a_i}(A,B)\cong\Sigma_i$ for $0\leq i\leq\ell$.
\end{lemma}

\begin{proof}
For each $j\ge1$ apply Lemma~\ref{lem:four} to $\Sigma_j$,
and write its labels as $N,D,B,C$ for this paragraph. Set
$A_j=N\bs D$ and $B_j=B\bs C$. The two matchings
\[
             (N,B),(D,C)\qquad\text{and}\qquad(N,C),(D,B)
\]
give boundary maps $u_j,v_j$, respectively. In the second
matching interchange the two ends of the joining handle by
reversing its interval and reflecting its three-ball factor.
The attaching balls can be chosen in the common marked
coordinates. Thus \eqref{eq:factor} gives
$X_{u_j}(A_j,B_j)\cong S^4$ and
$X_{v_j}(A_j,B_j)\cong\Sigma_j$.

Take $A$ and $B$ to be the boundary sums of the $A_j$ and $B_j$,
respectively. Each joining one-handle joins two different components
and can be taken to be a Stein one-handle. The sums are contractible.
For $a_0$ use all the $u_j$, and for $a_i$, $i>0$, replace only
$u_i$ by $v_i$. Equation~\eqref{eq:factor} gives the result. If the
list consists just of $\Sigma_0$, use two standard four-balls.
\end{proof}

\subsection{Distinguishing the fillings}
When we apply Lemma~\ref{lem:cap}, we can arrange that one cap
gives $S^4$. On the other side we must allow an arbitrary
homotopy sphere $T$. We therefore need the following stronger
property of the auxiliary pair.

\begin{prop}\label{prop:stable}
There are compact contractible Stein domains $U,V$ with a common
oriented boundary $Y\ne S^3$ and a marking $b\colon\bd U\to\bd V$
such that
\begin{equation}\label{eq:strong}
       X_b(U,V)\cong \Sph,\qquad
       U\not\cong V\ns T
       \quad\text{for every smooth homotopy four-sphere }T .
\end{equation}
The second assertion concerns orientation-preserving diffeomorphisms.
We take the connected sum in the interior.
\end{prop}

\begin{proof}
The local handle move goes back to Akbulut
\cite{AkHomology,AkExotic}. We use Yasui's description of the
cork twist \cite[Theorem~3.2 and Figure~12]{Yasui}.
The boundary $Y$ has two homeomorphic hyperbolic JSJ pieces.
We distinguish them by their peripheral homology and carry out
the trace argument with the homotopy sphere $T$ as a summand.

Take Yasui's winding-one patterns
$\mathsf P=P_{0,0}$ and $\mathsf Q=Q_{0,0}$
\cite[Figures~10-11 and Theorem~4.1]{Yasui}. Let $C$ be the
complementary unknot to the solid torus in which Yasui draws
$\mathsf P$, and let $K_0$ be the image of $\mathsf P$ in $S^3$.
Use the handedness of \cite[Figure~14]{Yasui} throughout.
Up to mirror, $K_0\cup C$ is the symmetric Mazur link $L7a6$
\cite{CalcutDu,ABDP}. We use this identification only for the
exteriors. Both zero slopes are the Seifert slopes in the original
$S^3$ diagram, before dotting $C$.
Both components are unknotted and
$|\operatorname{lk}(K_0,C)|=1$. Zero-surgery on $C$ gives
$S^1\times S^2$, and the image $k_0$ of $K_0$ is Mazur's knot.
Choose $m$ sufficiently large and tie the positive torus knot
$J_m=T(2,2m+1)$ into a short arc of $K_0$ in a ball off $C$.
Thus the resulting component $K=K_0\ns J_m$ is $J_m$ as a knot in
$S^3$. Denote its image after zero-surgery on $C$ by
$k\subset S^1\times S^2$, with the framing transported from the
Seifert framing in $S^3$. Use $C$ as a dotted circle.
Let $U$ and $V$ be the results of attaching a single two-handle
to $S^1\times B^3$ along $\mathsf P(k)$ and $\mathsf Q(k)$,
respectively, with the companion orientations specified below.
Use the Seifert zero framings of the satellites
in $S^3$ before dotting $C$ and transport them through
zero-surgery on $C$. Since the companion is zero-framed, these
agree with the zero framings in the pattern solid torus.
Each attaching circle represents a generator of
$\pi_1(S^1\times B^3)$ up to sign. Van Kampen's theorem and the
cellular chain complex therefore show that $U$ and $V$ are
contractible.

\smallskip
\noindent\emph{The exterior.}
Set
\[
 E_0=(S^1\times S^2)\setminus\Int\nu k_0,\qquad
 R=(S^1\times D^2)_0(\mathsf P),
\]
where the second expression denotes zero-surgery on $\mathsf P$
inside its pattern solid torus; it is equivalently obtained from
$\mathsf Q$ under the handle identification. The
component-exchanging ambient isotopy of the symmetric Mazur link
carries the Seifert zero slope of each component to the Seifert zero
slope of the other \cite{CalcutDu,ABDP}. Filling the $C$-cusp
therefore gives the exterior $E_0$ of $k_0$, whereas filling the
$K_0$-cusp gives $R$. Thus the isotopy induces a homeomorphism
\[
                              E_0\cong R .
\]
No preservation of a chosen peripheral basis is asserted. Calcut and Du
construct the Whitehead-link exterior from a single regular ideal
octahedron and obtain Mazur's knot exterior by cutting and regluing
along a totally geodesic thrice-punctured sphere
\cite[\S3]{CalcutDu}; see also \cite[proof of Proposition~6.2]{ABDP}.
The exterior $E$ of $k$ consists of $E_0$
and the exterior of $J_m$ joined by a product of a pair of pants
with a circle. This follows by taking a neighborhood of the
decomposing meridional annulus together with the peripheral torus.
The two inner tori are incompressible on both sides. The product
fiber is a meridian, whereas the regular fiber of the torus-knot
exterior has slope $2(2m+1)\mu+\lambda$ up to orientations.
Thus the latter Seifert pieces do not merge. The only hyperbolic
JSJ piece of $E$ is $E_0$. The third boundary torus of the
pair-of-pants product is incompressible in $E$ by the same
product normal-form argument, and it is incompressible in $R$
because $R$ is hyperbolic. All the pieces are irreducible, so
gluing $R$ there gives an irreducible boundary $Y$ containing an
incompressible torus. In the JSJ graph of $Y$, the pair-of-pants
product is the unique trivalent vertex. The hyperbolic pieces
$E_0$ and $R$ are two of its leaves. Since $E_0\cong R$, we distinguish
these leaves by the attaching maps. Let $T_0,T_R$ be the tori through which the
pair-of-pants product meets $E_0,R$, respectively, and let
$f_0,f_R$ be their central-fiber slopes. The class $[f_0]$ maps
to zero under $H_1(T_0)\to H_1(E_0)$, since the knot there is
primitive. The class $[f_R]$ maps to the meridian of the outer
solid torus, which generates $H_1(R)$. Indeed before pattern surgery the
pattern meridian and the outer longitude freely generate first
homology, the outer meridian equals the pattern meridian in first
homology up to sign by winding one, and the surgery kills the outer
longitude. The central fiber is intrinsic up to sign, since it generates the
center of the pair-of-pants product group. Consequently, after
isotopy, every diffeomorphism from the boundary of the $\mathsf P$
side to the boundary of the $\mathsf Q$ side takes the $E_0$ leaf
to the $E_0$ leaf and the pattern leaf to the pattern leaf. It
therefore takes $E$ to $E$ and the $\mathsf P$-pattern piece to the
$\mathsf Q$-pattern piece.

\smallskip
\noindent\emph{The local replacement and the boundary marking.}
We start with \cite[Theorem~3.2 and Figures~7-8]{Yasui} for the
zero-framed trivial companion. On a plain strand in $\mathcal B$
choose a small ball with a parametrized framed arc. The theorem
gives a map of framed knots. By moving the image arc along the
target knot and using uniqueness of framed tubular neighborhoods,
we can isotope the map to match the two balls, the endpoints
and the chosen push-offs. Make this adjustment before inserting
the companion. Removing the balls and inserting the same punctured
framed knot $(S^1\times S^2,k)$ therefore extends the punctured
map by the identity on the companion side. We use the orientation
on the companion induced by the arc on each side, allowing
$\mathsf Q$ to use the reversed companion. This requires no
invertibility of $k$ in $S^1\times S^2$.

We detail the subsequent cancellation in
\cite[Figure~12 and proof of Lemma~4.3]{Yasui}, since we need
the outer torus fixed. In the boundary surgery picture denote the
local dotted component, now with coefficient zero, by $D$, the
other local component by $A$, and the hook by $H$. The hook
has zero framing. Indeed its linking vector with the local
zero-framed pair has just one nonzero entry, so the correction
from the inverse of the local linking matrix is zero. Tying in
the zero-framed companion preserves this framing. In the order
$D,A,H$ the linking matrix is
\[
 \begin{pmatrix}0&s&t\\s&0&0\\t&0&0\end{pmatrix},
 \qquad s,t\in\{1,-1\}.
\]
The hook meets the spanning disk of $D$ once geometrically.
Slide each passage of $A$ across this disk over a parallel of $H$,
running the bands along the disk to the single hook puncture.
Choose successive parallel ends at that puncture. This clears
the disk and gives the framed parallels in the pattern
of Figures~10-12. Algebraically the slides replace $A$ by
$A-stH$, of framing zero since $H^2=A\cdot H=0$.
Now $D$ is a zero-framed meridian of $H$. Eliminating this
pair restores meridional filling on $H$. All bands, parallels
and cancellations lie in the interior of $\nu k$, away from $C$.
Thus in the two descriptions the outgoing marking is the identity
on $E$ and identifies the surgered pattern pieces relative to the
outer torus. The marked arc need only be fixed at the insertion
step.

Write $W_0=V_0$ and $\tau_0=g_0$ in Yasui's notation. Just before
the local exchange, $W_0$ is the subhandlebody consisting of the
local dotted circle and the local zero-framed component. Let
$g_0^*\colon\bd V_0\to\bd V_0^*$ be the map of Yasui's
Theorem~3.2. That theorem supplies a diffeomorphism
$h\colon V_0\to V_0^*$ whose boundary restriction is
\[
                     h|_{\bd V_0}=g_0^*\circ g_0^{-1}.
\]
Let $H_0$ denote the common exterior of this local subhandlebody,
with its incoming boundary parametrized by $\bd W_0$. In this
paragraph every gluing map runs from the incoming boundary of
$H_0$ to the boundary of the local piece. On the
$\mathsf P$ side the local piece is attached to $H_0$ by the
identity. On the $\mathsf Q$ side it is initially $V_0^*$ attached
by $g_0^*$. Pulling that local piece back by $h^{-1}$ changes the
latter attaching map to
\[
       (h|_{\bd V_0})^{-1}\circ g_0^*=g_0=\tau_0.
\]
Use the identity on the outgoing boundary of $H_0$, transported
through the preceding handle moves, to define $b$. With these
parametrizations,
\[
          U=W_0\cup_{\id} H_0,\qquad
          V=W_0\cup_{\tau_0} H_0 ,
\]
where $\tau_0$ is the dot-zero involution comparing the two
descriptions.

Consider the exterior $H_0$. Relative to $\bd W_0$ it has the
original one-handle $C$ and one remaining two-handle. The closure of
the companion arc in the hook diagram before cancellation is $k$, up to
orientation. Since $|\operatorname{lk}(K,C)|=1$, this knot represents
the primitive generator of the $S^1\times S^2$ summand. Cut the
remaining attaching circle at its two intersection points with
$\partial\mathcal B$. One resulting arc lies in that
$S^1\times S^2$ summand and the other in the punctured
$\bd W_0$ summand. Hence, for suitable basing paths, the attaching
word is conjugate in $\pi_1(\bd W_0)*\langle x\rangle$ to
\[
                       x^{\pm1}w,\qquad w\in\pi_1(\bd W_0).
\]
The single arc in the $S^1\times S^2$ summand contributes a
single power of $x$. Its exponent is the linking number up to sign.

Choose the direction of the new handle to give $x^{\pm1}$
and append $w$ to the return path in the old face. With these
paths the word represents the new free generator up to conjugacy.
Lemma~\ref{lem:interval} therefore gives
$\D_Y H_0\cong\bd W_0\times I$ relative to both ends. Thus
$X_b(U,V)\cong W_0\cup_{\tau_0^{-1}}(-W_0)
=W_0\cup_{\tau_0}(-W_0)$, the twisted double of
$W_0$. The local link is symmetric, has linking number $\pm1$,
and has the Stein presentation in \cite[Figures~1-2]{Yasui}.
Thus $W_0$ is of Mazur type. The pair $(W_0,\tau_0)$ is the
Akbulut cork \cite[\S3, Lemma~3.1]{Yasui} and satisfies the
hypotheses of \cite[Definition~2.5]{AYasui}. Its twisted double is $S^4$ by
\cite[Lemma~2.6]{AYasui}. To see this in the common surgery
diagram, give both components framing zero. The dual two-handle from the exchanged
side attaches on a small meridian of the original dotted circle,
since that circle is the two-handle component on the exchanged
side. It cancels the original one-handle. There remains one handle
in each of indices $0,2,3,4$. The boundary after the two-handle
is $S^1\times S^2$ by turning the last two handles upside down.
By Property~R \cite{Gabai} the attaching knot is the zero-framed
unknot. The completion is standard by Laudenbach-Po\'enaru
\cite{LP}. This proves the first assertion of \eqref{eq:strong}.

\smallskip
\noindent\emph{Stein structures.}
The Stein structures are most easily seen on the two sides
immediately before and after the local exchange. At this stage
we can raise both contact framings by tying the same positive
torus knot into a single strand.
The two local pieces in Figure~12 of \cite{Yasui} are $V_0$
and $V_0^*$. Give $V_0$ the Stein structure of
\cite[Figure~2]{Yasui} and transport it to $V_0^*$ by $h$.
In each diagram attach the Stein one-handle $C$ in the other
summand. Consider the remaining framed attaching knot on each
side before tying in $J_m$. Choose Legendrian representatives,
and denote their contact framings relative to the prescribed
smooth framings by $t_U,t_V$.

The single companion strand identified above occurs unchanged
outside the local exchange in both diagrams. Tying in $J_m$
therefore takes the framed connected sum on each side with
zero-framed $J_m$. Indeed the tying ball misses the exchange,
and the companion push-off on the inserted arc is the Seifert
push-off, since the companion framing came from $S^3$. The
framed local sum can be made on a Darboux arc after transporting
the knot and its framing by isotopy. The positive two-strand front
for $J_m$ has $2m+1$ crossings and four cusps, hence contact
framing $2m-1$. The local joining calculation in
Proposition~\ref{prop:simultaneous} gives $t_U+2m$ and $t_V+2m$.
Both are at least one for large $m$. Stabilize each to relative
framing one and apply the Stein handle criterion. The markings
are smooth and impose no contact matching condition. Compare \cite[Figure~12 and the proof of
Theorem~4.1]{Yasui}.

\smallskip
\noindent\emph{The genus obstruction.}
Since $U$ and $V$ are contractible, we first attach a two-handle
along a meridian to obtain a class to which adjunction applies.
Yasui \cite[\S8]{YasuiGenus} gives hypotheses under which genus
functions are preserved by connected sum. Here we need only an upper
bound on the $V$ side. We obtain it by taking the sum with $T$ away
from a single surface.
Write $X_0(J)$ for the zero-trace of a knot
in $S^3$. Suppose there is an orientation-preserving diffeomorphism
$F\colon U\to V\ns T$. We claim that $F$ induces an
orientation-preserving diffeomorphism
\begin{equation}\label{eq:traces}
          X_0(\mathsf P(K))\cong X_0(J)\ns T,\qquad g_4(J)=g_4(K).
\end{equation}
We give the argument for the dotted component directly.
For a related carving observation see \cite[Remark~1]{AY}.
Since the sum is taken in the interior, $\bd F$ has target $\bd V$.
The homological slope distinction above forces it, up to isotopy, to
preserve $E$ and take the $\mathsf P$-pattern piece to the
$\mathsf Q$-pattern piece. Make
this isotopy first, extending it over a collar. Take a zero-framed
meridian $\gamma$ of $C$ in $E$, disjoint from the local knot ball
and the satellite solid torus. Attach a two-handle along $\gamma$
on the source and along its framed image on the target.

The meridian of $k$ generates the kernel of $H_1(\bd E)\to H_1(E)$
since $k$ represents a generator in $S^1\times S^2$. On the
pattern side the zero longitude generates the kernel to $H_1(R)$
by the winding-one calculation above. Under the reference marking
both kernels are therefore preserved by the seam map. In these
coordinates its matrix is $\pm I$, since it preserves orientation.
In particular $\bd F|_E$ extends by meridional filling to a diffeomorphism
$\psi$ of $(S^1\times S^2,\nu k,k)$. Extend $\psi^{-1}$ over
$S^1\times B^3$ by \cite{LP} and pull back the target attaching
diagram before attaching either two-handle. This takes the framed
image of $\gamma$ to the original zero-framed $\gamma$ and
changes $\mathsf Q(k)$ only by reparametrizing $\nu k$.
On both sides $\gamma$ cancels $C$. Indeed, surgery on the
zero-framed Hopf pair $C,\gamma$ restores the original marking on
the exterior of $C$, since eliminating its zero-framed meridian
gives the meridional filling of $C$. The source knot is
$\mathsf P(K)$ and the target knot $J$ is the image of $\mathsf Q$
in a solid torus with companion $K$. The source generator has
square zero and $H_2(T)=0$, so the intersection form gives framing
zero on $J$. The two kernels rule out any companion twist.
Reversing $K=T(2,2m+1)$ in $S^3$ does not change its knot type.
Yasui's concordance \cite[Remark~4.2(3)]{Yasui} for $Q_{0,0}$
therefore gives $g_4(J)=g_4(K)$.

All these operations take place on the original diagram and its
boundary. The sum ball in $V$ may be placed away from
them, and extending a boundary isotopy uses only a collar. This
proves \eqref{eq:traces}.

For a knot $J$, let $g^0_{\rm sh}(J)$ be the least genus of a
closed, connected, smoothly embedded oriented surface generating
$H_2(X_0(J);\Z)$. We use Yasui's Stein adjunction inequality
\cite[Theorem~2.2]{Yasui}, which follows from the relative
adjunction inequality of Akbulut and Matveyev
\cite[Corollary~2.1]{AMAdj}. See also
\cite[proof of Theorem~4.1]{Yasui}. In the
standard contact three-sphere take the positive two-strand front
for $K=J_m$, with
$(\operatorname{tb},\operatorname{rot})=(2m-1,0)$. Stabilize
positively $2m-1$ times to obtain $(0,2m-1)$. Apply the
winding-one Legendrian Mazur pattern of \cite[Figure~14]{Yasui}.
The calculation in the proof of Yasui's Theorem~4.1 first gives
$\operatorname{tb}=2$ and $|\operatorname{rot}|=2m-1$. Stabilize
once with the sign that increases $|\operatorname{rot}|$. The
untwisted $\mathsf P(K)$ then has $\operatorname{tb}=1$ and
$|\operatorname{rot}|=2m$. The zero-trace
is therefore Stein. Its generator has square zero and the
absolute Chern evaluation is $2m$. Stein adjunction gives
\[
       2g-2\ge 2m,\qquad g^0_{\rm sh}(\mathsf P(K))\ge m+1 .
\]
The standard Seifert surface for
$K=J_m=T(2,2m+1)$ has genus $m$. Thus
$g_4(J)=g_4(K)\leq m$.
Capping a surface for $J$ by the handle core gives a generator in
$X_0(J)$. Take the sum with $T$ off this surface. It still generates
since $T$ is a homology sphere, and its pullback by \eqref{eq:traces}
violates adjunction on $X_0(\mathsf P(K))$.

\end{proof}

The torus knot in the preceding proof also allows us to
recognize the auxiliary boundary among the prime factors.

\begin{lemma}\label{lem:prime}
The pairs of Proposition~\ref{prop:stable} can be chosen in an
infinite family $U_n,V_n,b_n$ whose common boundaries $Y_n$ are
irreducible, admit no orientation-reversing diffeomorphisms and
are pairwise nonhomeomorphic even without orientations.
\end{lemma}
\begin{proof}
Use every sufficiently large parameter $n$ in place of $m$ in
the proof of Proposition~\ref{prop:stable}. The JSJ decomposition
there has two hyperbolic pieces, the product of a pair of pants
with a circle, and a unique Seifert piece with one boundary torus,
the exterior of $T(2,2n+1)$. In particular any homeomorphism
preserves this last piece up to isotopy by uniqueness of the JSJ
decomposition. We check both assertions on that piece.

Put $q=2n+1$. The two solid tori of the torus knot presentation
give the group $\langle a,b\mid a^2=b^q\rangle$. The element
$a^2=b^q$ is represented by the torus parallel of the knot and
generates the center, since the quotient $C_2*C_q$ has trivial
center. The abelianization of this quotient has order $2q$,
which recovers $n$. In the meridian and preferred longitude
basis $(\mu,\lambda)$ this central slope is $d\mu+\lambda$,
where $|d|=2q$, by the torus framing. The boundary inclusion
is injective on fundamental groups. Thus a self-homeomorphism
preserves this slope up to sign and also preserves $\Z\lambda$,
the kernel on first homology. If it reversed orientation its
boundary action would be
\[
      \mu\longmapsto e\mu+k\lambda,\qquad
      \lambda\longmapsto-e\lambda,\qquad e=\pm1.
\]
The central slope condition gives $dk=2e$, impossible since
$|d|>2$. An orientation reversal of $Y_n$ would restrict to one
of this piece. This proves the lemma.
\end{proof}

Use $Y_n=\bd U_n$ as the marking for both fillings, with
$b_n^{-1}$ on $\bd V_n$. We shall need all four marked gluings,
including the two ordinary doubles.
\[
 \langle U_n,U_n\rangle\cong\langle U_n,V_n\rangle
 \cong\langle V_n,U_n\rangle\cong\langle V_n,V_n\rangle\cong S^4 .
\]
Proposition~\ref{prop:stable} and orientation reversal give the
mixed gluings. Each filling has one one-handle and one two-handle.
Delete a ball in the zero-handle. The attaching word generates
the infinite cyclic group up to sign, so Lemma~\ref{lem:interval}
gives a product upon reflection. Capping the ends gives the
ordinary double.

\begin{lemma}\label{lem:decorate}
Let $A,B$ be contractible Stein domains with common oriented
boundary $M$ and $X_{a_0}(A,B)\cong S^4$. Fix $r\ge3$. At each
of $r$ positions take $L_i,R_i\in\{U_n,V_n\}$, and put
\[
 P=A\bs L_1\bs\cdots\bs L_r,\qquad
 Q=B\bs R_1\bs\cdots\bs R_r .
\]
Suppose $Y_n$ is absent from the unoriented prime decomposition
of $M$. Then the following hold.
\begin{enumerate}
\item Extending any marking $a\colon\bd A\to\bd B$ by matching
the $r$ positions in any order in the given markings preserves
the closed gluing. Here the matching permutes the attaching balls
on the central three-sphere.
\item Every self-diffeomorphism of either filling preserves, in
its boundary permutation, the set of positions filled by $U_n$.
\item If $P$ has more copies of $U_n$ than $Q$, then $P,Q$ are
absolutely exotic. For fixed choices of the two lists of letters
the common boundaries are pairwise nonhomeomorphic as $n$ varies.
\end{enumerate}
\end{lemma}
\begin{proof}
The sums are contractible Stein domains by attachment of Stein
one-handles. Realize the matching by an isotopy of the central
three-sphere carrying the parametrized balls to their partners.
This extends over the central four-ball. Now apply \eqref{eq:factor}
and the four gluings above. Their common boundary is
$M\ns(\#^r Y_n)$. The relative classification of contractible
four-manifolds gives a homeomorphism
\cite[footnote to Theorem~1.16]{MS}. Prime uniqueness and
Lemma~\ref{lem:prime} exclude orientation reversal and distinguish
these boundaries for different $n$.

Consider a diffeomorphism from either sum to itself or to the
other sum. Split $A,B$ along their prime boundary factors as in
Section~\ref{sec:sums}. The $r$ occurrences of $Y_n$ must map
among themselves. Suppose one filled by $U_n$ goes to one filled
by $V_n$. By Lemma~\ref{lem:slides} we can realize this match of
punctured boundaries and write the diffeomorphism as
\[
                 F\colon U_n\bs C\longrightarrow V_n\bs D .
\]
Use the original marking $a_0$ and the positionwise identifications
to glue the source to the opposite sum, using the inverse marking
if the source is $Q$. Remove the partner of the chosen $U_n$
from that opposite sum and call the remaining filling $R$.
The complementary marking $d\colon\bd C\to\bd R$ gives
$X_d(C,R)\cong S^4$ by \eqref{eq:factor}, since both the full
gluing and the removed pairing are standard. This choice of $d$
is independent of the complementary map $c$ induced by $F$.

Lemma~\ref{lem:cap} gives $U_n\cong V_n\ns X_{dc^{-1}}(D,R)$.
Both $D$ and $R$ are contractible, so the closed summand is a
homotopy sphere. This contradicts Proposition~\ref{prop:stable}.
For a self-map the inclusion of the finite set of $U_n$ positions
in itself is equality. For a map from $P$ to $Q$ the asserted
strict inequality in their numbers makes such an inclusion
impossible.
\end{proof}

\begin{proof}[Proof of Theorems~\ref{thm:main} and~\ref{thm:list}]
In Lemma~\ref{lem:finite} include the standard sphere at index
zero. Apply Lemma~\ref{lem:decorate} with $r=3$, all $L_i=U_n$
and all $R_i=V_n$. Only finitely many $n$ are excluded. Extend
each $a_i$ by the three copies of $b_n$. This proves
Theorem~\ref{thm:list}. The two entries $S^4,\Sigma$ give
Theorem~\ref{thm:main}.
\end{proof}

\begin{remark}
Inequivalent markings can give the same smooth four-sphere.
By Theorem~\ref{thm:main}, an exotic four-sphere exists if and
only if some absolutely exotic pair of contractible Stein domains
admits both a standard and an exotic gluing.
\end{remark}

\section{Powers of one boundary diffeomorphism}\label{sec:cyclic}

\subsection{The free cyclic action}

Melvin and Schwartz \cite[Theorem~3.1 and Remark~3.2(a)]{MS}
realize a prescribed finite list by powers of a cork twist and
explain how to make the cork and its complement Stein. Auckly,
Kim, Melvin and Ruberman \cite[\S2]{AKMR} construct equivariant
corks and give an example of a free boundary involution. In our work
with Park \cite[\S4.4]{AAPY}, the list repeats periodically although
the boundary map has infinite order in the mapping class group.
Here the action is free of order $m$. We distinguish all $m$
gluings up to diffeomorphisms of the two fixed, absolutely exotic
Stein fillings, including gluings that yield the same sphere.

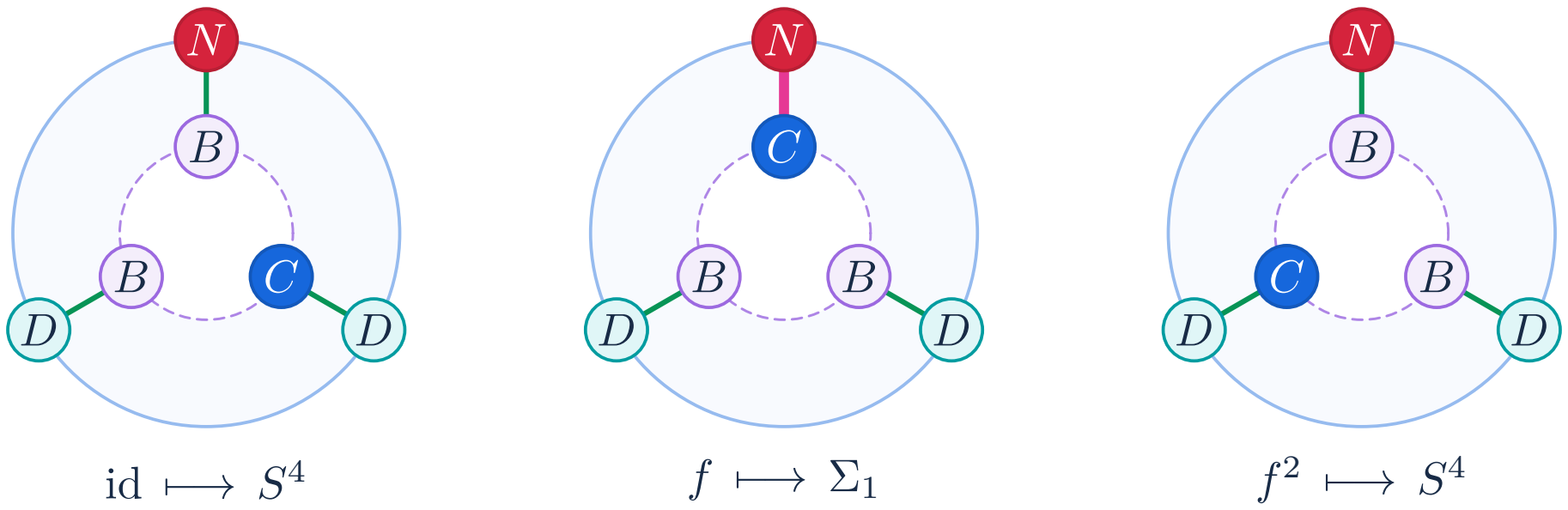
\begin{figure}[htbp]
\centering
\begin{tikzpicture}[sg]
\foreach \k in {0,1,2}{
 \begin{scope}[shift={({4.45*\k},0)}]
  \fill[SGblue!3] (0,0) circle (1.49);
  \fill[white] (0,0) circle (.667);
  \draw[SGblue!45,line width=.7pt] (0,0) circle (1.49);
  \draw[SGpurple!65,sgback] (0,0) circle (.667);
  \foreach \i in {0,1,2}{
    \pgfmathtruncatemacro{\q}{mod(\k+\i,3)}
    \pgfmathtruncatemacro{\ang}{90-120*\i}
    \ifnum\k=1 \ifnum\i=0
        \draw[SGpink,line width=2.2pt] (\ang:.667)--(\ang:1.49);
      \else \draw[SGgreen,line width=1.15pt] (\ang:.667)--(\ang:1.49);\fi
    \else \draw[SGgreen,line width=1.15pt] (\ang:.667)--(\ang:1.49);\fi
    \ifnum\i=0 \node[sgn] at (\ang:1.49) {$N$};
    \else \node[sgd] at (\ang:1.49) {$D$};\fi
    \ifnum\q=1 \node[sgc] at (\ang:.667) {$C$};
    \else \node[sgb] at (\ang:.667) {$B$};\fi
  }
  \ifnum\k=1
    \node at (0,-1.90) {$f\,\longmapsto\,\Sigma_1$};
  \else
    \ifnum\k=0 \node at (0,-1.90) {$\id\,\longmapsto\, S^4$};
    \else \node at (0,-1.90) {$f^2\,\longmapsto\, S^4$};\fi
  \fi
 \end{scope}
}
\end{tikzpicture}
\caption{The orbit for $m=3$ and $j=1$. The inner labels are pulled back by $f^k$.
Only in the middle do $N$ and $C$ lie on the same radius.}\label{fig:orbit}
\end{figure}

We use a rotation of $S^3$ and reserve one orbit of balls for
each nonzero residue $j$. At these balls we take connected sums
with copies of the common boundary of $N_j,D_j,B_j,C_j$. The
markings allow us to rotate the punctured boundaries even though
the fillings may differ. In Figure~\ref{fig:orbit}, $N$ meets $C$
only after one step. Compare the pinwheel construction of Melvin
and Schwartz \cite[Definition~1.13]{MS}.
For $m=3$, Corollary~\ref{cor:orbitfiber} gives a fiber sum
description with fixed normal circle maps.

\begin{lemma}\label{lem:equivariant-boundary-sum}
Let $\rho$ be a free orientation-preserving action of $\Z/m$ on a
closed oriented three-manifold $M$.  Suppose that a collection of
parametrized three-balls in $M$ is a disjoint union of free
$\rho$-orbits.  If the balls in each orbit are replaced by marked
copies of one punctured closed oriented three-manifold, using the
transported parametrizations, then $\rho$ extends to a smooth free
order-$m$ action on the resulting connected sum.  On every inserted
orbit the action shifts the marked copies by the identity map.
\end{lemma}
\begin{proof}
Use product collars of the boundary spheres determined by the ball
parametrizations.  On the complement of the balls retain $\rho$, and
on the inserted punctured manifolds use the identity in the markings
while shifting each copy to the next.  These maps agree on the
product collars, so they define a smooth action.  Its $m$th power is
the identity.  A point in the complement of the collars has a free
orbit because either it lies in the original free action or it moves
to a different inserted copy.  In a collar the same conclusion
follows from the free permutation of its boundary-sphere component.
Thus every nonidentity element acts without fixed points.
\end{proof}

\begin{proof}[Proof of Theorem~\ref{thm:cyclic}]
For $1\le j<m$ use the four marked fillings
$N_j,D_j,B_j,C_j$ of Lemma~\ref{lem:four} for $\Sigma_j$
and denote their common oriented boundary by $Y_j$.
For a standard entry one may take four copies of $B^4$.

Start with a central four-ball on each side. On the common $S^3$
take the free rotation
\[
       (z,w)\longmapsto(\zeta z,\zeta w),\qquad
               \zeta=\exp(2\pi i/m).
\]
Choose $m-1$ disjoint orbits of small closed three-balls, and transport
their parametrizations by this rotation. In orbit $j$, index the
positions by $x\in\Z/m$ in the direction of rotation. At position $x$
join the following summands to the central balls by Stein one-handles.
\[
 \begin{array}{c|cc}
   &\text{distinguished position}&\text{all other positions}\\ \hline
    P\text{ side}& N_j\ (x=0)&D_j\\
    Q\text{ side}& C_j\ (x=j)&B_j .
 \end{array}
\]
For later reference, put
\[
 A_{j,x}=\begin{cases}N_j&x=0,\\D_j&x\ne0,\end{cases}
 \qquad
 B_{j,x}=\begin{cases}C_j&x=j,\\B_j&x\ne j.\end{cases}
\]
Reading $k$ modulo $m$, orbit $j$ contributes
\begin{equation}\label{eq:orbit-calculation}
 \mathop{\#}_{x\in\Z/m}\langle A_{j,x},B_{j,x+k}\rangle
 \cong
 \begin{cases}
   \Sigma_j,&k=j,\\
   S^4,&k\ne j.
 \end{cases}
\end{equation}
Use the markings to put a copy of the same punctured $Y_j$ at
each position. In these coordinates $f$ shifts each copy to the
next by the identity and rotates the central part. Parametrized
collars give the action of Lemma~\ref{lem:equivariant-boundary-sum}.

For the $k$th power, a source at $x$ meets the target at $x+k$.
The rotation on the central part extends across the central ball.
Cutting along the joining spheres as in \eqref{eq:factor} therefore
takes the connected sum of the entries in \eqref{eq:triplegluing}.
Formula~\eqref{eq:orbit-calculation} proves \eqref{eq:cyclic} before
the additional summands are introduced.

\smallskip
\noindent\emph{Distinguishing the markings.}
Call the two sums constructed so far $A,B$, with the zero-power
identification $a_0$. Choose $n$ as in Lemma~\ref{lem:decorate}.
Add $m$ more free orbits, with every position marked by $Y_n$.
On the first $m-1$ put $U_n$ at the positions in the following
table and $V_n$ at all other positions. The last row describes
the remaining orbit.
\[
\begin{array}{c|cc}
 \text{orbit}&\text{positions of }U_n\text{ on }P&
                 \text{positions of }U_n\text{ on }Q\\ \hline
 j,\ 1\le j<m & -j,-(j+1),\ldots,-(m-1)&0\\
 m & \text{all}&\text{none}
\end{array}
\]
Here and below positions are read modulo $m$. The action still
shifts each orbit by one in its marking. The two sums $P,Q$
have respectively $m+m(m-1)/2$ and $m-1$ copies of $U_n$.
Since $r=m^2\ge4$, Lemma~\ref{lem:decorate} applies, even for
$m=2$. It gives absolute exoticity and leaves every entry of
\eqref{eq:cyclic} unchanged.

Let $\mathcal U_P,\mathcal U_Q$ be the two sets of $U_n$
positions. A boundary identification $g$ induces a bijection
$\sigma_g$ of the $Y_n$ factors as in the proof of
Lemma~\ref{lem:slides}.
Put
\[
                 N(g)=|\sigma_g(\mathcal U_P)\cap\mathcal U_Q|.
\]
By Lemma~\ref{lem:decorate}, precomposition and postcomposition
by extendible maps preserve $N(g)$. For $g_k=\beta^{-1}f^k\alpha$
the position going to zero is $-k$. In orbit $j<m$ this contributes
one precisely when $j\le k$, for $0\le k<m$. Orbit $m$ contributes
zero. Hence
\[
                         N(g_k)=k\qquad(0\le k<m).
\]
This proves the double coset assertion. An extension of $f^k$
over either side would make $g_k$ equivalent to $g_0$. Finally,
only finitely many $n$ were excluded and the common boundaries
are distinguished by Lemma~\ref{lem:decorate}.
\end{proof}

For the constant list, identify each $X_{g_k}(P,Q)$ with $S^4$.
An ambient diffeomorphism taking one splitting to another cannot
exchange the sides, since $P,Q$ are absolutely exotic. It cannot
reverse orientation while preserving the sides, since their common
boundary is chiral. Its restrictions would therefore give an
equivalence of the two markings. Any change of marking
extends homeomorphically across a contractible side
\cite[footnote to Theorem~1.16]{MS}. Thus the resulting copies of
$M$ in $S^4$ are topologically equivalent and smoothly inequivalent,
even as unparametrized hypersurfaces.

\subsection{A relative threefold-sum model}
The rotation in Figure~\ref{fig:orbit} permutes punctured
three-manifolds. In the pinwheel of Fintushel and Stern
\cite[\S4]{FS}, the pieces meet along circle bundles over
punctured surfaces. For $m=3$ we can vary the power of the
rotation while fixing all the circle bundle identifications.

In the smooth version of Symington's threefold sum \cite{Sym},
each piece contains two oriented surfaces meeting in one positive
point. We pair the second surface in each piece with the first
in the next, cyclically. Equal genera and a sum of normal Euler
numbers equal to $-1$ in each pair suffice for existence
\cite[Proposition~3]{FS}. McDuff and Symington
\cite[Propositions~1.2 and~1.6]{McDuffSymington} relate the two
orders of symplectic summation and show how to transfer a blowup
across a sum. To specify our gluing maps, including the filling
of the central torus, we blow up a curve in the central fiber
of a family realizing an ordinary fiber sum.

\begin{theorem}\label{thm:threefold}
Let $Z=X\ns_{A=B}Y$ be a smooth fiber sum of closed connected
oriented four-manifolds along closed connected oriented surfaces.
Fix an oriented identification $A=B$ and a pairing
$N_{A/X}\otimes N_{B/Y}\cong\underline{\mathbb C}$ defining the sum.
Suppose a closed connected oriented surface $C\subset Y$ meets
$B$ transversely in one positive point $p$.  Let $p_A\in A$ be the
point corresponding to $p$ under the fixed identification, and blow
up $X$ at $p_A$,
with exceptional sphere $E$ and proper transform $\widetilde A$.
Let $R=\mathbb P(N_{C/Y}\oplus\mathcal O_C(-p))$ parametrize
lines, let $S=\mathbb P(N_{C/Y})$ and let $F$ be the fiber over $p$.
Choose parametrized tubular neighborhoods compatible with the fixed
normal-bundle pairing. Form the threefold sum by pairing
\[
 \widetilde A\longleftrightarrow B,\qquad
 C\longleftrightarrow S,\qquad F\longleftrightarrow E,
\]
using the normal-circle reversals induced by the degeneration in the
proof.  Then the threefold sum of
\[
 (\widetilde X,E,\widetilde A),\qquad (Y,B,C),\qquad (R,S,F)
\]
is diffeomorphic to $Z$. With collars identified as prescribed,
the map is the identity on
\[
 X\setminus\Int\nu A
 \quad\text{and}\quad
 Y\setminus\Int\nu(B\cup C).
\]
\end{theorem}

\begin{proof}
Choose complex structures on the oriented surfaces $A=B$ and $C$,
and compatible complex-line structures on
$N_{A/X}$, $N_{B/Y}$ and $N_{C/Y}$, so that the prescribed pairing
\[
        N_{A/X}\otimes_{\mathbb C}N_{B/Y}
              \cong\underline{\mathbb C}
\]
is complex linear. In the paired normal bundles take $xy=t$ for
$x\in N_{B/Y}$, $y\in N_{A/X}$ and $t$ in a small disk. On the two
outer collars use $(x,t)$ and $(y,t)$ to join this family to the
product families on the exteriors. These choices supply only the
smooth local models for the sum and blowup; no integrable complex
structure on $X$ or $Y$ is required. For $t\ne0$ the substitution
$y=t/x$ gives $Z$.
In the central fiber $X=\{x=0\}$ and $Y=\{y=0\}$. Choose a
coordinate $z$ on $B$ at $p$ and straighten $C$ to $y=z=0$.

Blow up the total space along $C$. Away from $p$ use the normal
bundle of $C$ in $Y$ and the parameter $t$. Near $p$ use the
normal coordinates $(z,y)$, choosing the tubular map in $Y$ to
agree with $z$ on the overlap. The change $(z,y)\mapsto(z,xy)$
over the annulus in $C$ is complex linear. On the second normal
line $dt(\partial_y)=x$, so $dt$ has one simple zero as a section
of its dual. This gives the line $\mathcal O_C(-p)$ of degree
$-1$ and hence the exceptional divisor $R$. For a $(-1)$-curve
in a complex degeneration this is the blowup in the $1$-throw
of Ciliberto and Miranda \cite[\S4.1]{CM}.

The charts $y=zv$ and $z=yu$ have equations $xzv=t$ and $xy=t$,
respectively. In the first chart $x=0$, $v=0$ and $z=0$ give
$\widetilde X$, $Y$ and $R$. Thus $Y$ meets $R$ in $S$ and
$\widetilde X$ meets $R$ in $E=F$. Since
$N_{S/R}=N_{C/Y}^*\otimes\mathcal O_C(-p)$, the paired squares are
\[
 (A^2-1,B^2),\qquad(C^2,-C^2-1),\qquad(0,-1).
\]
Over each punctured double curve we absorb the nonzero factor
into a normal coordinate. For fixed base point the new normal angles sum to
$\arg t$, giving the required reversal of the normal circles. In a polydisk about
the triple point, for small $t>0$ the logarithmic radii fill a
triangle in the plane where their sum is $\log t$. The free
angles $\arg x,\arg z$ and the relation $\arg v=-\arg x-\arg z$
give the central $T^2\times D^2$. Its meridian follows the boundary
of that triangle at fixed $\arg x,\arg z$. The three edges correspond
to the three normal-circle identifications above.
Blowing down is the identity over $t\ne0$ and on the stated exteriors.
\end{proof}

For the construction of Theorem~\ref{thm:cyclic} with $m=3$, let
$G_i(k)$ be the connected sum, over all orbits, of the gluings
from position $i$ on the $P$ side to $i+k$ on the $Q$ side.
Include all the auxiliary orbits. Only $G_0(k)$ can be nonstandard,
since only position zero carries $N_j$. In the threefold sum of
Theorem~\ref{thm:threefold} take one ball in each piece off the
summing surfaces. Join the balls by thin tubes along a tree of
arcs in $Z$. Their union, after rounding, is a ball $U$.

\begin{cor}\label{cor:orbitfiber}
Form $Z_k$ by summing the three pieces in order with $G_i(k)$
in the chosen balls, keeping the threefold gluing fixed. There is
a fixed embedding of $P$ in $\Int U$ for which regluing by
$\alpha^{-1}f^k\alpha$ gives
$Z_k$ relative to $Z\setminus\Int U$. Moreover $Z_k$ and $Z_\ell$
are diffeomorphic relative to this exterior if and only if
$\Sigma_k\cong\Sigma_\ell$.
In particular each gluing \eqref{eq:cyclic} for $m=3$ admits a
threefold sum presentation of paired genera $g,0,0$ reducing to
a single genus $g$ fiber sum, for every $g\ge0$.
\end{cor}
\begin{proof}
The tubes join the three punctured summands along a tree.
Capping $\bd U$ thus gives
$G_0(k)\ns G_1(k)\ns G_2(k)\cong\Sigma_k$ by
\eqref{eq:factor} and \eqref{eq:cyclic}.
On the other hand, remove a coordinate ball in $-Q$ from
$X_{\beta^{-1}\alpha}(P,Q)\cong S^4$ and identify the remaining
ball with $U$. The map from the boundary of the reinserted
$P$ to its former $P$-side marking is $\alpha^{-1}f^k\alpha$.
Composing on the left with $\beta^{-1}\alpha$ gives
$\beta^{-1}f^k\alpha$, hence a puncture of the same $\Sigma_k$. These identifications
can be made relative to $\bd U$. Indeed, after capping, an ambient
isotopy carries the image of one coordinate ball onto the other. The
remaining discrepancy on their boundary is an orientation-preserving
self-diffeomorphism of $S^3$. By Cerf's theorem \cite{Cerf}, it is
isotopic to the identity. Absorb the inverse isotopy in the collar
on the punctured side, making the map the identity near $\bd U$. Conversely a relative diffeomorphism extends across the cap.

Take $X=S^4$, a genus $g$ surface $A$ in a three-ball,
$Y=A\times S^2$, $B=A\times\{q\}$ and $C=\{a\}\times S^2$.
The product marking replaces $A\times D^2$ by itself, so $Z=S^4$
and $R=\mathbb F_1$. At each sum ball the family is a submersion, hence locally a
product. Moving the last ball to the $Y$ side in a nearby fiber
gives, with $G_i=G_i(k)$,
\[
 \Sigma_k\cong G_0\ns_{A=B}\bigl((A\times S^2)\ns G_1\ns G_2\bigr).
\]
\end{proof}

Capping recovers $\Sigma_k$ because the exterior is fixed.
Forgetting the exterior gives $Z_k\cong Z\ns\Sigma_k$ and
leaves the cancellation question open. For $Z=S^4$ the sums admit no symplectic
form, since $H^2(\Sigma_k;\mathbb R)=0$.

The braided double section $T_\beta$ of Akhmedov and Park
\cite[\S3]{APodd} meets a fiber of $T^2\times T^2$ in two positive
points. Blowing up one of them gives a pair $B,C$ as in
Theorem~\ref{thm:threefold}. The proper transforms are tori of
square $-1$ meeting once positively. Smoothing their intersection
recovers the genus-two surface of square zero in \cite{APodd},
since the two operations have disjoint supports.

For the branch surfaces associated with the pieces $M_K\times S^1$
in the earlier sums of Akhmedov and Park \cite{APsmall},
see Akhmedov \cite{AkBraids}.
In Sections~\ref{sec:corner} and~\ref{sec:comparison}
we compare the half-twist and the full twist of \cite[\S2.1]{Geom}
with the monodromy of Akhmedov's cyclic double section
\cite[Proposition~2.1]{AkRuled} and the twist about two holes
in \cite[Lemma~5.1]{AkStein}, respectively. On the ordered cover,
the loop inducing the full twist lifts to meridians of faces
$13$ and $23$ in the model of Alp\"oge-Claude \cite{AC}.

\section{A conditional scalar-curvature application}\label{sec:scalar}

In Theorem~\ref{thm:scalar} we use two decompositions of $X_L$.
Cutting along the three-torus around the core recovers the marked
exterior. We use the filling slope to compute the homotopy type
and the collar geometry to bound the phase energy. Under the
hypotheses of the theorem, the appendix computes the degree.
Theorem~\ref{thm:cyclic} then realizes $X_L$ as a union of Stein
domains along the homology sphere $M$.

\subsection{The marked filling and its homotopy type}\label{subsec:inputs}
We use the marked exterior, filling slope, oriented chain relations
and stratum decomposition of Alp\"oge-Claude
\cite[Lemma~2.15, Definition~2.17, \S\S3.4-3.7,
Proposition~3.8, Remark~3.9, Lemma~3.10 and Appendix~C]{AC}.
These are the topological data in \textup{(H1)}. In particular,
we use cyclicity, the specified generator, the vanishing of the
fiber $\mu$ and the face relations below. We deduce the order
of the group and the image of the filling meridian.

\begin{lemma}\label{lem:XL-homotopy-sphere}
For every marked datum used below, the closed filling $X_L$ is a
smooth homotopy four-sphere.
\end{lemma}
\begin{proof}
By \cite[Proposition~3.7]{AC}, the exterior $E_F$ has cyclic
fundamental group. The meridian of the attached $T^2\times D^2$ is
$3z-\delta$.
We compute its image in the exterior group. In additive
notation let $X,J,Z_0,Y,T$ denote $x_1,\hat j,\hat z,\hat y,\hat t$
of Proposition~3.8. The double jump at face $25$ and chains
(K), (C), (P) give
\[
 2J+X=0,\quad J+Z_0+T+X=0,\quad Y+Z_0=0,\quad 2Y-T=0 .
\]
The last two equations give $Y=-Z_0$ and $T=-2Z_0$. Substituting
$X=-2J$ in the second gives $J=-Z_0$, hence $X=2Z_0$.
This computation requires no division. The original generator
lies in $J+\langle X\rangle\subset\langle J\rangle$, so $J$
also generates.
The oriented chains (M) and (D) give $z=Z_0$ and
$\delta=X-T=4z$. In particular the sign of the angle in (K)
is essential. The fiber
$\mu$ maps to zero. Thus the image of $3z-\delta$ in the
exterior group is $-z$. The boundary group surjects onto the group
of the attached $T^2\times D^2$ with kernel generated by the
meridian, so van Kampen kills the exterior group.
In the marked decomposition, the two copies
of the main piece contribute $2+2$ to the Euler characteristic
upstairs. The other strata have circle factors. Deleting a
torus tube, taking the free quotient of order two, and filling
gives $\chi=2$. Duality and the universal coefficient theorem
now imply that the middle homology is zero, including torsion.
Hurewicz gives a degree-one map from $S^4$ and the homology
form of Whitehead's theorem makes it a homotopy equivalence.

Since $H_2(X_L)=H_1(X_L)=0$, excision and the Thom isomorphism
give
\[
 H_0(T^2)\cong H_2(X_L,E_F)
          \xrightarrow[\cong]{\partial} H_1(E_F).
\]
A normal disk goes to $3z-\delta=-z$ in the exterior. Thus
$\pi_1(E_F)$, already cyclic, is infinite cyclic generated by $z$.
\end{proof}

\subsection{Analytic hypotheses for the scalar curvature obstruction}

Under \textup{(H1)}, Lemma~\ref{lem:neck} gives the geometric
data and a lower bound for the phase energy. Proposition~\ref{prop:test}
uses this bound, the tube estimates and \textup{(H2)-(H5)} to
exclude nonnegative scalar curvature. We fix the analytic thresholds
before choosing $L$. All subsequent arguments concern a single
marked filling $X_L$.

Table~\ref{tab:inputs} indicates where we use each hypothesis.
Appendices~A-J of \cite{AAYAnalyticAppendix} state the hypotheses
in full and identify the corresponding results of
Alp\"oge-Claude \cite{AC}.

\begin{table}[!ht]
\caption{Geometric and analytic hypotheses for Theorem~\ref{thm:scalar}.}
\label{tab:inputs}
\centering
\begingroup\footnotesize
\setlength{\tabcolsep}{3pt}
\renewcommand{\arraystretch}{1.14}
\noindent
\begin{tabular}{@{}c>{\raggedright\arraybackslash}p{.31\linewidth}>{\raggedright\arraybackslash}p{.27\linewidth}>{\raggedright\arraybackslash}p{.22\linewidth}@{}}
\hline
\textcolor{SGink}{\textbf{Hypothesis}} &
\textcolor{SGink}{\textbf{Mathematical content}} &
\textcolor{SGink}{\textbf{Companion appendix}} &
\textcolor{SGink}{\textbf{Use here}} \\ \hline
(H1) & Marked filling, collar, metric family and tube data &
Appendix~A &
Lemmas~\ref{lem:XL-homotopy-sphere} and~\ref{lem:neck} \\[3pt]
(H2) & Representations, levels, initial equations and energy bounds &
Appendices~B and~C &
Proposition~\ref{prop:test} \\[3pt]
(H3) & Compactness, bubbling, joint system and passive block &
Appendices~B and~D &
Proposition~\ref{prop:test} \\[3pt]
(H4) & Degree construction, orientation and transfer &
Appendices~B and~E &
Proposition~\ref{prop:test} \\[3pt]
(H5) & Cone model, localization and parity calculation &
Appendices~B and~F-J &
Proposition~\ref{prop:test} \\ \hline
\end{tabular}\par
\endgroup
\end{table}

\subsection{The two paths and the phase gap}\label{subsec:criterion}
We use the notation
\[
 \mathrm{Fam}(S,\Omega,C,R,\eta),\qquad
 \mathrm{TP}(S_1,C,R,\vartheta)
\]
for the full family and tube conditions of
\cite[Definitions~14.5-14.9]{AC} used in Appendix~A. These include
bounds on the multiplicities of the charts, the cutoffs and the
metric, as well as conditions on the depth of the tube. Of the two
systems of equations in \textup{(H2)}, the first defines the degree.
The second enters the deformation used to prove vanishing in the
presence of nonnegative scalar curvature.

To exclude solutions of the second system at the initial metric
(condition \textup{(S2)} in the companion appendix), we use the
monodromy of the local K\"ahler forms on $\Omega$.
Let $\mathcal L$ be the real line bundle with local
unit sections $\pm\omega$. Their transition functions are constant
signs. We give $\mathcal L$ the flat connection for which these
sections are parallel. Thus $dU$ below differentiates the scalar
coefficient of $U$ in a local parallel frame, independently of
the Levi-Civita derivative of $\omega$.
Let $\chi=\chi_\omega$ be the cutoff in $\mathrm{Fam}$, with $0\le\chi\le1$,
$|d\chi|\le C$ and $\operatorname{vol}\{\chi\ne1\}\le v$.
For a section $U$ of $\mathcal L$ define
\[
     E_\chi(U)=\int_\Omega\chi^2\bigl(|dU|+1-|U|^2\bigr)\,dV_{g_0}.
\]
Consider a loop along which $\omega$ returns as $-\omega$.
In a parallel frame on the parameter interval the end values
of $U$ are opposite. Hence the total variation of $U$ is at
least twice its maximum norm along the loop. Where this maximum
is small we use the term $1-|U|^2$ instead. Averaging over the
loops gives the phase gap used below.

\begin{lemma}\label{lem:phase}
Let $\gamma_y\colon\mathbb R/\Z\to\Omega$ be a measurable family
of piecewise smooth loops reversing the sign of $\mathcal L$,
with $y$ distributed by a probability measure $\nu$. Suppose that
for all nonnegative measurable $a$,
\begin{equation}\label{eq:annulus}
 \int\!\!\int_0^1 a(\gamma_y(h))
        \max\{1,|\dot\gamma_y(h)|_{g_0}\}\,dh\,d\nu(y)
               \le b^{-1}\int_\Omega a\,dV_{g_0}
\end{equation}
for some $b>0$. Then for every smooth section with $|U|\le1$,
\[
                   E_\chi(U)\ge b-(2C+1)v .
\]
If the loops lie in $\{\chi=1\}$, the bound is $b$.
\end{lemma}
\begin{proof}
In a parallel frame on the parameter interval set
$u=(\chi^2 U)\circ\gamma_y$. Its endpoints are opposite. Splitting
the interval at a maximizer of $|u|$, with maximum $t$, gives
$\int|u'|\ge2t$. Thus
\[
                \int_0^1(|u'|+1-u^2)\,dh\ge2t+1-t^2\ge1.
\]
On writing $A=\{\chi\ne1\}$ the integrand is bounded by
\[
 \max\{1,|\dot\gamma_y|\}
   \left[\chi^2(|dU|+1-|U|^2)+(2C+1)\mathbf1_A\right]\circ\gamma_y.
\]
Here $d\chi=0$ where $\chi=1$. Integrate over $y$ and use
\eqref{eq:annulus}. For the last assertion the term supported
on $A$ can be omitted before using \eqref{eq:annulus}.
\end{proof}

On $X_L$ both the phase gap and the error in the metric may
tend to zero. We need to make the ratio of the error to the
gap arbitrarily small.

\begin{lemma}\label{lem:neck}
Assume \textup{(H1)} and consider the marked torus fillings $X_L$.
There are constants $C\ge1$ and $c>0$, independent of
$R,\eta,\vartheta$ and $L$, with the following property.
Given $R\ge10$ and $\eta,\vartheta>0$, for sufficiently large
geometric length $L$ one can choose $X_L$ and an adapted path on
a single diagonal datum with cocycle signs in $\{1,-1\}$ so that
$X_L$ is a homotopy four-sphere, the conditions
\[
  \mathrm{Fam}(S,\Omega,C,R,\eta),\qquad
  \mathrm{TP}(S_1,C,R,\vartheta)
\]
hold, and at the initial end
\[
             \varepsilon+v\le\eta/L,\qquad E_\chi(U)\ge c/L
                    \quad (|U|\le1).
\]
\end{lemma}
\begin{proof}
We have checked the homotopy type above. Lemma~A.1 of the companion
analytic appendix gives the family and tube and the estimate that the
initial exceptional volume and error have sum at most $\eta/L$.
For the phase estimate, cross the collar between faces $14$
and $24$ and return through a fixed compact subset of the
unglued piece. The collar changes the complex branch by
conjugation, while the return preserves it. Varying the path
over a transverse three-ball gives a measurable family of loops.
The length, Jacobian and multiplicity bounds of
\cite[Lemma~A.1]{AAYAnalyticAppendix}, including those on the return
arcs, give for every nonnegative measurable $a$
\[
 \int\!\!\int_0^1 a(\gamma_y(h))
       \max\{1,|\dot\gamma_y(h)|\}\,dh\,d\nu(y)
       \le C_0L\int_\Omega a\,dV_{g_0}.
\]
Thus \eqref{eq:annulus} holds with $b=(C_0L)^{-1}=c/L$.
The loops lie in $\{\chi=1\}$, so Lemma~\ref{lem:phase} gives the
stated gap.
\end{proof}

\subsection{The degree and the obstruction to extension}
A \emph{phase gap} $\gamma_*$ means $E_\chi(U)\ge\gamma_*$
for all smooth sections with $|U|\le1$. Take $c_*(C)>0$ from
\cite[Lemma~B.1]{AAYAnalyticAppendix}. The following criterion is
\cite[Proposition~B.7]{AAYAnalyticAppendix}.

\begin{prop}\label{prop:test}
Assume \textup{(H2)-(H5)}. Fix $C\ge1$. One can choose $R$ sufficiently large and then
$\eta,\vartheta>0$ sufficiently small so that the following holds. Let $Z$ be a smooth homotopy four-sphere
with an adapted path on a single diagonal datum with cocycle
signs in $\{1,-1\}$. Suppose
\begin{enumerate}
\item $\mathrm{Fam}(S,\Omega,C,R,\eta)$ holds.
\item The initial global admissibility data have phase gap
$0<\gamma_*\le1$ and $\varepsilon+v\le c_*(C)\gamma_*$.
\item $S_1$ has tube data $\mathrm{TP}(S_1,C,R,\vartheta)$.
\end{enumerate}
Then the companion construction defines a degree
$n\equiv2\pmod4$, and $Z$ has no metric of nonnegative scalar
curvature.
\end{prop}

The list of closed manifolds alone gives a weaker restriction
on extensions. It applies to any pair of marked fillings.

\begin{prop}\label{prop:extension-stabilizer}
Let $\alpha,\beta$ mark the boundaries of $P,Q$ by $M$, and
let $f$ be an orientation-preserving diffeomorphism of $M$ of
order $m$. Put
\[
 \lambda(k)=
 \bigl[X_{\beta^{-1}f^k\alpha}(P,Q)\bigr],\qquad k\in\Z/m,
\]
where brackets denote equivalence up to orientation-preserving
diffeomorphism. Define
\[
 \operatorname{Per}(\lambda)=
 \{a\in\Z/m:\lambda(k+a)=\lambda(k)\text{ for every }k\}.
\]
If $\alpha^{-1}f^a\alpha$ extends diffeomorphically over $P$, or if
$\beta^{-1}f^a\beta$ extends diffeomorphically over $Q$, then
$a\in\operatorname{Per}(\lambda)$.
\end{prop}
\begin{proof}
In the first case, precomposing the $k$th gluing map with the
boundary restriction of the extension gives
\[
 (\beta^{-1}f^k\alpha)(\alpha^{-1}f^a\alpha)
       =\beta^{-1}f^{k+a}\alpha
\]
without changing the closed diffeomorphism type.  In the second
case, postcomposition with the extension gives the same equality of
types.  Thus $\lambda(k+a)=\lambda(k)$ for every $k$.
\end{proof}

\begin{proof}[Proof of Theorem~\ref{thm:scalar}]
Take $C,c$ from Lemma~\ref{lem:neck}, with $c\le1$, and choose the
thresholds in Proposition~\ref{prop:test}. The conditions denoted by
$\mathrm{Fam}$ become stronger when the error tolerance is decreased,
so we may choose its threshold $\eta$ to satisfy in addition
\[
                         \eta\le c\,c_*(C).
\]
Apply Lemma~\ref{lem:neck} with the resulting
$R,\eta,\vartheta$. Choose $L$ sufficiently large and fix the
corresponding datum and collar. At the initial end the gap
$\gamma_*=c/L$ satisfies
\[
       \varepsilon+v\le\eta/L
          \le c_*(C)c/L=c_*(C)\gamma_* .
\]
We choose the mass $\Lambda$ only after fixing $L$.

Proposition~\ref{prop:test} excludes nonnegative scalar curvature
on $X_L$, using the passive comparison on the diagonal datum in
\textup{(H3)}. For the smooth distinction alone one can work
entirely on the standard sphere in the vanishing argument.
A diffeomorphism to $S^4$, made orientation preserving by a
reflection if necessary, would transport the datum and its
nonzero degree to $S^4$, where the round metric gives vanishing
by \cite[Lemma~B.5 and Remark~B.6]{AAYAnalyticAppendix}.
Freedman's theorem
\cite{Freedman} gives a homeomorphism. Now apply
Theorem~\ref{thm:cyclic} with $\Sigma_k=X_L$ for $k\in J$ and
$\Sigma_k=S^4$ otherwise.

The double coset assertion follows from Theorem~\ref{thm:cyclic}.
Here $\operatorname{Per}(\lambda)$ is the stabilizer of $J$ under
translation. When this stabilizer is nontrivial,
Proposition~\ref{prop:extension-stabilizer} alone cannot exclude
extensions of its nonzero elements.
\end{proof}

We can also distinguish the gluings by asking which boundary
metrics and mean curvatures occur on the two sides. For this
purpose we take the mean curvature with respect to the inward
normal, so the two signs must be opposite along a smooth gluing.

Identify both boundaries with $M$ as in Theorem~\ref{thm:cyclic}.
For a metric of positive scalar curvature write $h$ for the
induced boundary metric and $H$ for the mean curvature. Denote by
$\mathcal P$ the set of all pairs $(h,H)$ obtained on $P$ and
by $\mathcal Q$ the set of all pairs $(h,-H)$ obtained on $-Q$.
For a boundary diffeomorphism $u$ we use the diagonal pullback
$u^*(h,H)=(u^*h,u^*H)$.
Use the identity gluing to embed $M$ in $S^4$ by $i$.
Let $\mathcal D$ be the pairs induced by positive scalar
curvature metrics on this $S^4$, using the normal into $P$.
Thus $\varnothing\ne\mathcal D\subset\mathcal P\cap\mathcal Q$.

\begin{cor}\label{cor:traces}
For the pairs and action in Theorem~\ref{thm:scalar},
\[
          \mathcal P\cap(f^k)^*\mathcal Q=\varnothing
                         \quad\Longleftrightarrow\quad k\in J.
\]
If $J\cup(-J)$ contains every nonzero residue, the sets
$(f^j)^*\mathcal D$, $0\le j<m$, are pairwise disjoint.
For every $J$ in Theorem~\ref{thm:scalar}, the $m$ parametrizations
$i\circ f^j$ are pairwise equivalent by ambient homeomorphisms
and pairwise inequivalent by ambient diffeomorphisms.
\end{cor}
\begin{proof}
If $k\notin J$, use a round metric on the standard gluing
for $k$ and restrict to the two pieces. Conversely a pair in
the intersection gives metrics of positive scalar curvature
whose tangential metrics match and whose two inward mean
curvatures sum to zero under the gluing by $f^k$.
In boundary normal collars they define an element of the
space of metrics with a corner in \cite[Theorem~4.11]{BH},
with scalar curvature bound zero. That theorem gives a smooth
positive scalar curvature metric on the closed gluing, excluding
$k\in J$.

An intersection of two distinct translates of $\mathcal D$
would give an intersection of $\mathcal D$ with its translate
by a nonzero difference $a$ and also by $-a$. The first assertion
excludes this when $a$ or $-a$ belongs to $J$.
The parametrizations $i\circ f^j$ all have the same unparametrized
image $i(M)$.  Here ambient equivalence of parametrizations means an
orientation-preserving self-map $F$ of $S^4$ satisfying
$F\circ i\circ f^j=i\circ f^\ell$.  Each boundary map extends
homeomorphically over each contractible side by the relative
topological classification used in Section~\ref{sec:proof}, and the
two extensions fit, proving ambient homeomorphic equivalence.  An
ambient diffeomorphism cannot interchange the two sides, since that
would give a diffeomorphism between the absolutely exotic manifolds
$P$ and $Q$.  It must therefore preserve the sides, and its
restriction would extend the nonidentity power $f^{\ell-j}$ over
both fillings, contrary to Theorem~\ref{thm:cyclic}.
\end{proof}

\section{Prescribed inverses and the dual link}\label{sec:disk}

Only the last corollary of this section uses
Theorem~\ref{thm:scalar}. Throughout, a Stein structure on a
compact manifold with boundary means a Stein domain structure
with strictly pseudoconvex boundary.

Let $P,Q$ be compact oriented
contractible smooth four-manifolds, and fix a handle decomposition of
$Q$ with one zero-handle, $\ell$ one-handles and $\ell$ two-handles.
No three- or four-handles occur.  For a boundary marking
$g\colon\partial P\to\partial Q$, let $\Lambda_g$ be the framed link
obtained by pulling the attaching circles of the dual two-handles of
$-Q$ back to $\partial P$.  A disk system bounded by
$i(\Lambda_g)$ is \emph{correctly framed} when the normal framing of
each disk agrees, under $i$ and $g$, with the specified dual
two-handle framing.

Let $D_g$ be $P$ with the dual two-handles attached. Turning $-Q$
upside down gives
\begin{equation}\label{eq:Dg-splitting}
             \Sigma=X_g(P,Q)=D_g\cup H_\ell,\qquad
             H_\ell=\copyof{(S^1\times B^3)}{\ell}.
\end{equation}
The following extension observation removes the boundary marking from
the residual exterior.

\begin{lemma}\label{lem:inverse-extension}
Let $T$ be an oriented smooth homotopy four-sphere. Every
orientation-preserving diffeomorphism of
\(\partial(T^\circ\bs H_\ell)\) extends to a diffeomorphism of
\(T^\circ\bs H_\ell\).
\end{lemma}
\begin{proof}
Identify $T^\circ\bs H_\ell$ with the interior connected sum
$H_\ell\ns T$. By Laudenbach and Po\'enaru \cite{LP} when
$\ell>0$, and by Cerf's theorem \cite{Cerf} when $\ell=0$, the
boundary map extends to a diffeomorphism
$F\colon H_\ell\to H_\ell$. Choose a coordinate ball
$B\subset\Int H_\ell$ for the connected sum. Two oriented
coordinate balls in the connected manifold $H_\ell$ are ambiently
isotopic.  By isotopy extension, after composing $F$ with an ambient
isotopy supported in $\Int H_\ell$, we may therefore assume that
$F(B)=B$. Conjugating
$F|_{\partial B}$ by the connected-sum gluing gives an
orientation-preserving self-diffeomorphism of $\partial T^\circ$.
Cerf's theorem gives $\pi_0\operatorname{Diff}^+(S^3)=0$, so this map is isotopic
to the identity.  Extend the isotopy through a boundary collar of
$T^\circ$, making it the identity on the inner end of the collar.
Straighten both maps in collars. The two extensions now fit
across the connected-sum three-sphere.
\end{proof}

\begin{proof}[Proof of Theorem~\ref{thm:disk}]
In the forward implication below, the cores of the dual two-handles
form a correctly framed disk system: their normal framings restrict to
the attaching framings defining $\Lambda_g$, and both the marking $g$
and the ambient diffeomorphism preserve this framed-link data.

Suppose first that $\Sigma\ns T\cong S^4$. Take the connected sum with
$T$ in the interior of the one-handlebody in
\eqref{eq:Dg-splitting}. Then
\[
       \Sigma\ns T
          \cong D_g\cup(T^\circ\bs H_\ell).
\]
Under a diffeomorphism to $S^4$, the copy of $P\subset D_g$ gives an
embedding $i$, and the cores of the dual two-handles give the disk
system $\Delta$ in $E_i$. Its residual exterior is precisely
$T^\circ\bs H_\ell$.

Conversely, the disk neighborhoods identify $D(i,\Delta)$ with $D_g$,
so the ambient sphere has a decomposition
\[
             S^4=D_g\cup R(i,\Delta),\qquad
             R(i,\Delta)\cong T^\circ\bs H_\ell.
\]
Compare its boundary identification with the one in
\eqref{eq:Dg-splitting}, after taking the connected sum with $T$ in
$H_\ell$. Their difference is a self-diffeomorphism of the boundary
of $T^\circ\bs H_\ell$. Lemma~\ref{lem:inverse-extension} extends it
over the residual side. Hence
\[
       S^4\cong D_g\cup(T^\circ\bs H_\ell)
             \cong (D_g\cup H_\ell)\ns T
             =\Sigma\ns T. \qedhere
\]
\end{proof}

The proof is summarized by the three marked decompositions
\begin{equation}\label{eq:three-residual-decompositions}
 \Sigma=D_g\cup H_\ell,\qquad
 \Sigma\ns T=D_g\cup(T^\circ\bs H_\ell),\qquad
 S^4=D(i,\Delta)\cup R(i,\Delta).
\end{equation}
The disk framing identifies $D(i,\Delta)$ with the specified copy of
$D_g$, while Lemma~\ref{lem:inverse-extension} removes the remaining
boundary-marking ambiguity on the complementary side.  Forgetting
the diffeomorphism type of that side recovers Trace's embedding
criterion.  Allowing $T$ to vary recovers Gompf's group of
connected-sum units.  The additional information in
Theorem~\ref{thm:disk} is the residual identification with
$T^\circ\bs H_\ell$ for the specified inverse $T$.

The existential statement is the trace-embedding form of the theorem.

\begin{cor}\label{cor:invertible-disk}
The following are equivalent:
\begin{enumerate}
\item for some smooth embedding $i\colon P\hookrightarrow S^4$, the
full link $i(\Lambda_g)$ bounds disjoint properly embedded smooth
disks in $E_i$ with the prescribed framings;
\item a coordinate puncture of $\Sigma$ embeds smoothly in $S^4$;
\item there is an oriented smooth homotopy four-sphere $T$ with
$\Sigma\ns T\cong S^4$.
\end{enumerate}
\end{cor}
\begin{proof}
Condition (1) is equivalent to an embedding of $D_g$. The puncture
$\Sigma^\circ$ is obtained from $D_g$ by attaching the $\ell$ dual
three-handles. Both manifolds are simply connected and have connected
boundary. Trace's embedding theorem \cite[Theorem~2]{Trace} therefore
gives $(1)\Longleftrightarrow(2)$. If the puncture embeds, let $C$
be the closure of its complement. Then $C$ is simply connected and
acyclic by van Kampen and Mayer-Vietoris, and hence is contractible.
Capping $C$ by a standard four-ball using its boundary
parametrization gives an oriented smooth homotopy four-sphere $T$.
Cerf's theorem \cite{Cerf} identifies the boundary gluing in the
original decomposition with the standard connected-sum gluing, so
\[
                         S^4\cong\Sigma\ns T.
\]
Conversely, a connected-sum decomposition
$\Sigma\ns T\cong S^4$ embeds $\Sigma^\circ$ in $S^4$.
\end{proof}

For a chosen disk system in Corollary~\ref{cor:invertible-disk}, let
$T$ be the inverse obtained from the corresponding embedding of
$\Sigma^\circ$. Trace's proof identifies $D_g$ with
$\Sigma^\circ$ plus $\ell$ two-handles.
Turning these handles across the complement gives a framed link
$\Gamma_\Delta\subset\partial R(i,\Delta)$ such that
\[
 T^\circ\cong R(i,\Delta)\cup_{\Gamma_\Delta}
                    \{\ell\text{ two-handles}\}.
\]
The link depends on the choices in the trace construction.
Since inverses in the connected-sum monoid are unique, these
choices determine the same $T$ up to orientation-preserving
diffeomorphism.

\begin{cor}\label{cor:residual}
The following are equivalent:
\begin{enumerate}
\item $X_g(P,Q)\cong S^4$;
\item there is a disk system as above with
$R(i,\Delta)\cong H_\ell$;
\item there is a disk system as above for which $R(i,\Delta)$, with
its inherited orientation, admits a Stein structure.
\end{enumerate}
\end{cor}
\begin{proof}
The equivalence of (1) and (2) is Theorem~\ref{thm:disk} with
$T=S^4$. The one-handlebody $H_\ell$ has its canonical subcritical
Stein structure, proving $(2)\Rightarrow(3)$.

For $(3)\Rightarrow(2)$, observe from \eqref{eq:Dg-splitting} that
\[
        \partial R(i,\Delta)\cong\#^\ell(S^1\times S^2).
\]
The contact structure induced by a Stein filling is tight. When
$\ell=0$, Eliashberg's uniqueness theorem identifies it with the
standard tight contact structure on $S^3$ \cite[Theorem~2.1.1]{EliTight}. When
$\ell>0$, the uniqueness of the tight contact structure on
$S^1\times S^2$, together with the prime-decomposition theorem for
tight contact structures \cite{DG}, identifies it with the standard
contact connected sum on $\#^\ell(S^1\times S^2)$. Since a Stein
filling is exact, the uniqueness theorem for exact fillings of
this contact connected sum \cite[Theorem~16.9]{CE} identifies the
filling up to diffeomorphism with $H_\ell$.
\end{proof}

\begin{cor}\label{cor:multimarking}
Let $g_1,\ldots,g_r\colon\partial P\to\partial Q$ and put
$\Sigma_j=X_{g_j}(P,Q)$. View the split union of the links
$\Lambda_{g_j}$ in the corresponding boundary summands of
$P^{(r)}=\copyof{P}{r}$. For every oriented smooth homotopy
four-sphere $T$, the following are equivalent:
\begin{enumerate}
\item $\Sigma_1\ns\cdots\ns\Sigma_r\ns T\cong S^4$;
\item the split union of the dual links bounds one correctly framed
disk system outside an embedding $P^{(r)}\hookrightarrow S^4$, with
residual exterior diffeomorphic to $T^\circ\bs H_{r\ell}$.
\end{enumerate}
Taking $T=S^4$, we obtain that $\Sigma_1\ns\cdots\ns\Sigma_r$
is standard precisely when such a system can be chosen with
orientation-compatible Stein residual exterior.
\end{cor}
\begin{proof}
Choose the boundary-sum balls away from the dual links. Then
\[
 X_{g_1\bs\cdots\bs g_r}
   (\copyof{P}{r},\copyof{Q}{r})
       \cong\Sigma_1\ns\cdots\ns\Sigma_r,
\]
and the dual attaching link is the stated split union. Apply
Theorem~\ref{thm:disk} and Corollary~\ref{cor:residual}; the boundary
sum of $r$ copies of $Q$ has $r\ell$ one-handles.
\end{proof}

Taking $g_1=\cdots=g_r=g$ gives a marked criterion for connected-sum
order.  Once $\Sigma^{\# r}\cong S^4$, the class of $\Sigma$ is a
unit in the connected-sum monoid, and its order is the least positive
$r$ for which the $r$-fold
split dual link admits such a disk system with residual exterior
$H_{r\ell}$.

\begin{cor}\label{cor:cyclic-residual}
Assume the hypotheses of Theorem~\ref{thm:scalar}, and write
$a_k=\beta^{-1}f^k\alpha$.  Then the following are equivalent:
\begin{enumerate}
\item $k\notin J$;
\item for some embedding $P\hookrightarrow S^4$, the link
$\Lambda_{a_k}$ bounds a correctly framed smooth disk system with
residual exterior $H_\ell$;
\item such a disk system exists with Stein residual exterior.
\end{enumerate}
For every $k$, the link $\Lambda_{a_k}$ separately bounds a system
of disjoint locally flat disks in the exterior of the zero-power
embedding.
\end{cor}
\begin{proof}
The first three conditions are equivalent by
Theorem~\ref{thm:scalar} and Corollary~\ref{cor:residual}.  For the
locally flat statement, the map $a_0 a_k^{-1}=\beta^{-1}f^{-k}\beta$
takes $\Lambda$ to $a_0(\Lambda_{a_k})$. It extends homeomorphically
over $Q$ by the relative classification
\cite[footnote to Theorem~1.16]{MS}. Apply this extension to the
initial disks under the zero-power identification.
\end{proof}

The disk systems in the final sentence are considered separately;
no simultaneous disjoint system is asserted.  For $k\in J$ the
corollary rules out smooth systems with one-handlebody or Stein
residual for every embedding of $P$.  Ruling out arbitrary smooth
disk systems would require proving that $X_L$ is not invertible,
which does not follow from the scalar-curvature obstruction.

In Sections~\ref{sec:corner} and~\ref{sec:comparison} we compare
a braided exterior with the exterior used to construct $X_L$.
Theorem~\ref{prop:chart} gives an obstruction to a marked
holomorphic factorization of rank two. The comparison leaves
the unmarked diffeomorphism types undetermined.

\section{The corner of the braided surface bundle}\label{sec:corner}

The braid construction used to produce symplectic multisections in
products of surfaces was introduced by Smith \cite{SmithBraids} and
extended by Hays and Park \cite{HaysPark}. The particular marked
family used below is recalled from \cite[\S5]{AAPY}.

As in the symplectic sums of \cite{AkSmall,APsmall,APodd},
the braid specifies peripheral curves on the exterior. The
filling slope determines which curve bounds a disk in the cap.
We use the following coordinates in both sections.
\begin{center}
\begingroup\small
\renewcommand{\arraystretch}{1.16}
\begin{tabular}{@{}lll@{}}
\hline
\textbf{Model} & \textbf{Coordinates} & \textbf{Map or role}\\ \hline
$E^\circ$ & $(s,t)$ & original four-holed-sphere bundle\\
$\widetilde E$ & $(u,t)$, $u^2=s$ & ordered double cover\\
$\mathcal M_{0,5}$ model & $(r,w)=(u^{-1},t/u)$ & normalized five points\\
Alp\"oge-Claude model & $(X,Y)$ & $r=-X-Y$, $w=X-Y$\\
corner chart & $(d,Z,v)$ & $d=t-1$, $Z=d^2v$\\ \hline
\end{tabular}
\endgroup
\end{center}
The corner chart describes the attachment in
Proposition~\ref{prop:affine}. On the ordered cover, the change
of coordinates in Proposition~\ref{prop:configuration} lets us
follow the meridians in Theorem~\ref{prop:chart}. We return to
the corner chart in the compactification of
Theorem~\ref{thm:cuspfull} and the description of the complete
cusp metric in Corollary~\ref{thm:cusp}.

\begin{figure}[htbp]
\centering
\begin{tikzpicture}[sg,
  branch/.style={circle,minimum size=6pt,inner sep=0pt,
                 draw=white,line width=.55pt}]
\begin{scope}[shift={(-3.45,0)}]
  \draw[SGguide,line width=.8pt,fill=SGgreen!3] (0,0) circle (1.4);
  \draw[SGgreen!82!black,sghead,line width=1.05pt]
       (-.74,.25) to[bend left=10] (-.08,.72);
  \draw[SGgreen!82!black,sghead,line width=1.05pt]
       (.08,.72) to[bend left=10] (.74,.25);
  \draw[SGgreen!82!black,sghead,line width=1.05pt]
       (.74,.08) to[bend left=30] (-.74,.08);
  \node[branch,fill=SGgreen!85!black] at (-.82,.18) {};
  \node[branch,fill=SGgreen!85!black] at (0,.78) {};
  \node[branch,fill=SGgreen!85!black] at (.82,.18) {};
  \node[branch,fill=SGink] at (0,-.80) {};
  \node[left=2pt] at (-.82,.18) {$e_1$};
  \node[above=2pt] at (0,.78) {$d=e_1+e_2$};
  \node[right=2pt] at (.82,.18) {$e_2$};
  \node[below=2pt] at (0,-.80) {$0$};
  \node[font=\bfseries] at (0,1.82) {Trefoil};
  \node at (0,-1.78)
    {$\operatorname{perm}(\beta_{\rm tr})=(e_1\ d\ e_2)$};
  \node at (0,-2.18) {$B_K=B_1\sqcup B_3,\qquad 1+3$};
\end{scope}
\begin{scope}[shift={(3.45,0)}]
  \draw[SGguide,line width=.8pt,fill=SGpurple!3] (0,0) circle (1.4);
  \draw[SGpurple,sghead,line width=1.05pt]
       (-.74,.08) to[bend right=30] (.74,.08);
  \draw[SGpurple,sghead,line width=1.05pt]
       (.74,.25) to[bend right=10] (.08,.72);
  \draw[SGpurple,sghead,line width=1.05pt]
       (-.08,.72) to[bend right=10] (-.74,.25);
  \node[branch,fill=SGpurple] at (-.82,.18) {};
  \node[branch,fill=SGpurple] at (0,.78) {};
  \node[branch,fill=SGpurple] at (.82,.18) {};
  \node[branch,fill=SGink] at (0,-.80) {};
  \node[left=2pt] at (-.82,.18) {$e_1$};
  \node[above=2pt] at (0,.78) {$d=e_1+e_2$};
  \node[right=2pt] at (.82,.18) {$e_2$};
  \node[below=2pt] at (0,-.80) {$0$};
  \node[font=\bfseries] at (0,1.82) {Figure-eight};
  \node at (0,-1.78)
    {$\operatorname{perm}(\beta_{\rm fig})=(e_1\ e_2\ d)$};
  \node at (0,-2.18) {$B_K=B_1\sqcup B_3,\qquad 1+3$};
\end{scope}
\end{tikzpicture}
\caption{In Akhmedov's elliptic quotients, the two monodromies fix $0$ and
induce inverse three-cycles on the nonzero two-torsion points.}
\label{fig:akhmedov-orbits}
\end{figure}
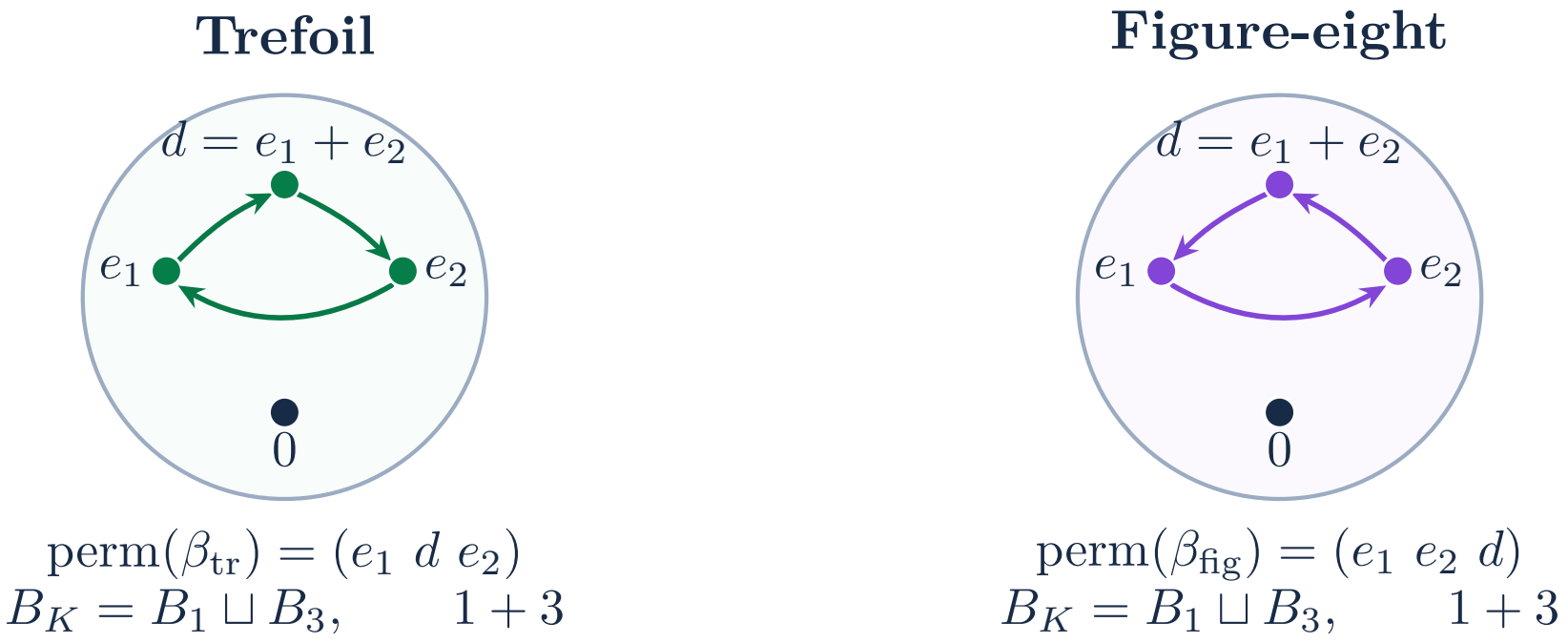

In Akhmedov's elliptic quotients $M_K\times S^1\to T^2\times S^2$
\cite{AkBraids}, where $M_K$ is zero-surgery on the trefoil or
figure-eight knot, the four branch points trace a section and a
connected three-section (Figure~\ref{fig:akhmedov-orbits}). In
$X_{5,7}$ the four punctures trace
two sections and a double section.

For $X_{5,7}$ we use the construction and markings of
\cite[\S\S2-3]{Geom}, as summarized in \cite[\S6]{AAPY}. Start with the
four-plat with upper pairings $12,34$, lower pairings $14,23$ and two positive full
twists on $23$. Let $J$ encircle strands $12$ below the twists.
For an odd prime $p\geq5$, replace $\nu J$ by the exterior of
$L_p=T(2,p)$, using the slopes
\begin{equation}\label{eq:satper}
                  \mu_J=\lambda_{L_p},\qquad
                  \lambda_J=\mu_{L_p}.
\end{equation}
The disk of $J$ meets the plat with opposite signs. The preferred
longitude of the plat is thus null-homologous already in the link
exterior and remains preferred after the substitution. Denote the
resulting knot by $K(p)$. The exchange in \eqref{eq:satper} serves a
different purpose from the meridian-to-meridian gluing used for the
ribbon-concordance cobordism in Section~\ref{sec:reflect}.

Write $X_{p,q}=X(K(p),K(q))$ for the closed manifold with these knots
in bars $03,12$, respectively. Use the self, self and external twists
$(2,1,1)$, $(1,0,1)$, $(1,2,0)$ in bars $03,12,45$, both
twists $1$ in $67$, and the four original polygon meridians of
\cite[Table~2 and (2.3)]{Geom}. In (2.2) there the sign is positive on
self-matches and the external match of $03$, negative on all other
external matches. The filled match $6{:}10\sim7{:}11$ has
sign $-1$ and twist one, taking $2x_{10}-x_6$ to $2x_{11}-x_7$
in the seam notation of \cite{Geom}. Fix the product charts on the
strips and the end-collar isotopies to linear maps of
\cite[\S2.2]{Geom}. The cap meridian is the constant torus-coordinate
section $m_j$ in each resulting trivialization, with no fiber
translation added. These choices are part of the marking.
In fact $(w,t)\mapsto(w+t\ell,t)$ on $T^2\times S^1$,
$\ell\in\Z^2$, preserves the return matrix and changes the
section class from $m_j$ to $m_j+\ell$. We keep the chosen
collar isotopies throughout, as in \cite[\S6]{AAPY}. With
these choices $X_{5,7}$ denotes the sphere with both
substitutions made.
We use \cite[Proposition~2.3]{Geom} only for the conclusion that
$X_{5,7}$ is a homotopy four-sphere.

\begin{figure}[htbp]
\centering
\begin{tikzpicture}[sg,
  motion/.style={line width=1.15pt},
  point/.style={circle,minimum size=5.3pt,inner sep=0pt,draw=white,line width=.5pt}]
\begin{scope}[shift={(0,0)}]
  \draw[sgguide] (-1.8,0)--(1.8,0);
  \fill[SGpurple!6] (-1.14,0) circle (.38);
  \fill[SGgreen!6] (.38,0) circle (1.14);
  \draw[motion,SGpurple] (-1.14,0) circle (.38);
  \draw[motion,SGpurple,sghead] (-.76,0) arc (0:115:.38);
  \draw[motion,SGgreen] (.38,0) circle (1.14);
  \draw[motion,SGgreen,sghead] (-.76,0) arc (180:298:1.14);
  \draw[motion,SGgreen,sghead] (1.52,0) arc (0:112:1.14);
  \node[text=SGpurple!80!black] at (-1.14,.77) {$B$};
  \node[text=SGgreen!77!black] at (1.51,.92) {$C$};
  \foreach \x/\w in {-1.14/0,.38/1}{
    \draw[SGink,fill=white,line width=.85pt] (\x,0) circle (.06);
    \node[below=1pt,font=\footnotesize] at (\x,0) {$\w$};}
  \node[point,fill=SGink] at (-.76,0) {};
  \node[below right=1pt,font=\footnotesize] at (-.76,0) {$s_0$};
  \node at (0,-1.59) {Base loops};
\end{scope}
\begin{scope}[shift={(4.66,0)}]
  \draw[sgguide] (-1.83,0)--(1.81,0);
  \fill[SGpurple!6] (-.45,0) circle (1);
  \draw[motion,SGred] (.55,0) arc (0:180:1);
  \draw[motion,SGred,sghead] (.55,0) arc (0:103:1);
  \draw[motion,SGblue] (-1.45,0) arc (180:360:1);
  \draw[motion,SGblue,sghead] (-1.45,0) arc (180:283:1);
  \foreach \x/\w/\cclr in {-1.45/p/SGblue,.55/q/SGred,1.55/y/SGpurple}{
    \node[point,fill=\cclr] at (\x,0) {};
    }
  \node[below left=2pt] at (-1.45,0) {$p$};
  \node[below right=2pt] at (.55,0) {$q$};
  \node[below=3pt] at (1.55,0) {$y$};
  \node at (0,-1.59) {$B$ \enspace Half-twist};
\end{scope}
\begin{scope}[shift={(9.19,0)}]
  \draw[sgguide] (-1.96,0)--(1.95,0);
  \fill[SGgreen!6] (.84,0) circle (.86);
  \draw[motion,SGred] (.84,0) circle (.86);
  \draw[motion,SGred,sghead] (-.02,0) arc (180:285:.86);
  \draw[motion,SGred,sghead] (1.70,0) arc (0:105:.86);
  \foreach \x/\w/\cclr in {-1.74/p/SGblue,-.02/q/SGred,.84/y/SGpurple}{
    \node[point,fill=\cclr] at (\x,0) {};
    }
  \node[below=3pt] at (-1.74,0) {$p$};
  \node[below left=2pt] at (-.02,0) {$q$};
  \node[below=3pt] at (.84,0) {$y$};
  \node at (0,-1.59) {$C$ \enspace Full twist};
\end{scope}
\end{tikzpicture}
\caption{Monodromy at $s_0=1/4$. The loop $B$ exchanges $p$ and $q$, and $C$
carries $q$ once around $y$. Both fix $z=\infty$.}\label{fig:cornermove}
\end{figure}
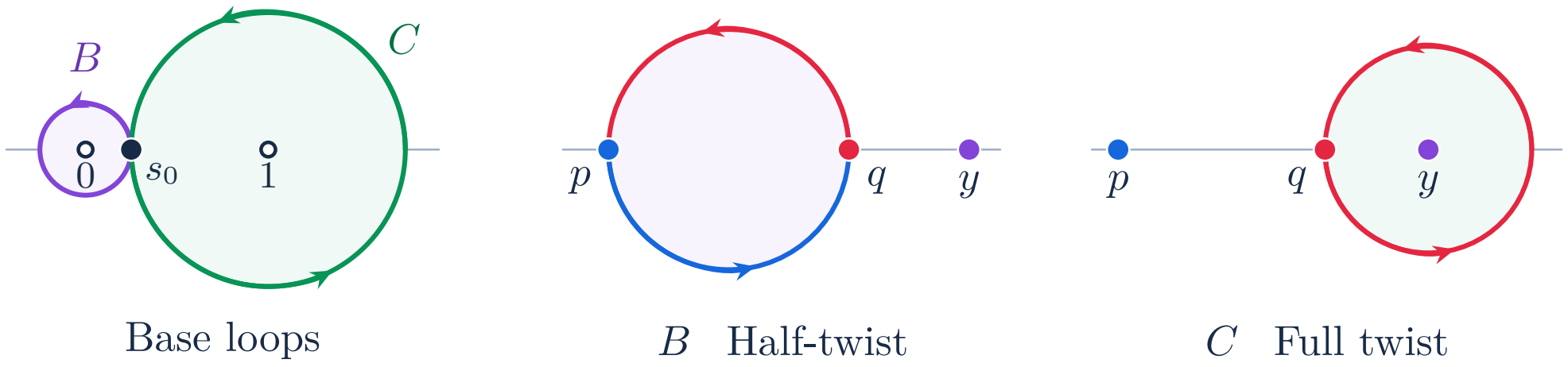

Let $Q$ be a pair of pants. We use the four-holed sphere bundle
$E\to Q$ of \cite[\S2.1]{Geom}, written as a multisection
complement by Akhmedov and Park \cite[\S2]{APsphere}
using the construction of \cite[\S2]{APYbraids}. Identify
$\operatorname{int}Q$ with $\mathbb C\setminus\{0,1\}$. Then
\[
 E^\circ=\{(s,t)\in\mathbb C^2:\ s(s-1)(t-1)(t^2-s)\ne0\}.
\]
The punctures at $0<s<1$ are $p=-\sqrt{s}$, $q=\sqrt{s}$,
$y=1$, $z=\infty$. On a positive loop $B$ about $0$ the two
roots exchange. On a positive loop $C$ about $1$, $q$ winds
once about $y$ while $p$ stays in a disjoint disk
(Figure~\ref{fig:cornermove}). Thus, in the disk containing
$p,q,y$ in this order, the braids are $\sigma_1,\sigma_2^2$.
Keeping the rotating collars, we obtain
$\mathcal E_1$ of \cite[\S5.1]{AAPY}, the restriction to $Q$
of a multisection exterior in $F_g\times S^2$, $g\ge2$
\cite[Theorem~5.3]{AAPY}. After extending the configuration
over $F_g$ as in Subsection~\ref{subsec:compact}, restoring the
neighborhoods of the two stationary sections gives $M_{g,2}$
of \cite{AkRuled}.

Let $O$ denote the compact piece after the corner attachment
at $q$ and before the four bars.

\begin{prop}\label{prop:affine}
After stretching the radial collars of the corner attachment, there
is an orientation-preserving diffeomorphism from $\Int O$ to the
smooth affine Stein surface
\begin{equation}\label{eq:affine}
 \mathcal O=\{(t,v)\in\mathbb C^2:
 v\,[t^2-v(t-1)^3]\,[t+1-v(t-1)^2]\ne0\}.
\end{equation}
whose restriction off the added curve is the displayed
biholomorphism with $E^\circ$.  Under this identification the filling
meridian is $x_7+2x_0$.
The added curve is $\{t=1\}\cong\mathbb C^\times$. The canonical
bundle is trivialized by $dt\wedge dv$.
\end{prop}
\begin{proof}
The filling slope determines the exponent in $v$. Near
the collision of $q$ and $y$ we use $d=t-1$ and
$Z=(t^2-s)/(t-1)$. As we verify below, their positive meridians
are $x_7$ and $x_0$, respectively. The filling meridian
$x_7+2x_0$ turns once in $d$ and twice in $Z$. Hence the
quotient $Z/d^2$ is constant along its circle action.
On $E^\circ$ put
\[
  v=\frac{t^2-s}{(t-1)^3},\qquad s=t^2-v(t-1)^3,\qquad
  s-1=(t-1)\bigl(t+1-v(t-1)^2\bigr).
\]
These equations identify the complement of the added curve with
$E^\circ$. Also $dt\wedge dv=ds\wedge dt/(t-1)^3$ there.

Choose the branch of $\sqrt{s}$ equal to $1$ at $s=1$. The base and rotating
fiber coordinates at the corner are
\[
            a=s-1,\qquad k=\frac{t-\sqrt{s}}{s-1}.
\]
Replacing $s-1$ in the denominator by the separation
$\sqrt{s}-1$ preserves the framing since their quotient is a
holomorphic unit. The positive circles in $a,k$ give
$x_7,x_0$, respectively. Set
\[
   d=t-1,\qquad Z=\frac{t^2-s}{t-1}.
\]
Then $a=d(2+d-Z)$ and $k=Z/((2+d-Z)(t+\sqrt{s}))$.
The derivative of $(a,k)$ with respect to $(d,Z)$ at the
corner is $\operatorname{diag}(2,1/4)$. Both coordinate axes
are preserved with their positive meridians. In these coordinates the attachment is
\begin{equation}\label{eq:blow}
                            Z=d^2v .
\end{equation}
For $v$ in a compact annulus in $\mathbb C^\times$ and $|d|$ small,
this is a disk times that annulus. Its meridian at fixed $v$ is
$x_7+2x_0$, and its other angular direction is $x_0$. These slopes form an integral basis. For example, start with
$|d|\ge e^{-R}$ and $|Z|\ge e^{-3R}$ locally. Attach the region
$|d|\le e^{-R}$, $e^{-R}\le|v|\le e^R$ along $|d|=e^{-R}$,
$e^{-3R}\le|Z|\le e^{-R}$. The two ends of the annulus
lead to the adjacent faces. Equivalently, replacing the corner
by the blowup of $(d^2,Z)$ and deleting the strict transforms of
the two axes retains exactly the above chart with $v\ne0$.
Truncating the two ends of the annulus and the other punctures
gives the indicated thickened torus attachment. The complementary
chart is described in Subsection~\ref{subsec:metriccompact}. Finally
\eqref{eq:affine}
is a principal affine open set in the plane.
\end{proof}

The initial energy estimate singles out the volume $8\pi^2$.
At level one, the estimate in Appendix~C of the companion analytic
appendix and the bounds
$0\le\chi\le1$, $\operatorname{vol}\{\chi\ne1\}\le v$ give
\[
 \big|\operatorname{vol}_{g_0} X-8\pi^2\big|
                  \le (1+C'(C))(\varepsilon+v).
\]
We recover this value on $\mathcal O$ from the intersection
form of a compactification. Although $dt\wedge dv$ trivializes
the canonical bundle of the open surface, the volume depends
on the log canonical class of the pair. For a density with
local coefficient $e^u$ in holomorphic coordinates, we put
$\omega=i\partial\bar\partial u$.

The compactification producing the metric, including the quotient
charts and the intersection calculation, is constructed in
Theorem~\ref{thm:cuspfull}.  The complete metric and its exact volume
are recorded afterward in Corollary~\ref{thm:cusp}; the tail
asymptotic is Proposition~\ref{prop:tail}.

Alp\"oge-Claude cut their main piece from the surface
\cite[\S2.1 and Appendix~C.1]{AC}
\[
 M'=\{(X,Y)\in\mathbb C^\times\times\mathbb P^1:
                 Y\ne\pm1\pm X\},\qquad M''=M'\setminus\{Y=\infty\}.
\]
For $X\ne\pm1$ the fiber of $M'$ is a four-punctured sphere.
At $X=1$ the graphs $1-X,-1+X$ meet, and at $X=-1$ the graphs
$1+X,-1-X$ meet. Each difference has a simple zero, giving
a full twist on a positive loop. To see our bundle we change
the projection.

Alp\"oge-Claude identify $M''$ with a five-point configuration
space \cite[\S2.1 and Appendix~C.1]{AC}. To recover the ordered
cover of $E^\circ$, we must specify the fiber to delete and the
involution interchanging the sheets.

\begin{prop}\label{prop:configuration}
Order the roots of $t^2=s$ by writing $s=u^2$, and denote the
resulting double cover of $E^\circ$ by $\widetilde E$.
In the coordinates $r=-X-Y$, $w=X-Y$ on $M''$ we have an
isomorphism of holomorphic families
\[
 \widetilde E \ \cong\ M''\setminus\{r=0\}
 \ =\ \mathcal M_{0,5}\big|_{r\ne0},\qquad
                    (r,w)=(1/u,t/u).
\]
Here the map to $\mathcal M_{0,4}$ forgets $w$ in
$(1,-1,r,w,\infty)$. The deck involution is
$(r,w)\mapsto(-r,-w)$.
\end{prop}
\begin{proof}
Here $r,w\ne\pm1$ and $w-r=2X\ne0$. The unique M\"obius
normalization $(1,-1,r,w,\infty)$ of an ordered quintuple of
distinct points identifies $M''$ with $\mathcal M_{0,5}$.
Forgetting $w$ gives the fibration of \cite{FN} with fiber
$\mathbb P^1\setminus\{1,-1,r,\infty\}$, regular also at $r=0$.

On the ordered cover, division of the fiber coordinate by $u$
takes $u,-u,1,t,\infty$ to $1,-1,r,w,\infty$. Since
$u\ne0,\pm1$, the inverse $u=1/r$, $t=w/r$ exists precisely
over $r\ne0$. The projection to the original bundle is
$(s,t)=(r^{-2},w/r)$, proving the assertion about the involution.
A loop $B$ interchanges the sheets. The two lifts of $C$ encircle
$r=1,-1$, respectively (Subsection~\ref{subsec:compact}).
\end{proof}

\section{Braided multisections and comparison of the two exteriors}
\label{sec:comparison}

The corner meridian already bounds a disk in $O$. We begin by
distinguishing it from the meridian of the last cap of $X_{5,7}$
in the homology of the exterior. We then study the obstruction
to a marked holomorphic factorization of rank two. On a
compactification of log general type with $L^2=4$, we compute
the cusp volume and the leading term of its tail.

These calculations leave undetermined the unmarked diffeomorphism
types of the two exteriors, the integers $a,b$ in
\eqref{eq:unknown}, and the smooth type of $X_{5,7}$.

\subsection{Homology and meridional slopes}
Write $W_*$ for $O$ with all four bars attached. Fill polygons
$1,2,3$ and call the result $W_{\mathrm{pol}}$. Thus
\[
     W_{\mathrm{pol}}=X_{5,7}\setminus\Int(T_0^2\times D^2).
\]
As $q$ circles $y$, the circle at $p$ traces $T(p,C)$ on interface
$05$, parallel to $T_0$ up to parametrization \cite[Proposition~6.1]{AAPY}.

\begin{lemma}\label{lem:zero}
The images of $H_1(O)$ and of the first homology of each individual
bar in $H_1(W_*)$ are zero. In $H_1(W_{\mathrm{pol}})=\Z[m_0]$ the image of
$O$ together with any collection of whole bars is zero or all of
$\Z[m_0]$.
\end{lemma}
\begin{proof}
Let $h$ be the common class of the two root meridians and use $y$
also for the meridian at $1$. Let $b,c$ be the stationary lifts
of $B,C$ at a large fixed $t$. These four classes freely generate
$H_1(E)$ by the fiber coinvariants over the two base circles.
Equivalently their duals are the windings of
$t^2-s,t-1,s,s-1$ in that order. The fiber relations are
\[
\begin{array}{llll}
 x_0=h,&x_1=y,&x_2=-2h-y,&x_3=-2h-y-2b-2c,\\
 x_4=b,&x_5=c,&x_6=2b+2h,&x_7=c+h+y .
\end{array}
\]
For $x_3$ keep $t/\sqrt{s}$ fixed away from $0,\pm1$ while $s$
winds twice negatively on a large circle. This gives the four
windings in the displayed expression. The rotating disks at $B,C$
give the last two entries. The corner kills $x_7+2h$, hence
$c=-3h-y$ and $x_3=4h+y-2b$. It adds no generator since its
meridian is primitive.

On a match $i:r\to j:s$ the two rules are
$x_i\mapsto\epsilon x_j$ and
$x_r\mapsto\epsilon(kx_j-x_s)$. The external match in $45$ gives
$b=-c=3h+y$, whereas the self-match $1:4\to1:7$ gives
$b=y-x_7=y+2h$. Thus $h=0$. The external match in $03$ gives
$h=x_3$, so $b=y=0$ and then $c=0$. This proves the vanishing
integrally before any cap is attached.

For a knot bar the two strand meridians generate the first homology
of the strand exterior by Alexander duality, and the attaching seams
also carry the product circle. For $45$ the two cutting curves meet
once on the punctured torus and generate its first homology. For
$67$ either end suffices. This proves the individual bar assertions.
Mayer-Vietoris for the graph of pieces leaves one independent
transport $t_{ij}$ through each bar, from its lower to its higher
numbered seam. After abelianization, the marked-exterior calculation
of \cite[\S2.3]{Geom} gives
\[
  (m_0,m_1,m_2,m_3)=(t_{67}+t_{03},-t_{12},-t_{67},-t_{45}).
\]
Capping the last three kills exactly their meridians since
$H_1(T^3)\to H_1(T^2\times D^2)$ is onto with this kernel.
Only $t_{03}=m_0$ survives. A union with whole bars contributes
only the transports of the bars it contains, proving the claim.
\end{proof}

We compare this calculation with the exterior $E_F$ introduced in
Subsection~\ref{subsec:inputs}, truncated in its product end whenever
we use its boundary. In the slope calculation $z$ denotes its
peripheral generator, distinguished from the fiber puncture of the
same name. The calculation in Subsection~\ref{subsec:inputs} gives
\[
        H_1(E_F)=\Z[z],\qquad [\mu]=0,\qquad [\delta]=4[z].
\]
In $H_1(\bd E_F)$ put $\delta_0=\delta-4z$. As $(\mu,\delta_0,z)$ is a basis of the boundary group,
a diffeomorphism $W_{\mathrm{pol}}\to E_F$ must take the cap meridian to a slope
\begin{equation}\label{eq:unknown}
                      \pm(z+a\mu+b\delta_0),\qquad a,b\in\Z.
\end{equation}
For the datum and collar fixed in the proof of
Theorem~\ref{thm:scalar}, the two relevant
meridians are
\[
       z\quad\text{and}\quad 3z-\delta=-(z+\delta_0).
\]
The second gives $X_L$. We shall pass from the first to the
second by the braided surgeries of Section~\ref{sec:braided-balls}.
Consequently an identification with
$(a,b)=(0,1)$ would suffice for the obstruction of Theorem~\ref{thm:scalar} to apply to $X_{5,7}$. Indeed, after identifying the
two meridian slopes, the remaining diffeomorphism of $T^3$ extends
over $T^2\times D^2$. By Waldhausen's isotopy theorem for the three-torus the map
is isotopic to a linear representative. The latter acts by an integral
basis change on $T^2$, rotates the disk by a character of $T^2$,
and possibly conjugates the disk. The isotopy to that representative
is absorbed in a collar. Formula \eqref{eq:unknown} by itself does
not determine either integer. Although $\mu$ vanishes in
$H_1(E_F)$, this does not show that its coefficient can be removed
by a boundary automorphism extending across $E_F$.

\subsection{The ordered cover and the sign character}\label{subsec:sign}
For the surface $M'$ of Section~\ref{sec:corner} use the map
$\iota=\pi_P r_1\colon M'\to E_F$ of \cite[Lemma~3.2,
Definition~3.3 and proof of Proposition~3.8]{AC}. The retraction
to positive height is needed
because the untrimmed block can meet the fixed torus.
Under this marking the meridian of $X=0$ maps to $x_1$,
while those of $r=\pm1$ and $w=\pm1$ die in $E_F$.
These five meridians generate $H_1(M'')$ by the description
as a line complement, and loops in $M'$ can be moved off the
restored divisor. The coefficient of the first meridian is
the winding of $X$. Since $x_1=2[z]$ in the additive notation
of Subsection~\ref{subsec:inputs}, we have
\begin{equation}\label{eq:winding}
              \iota_*[\gamma]=2\operatorname{wind}_\gamma(X)[z].
\end{equation}
The image is exactly $2\Z[z]$, as one can wind $X$ once at
$Y=\infty$.

\begin{cor}\label{cor:marked-homology-obstruction}
No diffeomorphism $W_{\mathrm{pol}}\to E_F$ can carry the first-homology
image of $O$, even after adjoining any collection of whole bars, to
the image of the specified piece $M'\to E_F$.
\end{cor}
\begin{proof}
By Lemma~\ref{lem:zero}, the first image is either zero or all of
$H_1(W_{\mathrm{pol}})\cong\Z$.  By \eqref{eq:winding}, the second is
the proper nonzero subgroup $2\Z[z]$.  An isomorphism of infinite
cyclic groups cannot carry either of the former subgroups to the
latter.
\end{proof}

Write $\pi\colon\widetilde E\to E^\circ$ for the covering map.
In the original coordinates Proposition~\ref{prop:configuration}
gives
\begin{equation}\label{eq:chart}
 X=\frac{t-1}{2u},\quad Y=-\frac{t+1}{2u},\qquad
 u=-\frac1{X+Y},\quad t=\frac{Y-X}{X+Y}.
\end{equation}
To recover $M'$ we restore the fiber $Y=-X$ and the open
exceptional curve $Y=\infty$ over the corner $12\mid34$.
Our filling \eqref{eq:blow} lies over $r=\pm1$
(Subsection~\ref{subsec:compact}).

\begin{theorem}\label{prop:chart}
Let
\[
 F\colon\widetilde E\longrightarrow M'',\qquad
 F(u,t)=\left(\frac{t-1}{2u},-\frac{t+1}{2u}\right),
\]
be the coordinate map in \eqref{eq:chart}.  The composite
$\iota F$ does not factor up to homotopy through
$\widetilde E\xrightarrow{\pi}E^\circ\to O$.
More generally, if a holomorphic map $\Phi\colon\widetilde E\to M'$
satisfies
\[
        \iota\Phi\simeq G\,j\pi,\qquad
        j\colon E^\circ\to W_{\mathrm{pol}},\qquad
        G\colon W_{\mathrm{pol}}\to E_F
        \ \text{continuous},
\]
where $j$ is the natural marked inclusion,
then either $X\circ\Phi$ is constant or $Y\circ\Phi\equiv\infty$.
In particular $\Phi$ has complex rank at most one.
\end{theorem}

\begin{proof}
Consider a small normal disk to the added curve in
\eqref{eq:blow}. Fix $v\ne0$ and let $d$ vary near zero. Since
$s=(1+d)^2-vd^3$, the square root $u$ near $1$ is a unit on the
disk. Thus $X=d/(2u)$ winds once on its boundary. In the original
coordinates the winding of $X^2$ descends to the character
\[
    \chi=2\operatorname{wind}(t-1)-\operatorname{wind}(s),\qquad
    \chi(h,y,b,c)=(0,2,-1,0).
\]
The corner meridian $x_7+2x_0=c+3h+y$ therefore lifts to a
loop representing $2[z]$ in $E_F$ by \eqref{eq:winding}, although
it bounds the disk just described in $O$. This proves the first
assertion.

For the second assertion, write $X,Y$ for the two components of
$\Phi$. Lemma~\ref{lem:zero} and \eqref{eq:winding} imply that
$X$ has zero winding along every loop. Put $V=2/(1+X-Y)$, with
$V=0$ at $Y=\infty$. This is holomorphic, and $V,XV,(1+X)V$
all omit $1$. Suppose $V$ is nonzero at a point $P$. On any
generic complex affine line through $P$, not contained in one of the
deleted divisors, the domain is a projective line minus finitely many
points. The function
\[
       g=\frac{(1-V)(1-XV)}{1-(1+X)V},\qquad
       g-1=\frac{XV^2}{1-(1+X)V}
\]
is holomorphic and nonvanishing there, and $g(P)\ne1$.
Near each puncture, on a double cover of a punctured disk, the
unit $X/(1-(1+X)V)$ has a holomorphic square root. It follows
that $\sqrt{g-1}$ can be chosen holomorphically there and omits
both $i$ and $-i$, since either value would give $g=0$. The great
Picard theorem therefore rules out an essential singularity and
gives a meromorphic extension. Thus $g$ extends meromorphically
downstairs as well.
Since $g-1$ is not identically zero, both $V$ and $XV$ omit zero
on a sufficiently small deleted neighborhood of the puncture.
They already omit one, so both extend meromorphically by the same
theorem. Their quotient $X$ is meromorphic on the completed line.
The winding of $X$ around a small puncture equals its meromorphic
order there, so zero winding forces that order to vanish.  Since
$X$ has neither zeros nor poles in the original domain, it is a
meromorphic function on $\mathbb P^1$ with no zeros or poles and is
therefore constant.  The generic lines through $P$ cover a dense
open subset of $\widetilde E$; holomorphic continuity makes $X$
constant everywhere.  If no point with $V\ne0$ exists, then
$Y\equiv\infty$.  This proves the claim.
\end{proof}

\begin{cor}\label{cor:relabeling-obstruction}
Relabeling the five points does not produce a rank-two holomorphic
factorization over $W_{\mathrm{pol}}$.
\end{cor}
\begin{proof}
Normalize any three of
$-u,u,1,t,\infty$ to $1,-1,\infty$ by a M\"obius transformation.
If the remaining two have coordinates $A,B$, take
$X=(B-A)/2$ and $Y=-(A+B)/2$. They satisfy $X\ne0$ and
$Y\pm X\ne\pm1$. The map has rank two. Indeed one recovers
the original normalization by first sending the originally
marked infinity to infinity, then applying the unique affine
transformation taking the midpoint of the two original root
labels to zero and the original label $1$ to one. The condition
that the midpoint differ from the marked $1$ holds on our domain.
Theorem~\ref{prop:chart} applies to every such labeling.
\end{proof}

\begin{prop}\label{prop:sign-character}
The polygon exterior $W_{\mathrm{pol}}$ has a unique nontrivial sign
character.  On the four transport classes $t_{03},t_{12},t_{45},t_{67}$
its values are $-,+,+,+$.  It is trivial on $O$, extends over the
three filled caps, and reverses on the meridian of the missing cap.
Thus any loop on which this character has value $-1$ must leave $O$.
\end{prop}
\begin{proof}
For comparison, consider the sign line in Lemma~\ref{lem:phase}.
In the local three-prong model $\zeta^2=u^3$ of Appendix~B
of \cite{AAYAnalyticAppendix}, a meridian
interchanges the square roots of $u^3$.
The frame transition is $\operatorname{diag}(-1,1,-1,1)$, which
anticommutes with the indicated complex structure. The meridian,
the screw with angular displacement $2\pi/3$, and the pure axial
translation have signs $-, -, +$, respectively. The sign line is
defined on the whole exterior obtained by deleting $r<2$ in that
tube. It is the same flat sign system throughout the family.

For the polygon exterior $W_{\mathrm{pol}}$ there is just one nontrivial sign
character. It is negative on $t_{03}$ and positive on the other
three transports. By Lemma~\ref{lem:zero} it is trivial on $O$.
A zero-linking longitude can be replaced by its difference with
$m_0$ to give the required negative screw sign. It follows that a
family of loops as in Lemma~\ref{lem:phase} for this character
cannot lie entirely in $O$. The deck
involution in \eqref{eq:chart} preserves the pullback of the
K\"ahler form of Corollary~\ref{thm:cusp} from
$E^\circ\subset\mathcal O$.

We check the signs against the individual matching matrices. Choose angular coordinates on a
leg with ordered basis $(x_i,x_r)$ and name the corresponding
nonzero complex coordinates $(\xi,\eta)$. At a determinant-two
interface the primitive intermediate section is the half-sum
of the adjacent fibers. In the notation of \cite[Table~1]{Geom}
these sections are $x_8=(x_1+x_3)/2$ and $x_9=(x_2+x_3)/2$.
For the two exceptional legs use the sections $x_{10},x_{11}$
with meridians $2x_{10}-x_6$ and $2x_{11}-x_7$. The table gives local maps of complex tori
realizing the angular rules of Lemma~\ref{lem:zero}.
\[
\begin{array}{c|c|c}
\text{passage}&(\xi',\eta')&\text{complex sign}\\ \hline
\text{self},\ \epsilon=+1
       &(\xi\eta^k,\eta^{-1})&+\\
\text{external},\ \epsilon=-1
       &(\xi^{-1}\eta^{-k},\eta)&+\\
\text{external},\ \epsilon=+1
       &(\bar\xi^{-1}\bar\eta^{-k},\bar\eta)&-
\end{array}
\]
In each row the winding columns are $(\epsilon,0)$ and
$(\epsilon k,-\epsilon)$. The self-passage inverts the cuff
coordinate. An external passage inverts the normal coordinate,
and the last row includes conjugation of both variables. Up to
positive rescalings these are maps on logarithmic collars. In the
four transport directions their signs, in order $03,12,45,67$,
are $-,+,+,+$. Thus the circuit calculation of
Lemma~\ref{lem:zero} gives signs $-,+,+,+$ on $m_0,m_1,m_2,m_3$.
This is precisely the character that extends over the other three
caps and reverses on the meridian of the missing one. The local formulas
alone give neither the compatibility of the
volume densities on overlaps nor the required geometry on the
intervening knot exteriors.
\end{proof}

We now identify the lifted twists and the added divisor before
constructing the global metric.

\subsection{Braided multisections and the lifted twists}
\label{subsec:compact}

When the two moving points are ordered, the loop $C$ of
Figure~\ref{fig:cornermove} lifts to meridians of the divisors
$r=1$ and $r=-1$, corresponding to faces $13$ and $23$. After identifying the fibers by the deck
involution, both meridians act by the twist computed by Akhmedov
in \cite[Lemma~5.1]{AkStein}. We follow the peripheral loops
through this identification and then examine the divisor added
at infinity.

On the pair of pants $Q$ take the braids $\sigma_1,\sigma_2^{2k}$
of \cite[\S5]{AAPY}. They permute $p,q$ and fix $y,z$, giving a
double section and two sections. In the elliptic quotients of
\cite[Theorem~1.1]{AkBraids} the degrees are three and one.
For $k=1$ our braids are those of \cite[\S2.1]{Geom} and
\cite[\S2]{APsphere}.
Thus Figures~\ref{fig:akhmedov-orbits} and
\ref{fig:cornermove} compare the degree patterns $1+3$ and
$2+1+1$; they do not identify the ambient bundles, filling data,
or resulting closed four-manifolds.

To extend over $F_g$, $g\ge2$, double $Q$ and add $g-2$ handles
in the second copy. Pinching off these handles and folding the
double onto $Q$ gives the retraction used to pull back the
configuration map \cite[proof of Theorem~5.3]{AAPY}. Restore the
fiber disks at $y,z$. The second braid is trivial, since
$q$ now moves in a disk disjoint from $p$. The half-twist on
$B$ remains. After centering $p,q$ at their midpoint and rescaling
to unit modulus, their common square is
\[
 f(b)=\frac{(q-p)^2}{|q-p|^2},\qquad b\in F_g .
\]
Since $\deg(f|_B)=1$, $[f]$ is primitive. Thus $\zeta^2=f(b)$
is Akhmedov's cyclic double section of genus $2g-1$
\cite[Proposition~2.1]{AkRuled}, with exterior $M_{g,2}$ after
a symplectic change of basis \cite[\S5.4]{AAPY}.

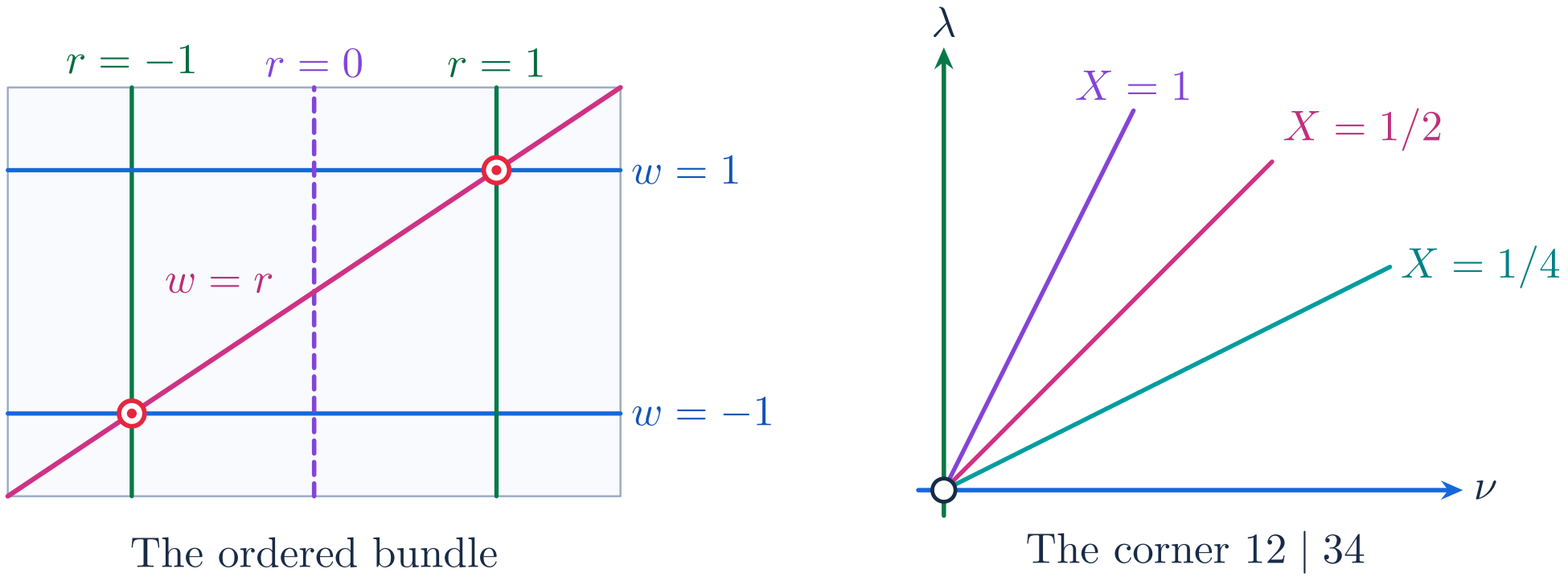
\begin{figure}[htbp]
\centering
\begin{tikzpicture}[sg]
\begin{scope}[shift={(-3.55,1.63)}]
  \fill[SGblue!3] (-2.52,-1.68) rectangle (2.52,1.68);
  \draw[sgguide] (-2.52,-1.68) rectangle (2.52,1.68);
  \foreach \j in {-1,1}{
    \draw[SGblue,line width=1pt] (-2.52,\j) -- (2.52,\j)
       node[right,text=SGblue!82!black] {$w=\j$};
    \draw[SGgreen!82!black,line width=1pt] (1.5*\j,-1.68)--(1.5*\j,1.68)
       node[above,text=SGgreen!72!black] {$r=\j$};
  }
  \draw[SGpurple,line width=1.04pt,dash pattern=on 3pt off 2pt] (0,-1.68)--(0,1.68)
        node[above,text=SGpurple] {$r=0$};
  \draw[SGpink!90!black,line width=1.14pt] (-2.52,-1.68)--(2.52,1.68);
  \node[text=SGpink!80!black] at (-.78,.07) {$w=r$};
  \foreach \j in {-1,1}{
    \draw[SGred,fill=white,line width=1.08pt] (1.5*\j,\j) circle (.105);
    \fill[SGred] (1.5*\j,\j) circle (1.15pt);
  }
  \node at (0,-2.14) {The ordered bundle};
\end{scope}
\begin{scope}[shift={(1.63,0)}]
  \draw[sghead,SGblue,line width=1.04pt] (-.21,0)--(4.27,0) node[right] {$\nu$};
  \draw[sghead,SGgreen!82!black,line width=1.04pt] (0,-.21)--(0,3.64) node[above] {$\lambda$};
  \draw[SGpurple,line width=1.02pt] (0,0)--(1.56,3.12) node[above,text=SGpurple] {$X=1$};
  \draw[SGpink!90!black,line width=1.02pt] (0,0)--(2.7,2.7) node[above right,text=SGpink!84!black] {$X=1/2$};
  \draw[SGturq!85!black,line width=1.02pt] (0,0)--(3.67,1.835) node[right,text=SGturq!70!black] {$X=1/4$};
  \draw[SGink,fill=white,line width=.9pt] (0,0) circle (.095);
  \node at (2.07,-.51) {The corner $12\mid34$};
\end{scope}
\end{tikzpicture}
\caption{Restoring the dashed fiber $r=0$ gives $\mathcal M_{0,5}$.
Blowing up the corner separates the directions $\lambda=2X\nu$.}
\label{fig:configuration}
\end{figure}

With all four punctures retained and $k=1$, denote the root $u$
of Proposition~\ref{prop:configuration} by $u_0$. Thus $s=u_0^2$,
$r=1/u_0$ and $w=t/u_0$.
We use the labeling
\[
 (z_1,z_2,z_3,z_4,z_5)=(1,-1,r,w,\infty),\qquad
 r=-X-Y,\quad w=X-Y .
\]
Our projection forgets point $4$; restoring the fiber $r=0$
gives the fibration shown in Figure~\ref{fig:configuration}.

Take a small positive representative of $C$ about $s=1$ and
lift it at $t=0$. Since $r^2-1=(1-s)/s$ has a simple zero,
the lifts at $w=0$ are positive meridians of $r=1$ and $r=-1$,
that is, of $13$ and $23$. On the two sheets $q$ has coordinate
$1$ and $-1$, respectively. On either sheet $y$, with coordinate
$r$, winds once positively about $q$.

Choose the joining arcs of \cite[Lemma~5.1]{AkStein} with
first two holes $q,y$. Transport them by $(r,w)\mapsto(-r,-w)$.
This interchanges labels $1,2$ in the normalization above and
preserves the names $p,q,y,z$ downstairs, since $t=w/r$ is
unchanged. Put $a=\mu_q\mu_y$. The entry
arc acquires $a$ and the exit arc $a^{-1}$, so the twist acts by
\[
 \mu_j\longmapsto a\mu_j a^{-1}\quad(j=q,y),\qquad
 \mu_j\longmapsto\mu_j\quad(j=p,z).
\]
This action is visible in the $r$-projection. On the same two
loops $X=-r/2$ has winding number zero about the origin.

Blow up $(\infty,\infty)$ in $\mathbb P^1_r\times\mathbb P^1_w$.
In coordinates $\nu=1/r$, $\lambda=w/r-1$ the origin is the
corner $12\mid34$. Division by $r$ brings $1,-1$ together at
$\nu=0$, while $\lambda=0$ records the collision of $3,4$. Since
$\lambda=2X\nu$ and $1/Y=-\nu/(1+X\nu)$, blowing up the origin
and retaining $0<|2X|<\infty$ on the exceptional curve adds
precisely $\{Y=\infty\}$ in $M'$. Its meridian at fixed
$X\ne0$ winds once in both $\nu,\lambda$, giving the sum of
the two face meridians.

The eight remaining faces in \cite[\S2.1]{AC} are circle
bundles over pairs of pants. After pairing $14$ with $24$ and
$45$ with $15$, the pants on $25,35$ join along one cuff to give
a four-holed sphere. Two cuffs on $23$ join to form a handle,
and its third cuff joins $13$, giving a twice-punctured torus.
The four-holed sphere here is the base of a circle bundle,
whereas in $E$ it is the fiber. Both folds cover reflections.
Over the fixed curve of the first reflection the fold acts
antipodally on the circles. Over that of the second it fixes
each circle pointwise, giving the torus $F$. Two copies
$K_1,K_2$ of $T^2\times D^2$ fill the remaining triples of
corners. The subsequent filling at $F$ has meridian $3z-\delta$
as in Subsection~\ref{subsec:inputs}, where $z$ now denotes
the normal meridian of $F$ in the quotient.

For our filling we keep $r=0$ deleted. The corners at $(1,1)$
and $(-1,-1)$ are exchanged by the deck involution. In
\eqref{eq:affine} we have $s=t^2-v(t-1)^3$. At fixed $v\ne0$,
the meridian $x_7+2x_0$ winds once in $d=t-1$ and twice in
$Z=d^2v$ by \eqref{eq:blow}. To compare the two different
corners we use $X=(w-r)/2=d/(2u_0)$ from \eqref{eq:chart}.
At $12\mid34$ we kept $X$ constant. Here $u_0$ is a unit near
either lift, so $X$ winds once. More generally its winding on
$jx_7+kx_0$ is $j$, giving $2j[z]\in H_1(E_F)$ by
\eqref{eq:winding}.

\subsection{The projective compactification and complete cusp metric}
\label{subsec:metriccompact}

The closure of the added $\mathbb C^\times$ meets the old
boundary at a smooth point and a quotient point of order two.
We compute the intersections needed for Corollary~\ref{thm:cusp}
and Proposition~\ref{prop:tail}.

\begin{theorem}\label{thm:cuspfull}
The surface $\mathcal O$ admits a normal projective compactification
$(S,D)$ with only quotient singularities, all contained in $D$, for
which the $\mathbb Q$-Cartier divisor
\[
                         L=K_S+D
\]
is ample and
\[
 L^2=4,\qquad L\cdot D_i=
 \begin{cases}1&i=0,\ldots,5,\\ 1/2&i=6,7.\end{cases}
\]
Here the components of $D$ are in seam order.
\end{theorem}

\begin{proof}
On the ordered cover of $E^\circ$ put $r=1/u_0$ and $w=t/u_0$.
Thus
\[
    r\notin\{0,1,-1,\infty\},\qquad
    w\notin\{1,-1,\infty,r\}.
\]
Start with $\mathbb P^1_r\times\mathbb P^1_w$ and blow up the three
triple points $(a,a)$, $a=1,-1,\infty$, of these deleted curves.
Call the exceptional curves $E_a$. At each of $a=\pm1$, the
intersection of $E_a$ with the strict transform of $w=a$ is a lift
of the corner above. Perform the modification \eqref{eq:blow}
at these two points. Equivalently, with $\xi=r-a$ and
$\kappa=(w-a)/(r-a)$, take the normalized blowup of the ideal
$(\xi^2,\kappa)$. These are local
equations for the same ideal, since the two axes differ from
$d,Z$ by units. Indeed $d=\xi(\kappa-1)/r$ and
$Z=\kappa(w+a)/(r(\kappa-1))$. The chart $\kappa=\xi^2\ell$ is smooth.
The complementary chart $\xi^2=m\kappa$ has a single quotient
point, with uniformization
$(\xi,\kappa,m)=(ab,a^2,b^2)$ modulo $(a,b)\mapsto(-a,-b)$.
Keep the new exceptional curve in the open surface except for
its two endpoints on the old boundary.

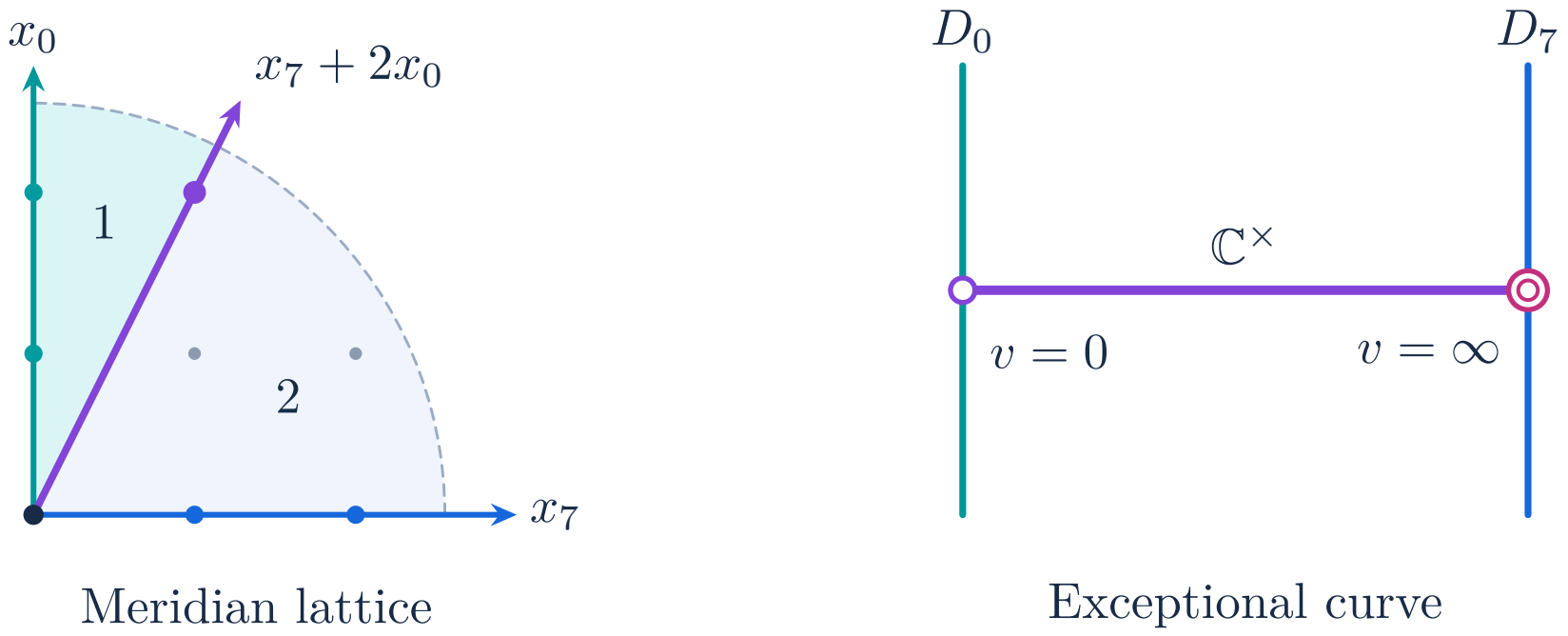
\begin{figure}[htbp]
\centering
\begin{tikzpicture}[sg]
\begin{scope}[shift={(-5.37,0)}]
  \path[fill=SGturq!14] (0,0)--(0,2.86) arc (90:63.435:2.86)--cycle;
  \path[fill=SGblue!7] (0,0)--(2.86,0) arc (0:63.435:2.86)--cycle;
  \draw[SGguide,sgback] (2.86,0) arc (0:90:2.86);
  \foreach \x/\y in {1/1,2/1}
    \fill[SGguide!90!black] ({1.12*\x},{1.12*\y}) circle (1.25pt);
  \draw[sghead,SGblue,line width=1.14pt] (0,0)--(3.36,0) node[right] {$x_7$};
  \draw[sghead,SGturq!82!black,line width=1.14pt] (0,0)--(0,3.12) node[above] {$x_0$};
  \draw[sghead,SGpurple,line width=1.45pt] (0,0)--(1.44,2.88)
       node[above right] {$x_7+2x_0$};
  \foreach \x in {1.12,2.24}{
    \fill[SGblue] (\x,0) circle (1.8pt);
    \fill[SGturq!85!black] (0,\x) circle (1.8pt);}
  \fill[SGpurple] (1.12,2.24) circle (2.25pt);
  \fill[SGink] (0,0) circle (2pt);
  \node at (.49,2.03) {$1$};
  \node at (1.77,.82) {$2$};
  \node at (1.55,-.63) {Meridian lattice};
\end{scope}
\begin{scope}[shift={(1.09,0)}]
  \draw[SGturq!82!black,line width=1.35pt] (0,0)--(0,3.12) node[above] {$D_0$};
  \draw[SGblue,line width=1.35pt] (3.93,0)--(3.93,3.12) node[above] {$D_7$};
  \draw[SGpurple,line width=1.85pt] (0,1.56)--(3.93,1.56);
  \node[above=3pt] at (1.965,1.56) {$\mathbb C^\times$};
  \draw[fill=white,draw=SGpurple,line width=1pt] (0,1.56) circle (.085);
  \draw[fill=white,draw=SGpink!85!black,line width=1pt] (3.93,1.56) circle (.135);
  \draw[draw=SGpink!85!black,line width=.76pt] (3.93,1.56) circle (.068);
  \node[right] at (.11,1.13) {$v=0$};
  \node[left] at (3.82,1.13) {$v=\infty$};
  \node at (1.965,-.63) {Exceptional curve};
\end{scope}
\end{tikzpicture}
\caption{The cone labels give the absolute determinants of the primitive
generators. The deleted endpoint on $D_7$ is a quotient point of order two.}\label{fig:corner}
\end{figure}

In Figure~\ref{fig:corner} the two old rays are the positive
meridians about $d=0$ and $Z=0$. The orders of $d,Z$ on the
new exceptional curve are $1,2$. The cone next to $x_0$ is
the smooth chart $Z=d^2v$, and the cone next to $x_7$ gives
the quotient chart above.

Take the projective quotient by $(r,w)\mapsto(-r,-w)$ and call
the reduced old boundary $D$ on the quotient $S$. The open
surface is \eqref{eq:affine}. The involution fixes $E_\infty$
pointwise and acts by a reflection in its normal coordinate, so
the quotient is smooth there. The remaining fixed points are
$(0,0),(0,\infty),(\infty,0)$. Together with the image of the
two modified corners these give four isolated quotient points of
order two. In the uniformizing charts $D$ has normal crossings.
The first two points lie at crossings, the third on the smooth
part of face $6$, and the last on the smooth part of face $7$.
Thus the isolated quotient points are:
\[
\begin{array}{c|c|c}
\text{upstairs location}&\text{stabilizer}&\text{boundary position}\\ \hline
(0,0)&\Z/2&\text{crossing}\\
(0,\infty)&\Z/2&\text{crossing}\\
(\infty,0)&\Z/2&\text{smooth point of }D_6\\
\text{modified corner orbit}&\Z/2&\text{smooth point of }D_7
\end{array}
\]
These charts give the end collars of Proposition~\ref{prop:affine}.
Replacing each vanishing boundary coordinate by its radius
and angle removes the isotropy on the lifted boundary. In the second chart of the modification the strict
old face is $b=0$, and the new exceptional is $a=0$.

For the truncation of Section~\ref{sec:corner} put $\epsilon=e^{-R}$.
The lower boundary
in the $(d,v)$ chart is the graph
$|v|=\min(\epsilon,\epsilon^3/|d|^2)$, with value $\epsilon$
at $d=0$. In the other chart write
$(d,Z,1/v)=(ab,a^2,b^2)$ modulo the simultaneous sign change.
The upper boundary becomes $|b|=\min(\sqrt\epsilon,\epsilon/|a|)$,
with value $\sqrt\epsilon$ at $a=0$. Rounding each positive
graph and stretching the radial collar identifies the interior
of the truncated attachment with the corresponding open end.
The second construction commutes with the sign change.

Let $D_i$ denote the eight irreducible faces, in the order of the
seams, and set $L=K_S+D$ as a $\mathbb Q$-Cartier divisor. We list
the orders of $s,v$ and the logarithmic order of
$\Omega_0=dt\wedge dv$. The latter is its order as a section of $L$,
so one is added to its ordinary order along each face.  The last
column is obtained from
\begin{equation}\label{eq:qi-orders}
 q_i=4\operatorname{ord}_{D_i}(\Omega_0)
       -3\operatorname{ord}_{D_i}(v)
       -2\operatorname{ord}_{D_i}(s).
\end{equation}
\[
\begin{array}{c|c|rrr|r}
 i&\text{curve upstairs}& s & v &\Omega_0& q_i\\ \hline
0&w=\pm1       &0&1&1&1\\
1&w=r          &0&-3&-2&1\\
2&w=\infty     &0&1&2&5\\
3&r=0          &-2&1&0&1\\
4&E_\infty     &1&0&1&2\\
5&r=\pm1       &0&0&1&4\\
6&r=\infty     &2&2&3&2\\
7&E_{\pm1}     &0&-2&-1&2
\end{array}
\]
All entries refer to orders downstairs. To verify them, substitute
\[
 s=r^{-2},\qquad v=\frac{r(w^2-1)}{(w-r)^3},\qquad
 \Omega_0=\frac{-2\,dr\wedge dw}{r(w-r)^3}.
\]
At $E_{\pm1}$ use $w=a+\xi\kappa$, $r=a+\xi$.
At $E_\infty$ use the quotient coordinates $s,t$ and
$\Omega_0=ds\wedge dt/(t-1)^3$. Thus
$\sigma=\Omega_0^{\otimes4}/(v^3s^2)$ has divisor
$\sum q_i D_i$ in $4L$, with the positive coefficients $q_i$
in the last column. In particular,
\begin{equation}\label{eq:logcanonical-boundary}
                  4L\sim_{\mathbb Q}\sum_i q_iD_i .
\end{equation}
There is no zero or pole in $\mathcal O$.

Each $D_i$ is rational. The first six have three logarithmic
punctures, and the last two have two punctures and one order-two
point away from the punctures. This follows by intersecting the
listed strict transforms before taking the quotient. For example
$E_{\pm1}$ loses the intersection with $w=\pm1$ and acquires the
quotient point in the second chart. Logarithmic adjunction gives
\[
        L\cdot D_i=
         \begin{cases}1&i=0,\ldots,5,\\
                       1/2&i=6,7.\end{cases}
\]
Indeed, at a crossing the residue is a logarithmic differential
on the other axis, and $d\log z$ pulls back to $2\,d\log z'$
under $z=(z')^2$. Thus that puncture still counts once. At a
smooth order-two point the ordinary differential instead contributes
the ramification correction $1/2$. Consequently
$4L^2=\sum q_i(L\cdot D_i)=16$.  If an irreducible projective
curve is not contained in $D$, then it meets $D$ because
$S\setminus D=\mathcal O$ is affine.  Equation
\eqref{eq:logcanonical-boundary}, together with $q_i>0$, gives
positive intersection with $L$.  The displayed adjunction
calculation gives positive intersection for the components of $D$
as well.  Since $L^2=4>0$, the Nakai-Moishezon criterion applied to
a Cartier multiple shows that $L$ is ample.
\end{proof}

\begin{cor}\label{thm:cusp}
Choose a positive Hermitian metric on $L$, with associated density
$\Upsilon_0$. Equip the orbifold line bundles $\mathcal O(D_i)$
with smooth Hermitian metrics and write $s_i$ for their canonical
sections. If $mD_i$ is Cartier and we use its canonical section
$s_{mD_i}$, normalize by $\|s_i\|=\|s_{mD_i}\|^{1/m}$.  For $A$ sufficiently large,
\[
 \Upsilon=\Upsilon_0\prod_i(A-\log\|s_i\|^2)^{-2}
\]
defines a complete K\"ahler metric
$\omega=i\partial\bar\partial\log\Upsilon$ on $\mathcal O$ such that
\[
 \int_{\mathcal O}\frac{\omega^2}{2}=8\pi^2,
 \qquad
 \log\frac{\omega^2/2}{\Upsilon}\ \text{is bounded}.
\]
\end{cor}
\begin{proof}

Equip $L$ with a Hermitian metric of strictly positive curvature
$\omega_0$ in the uniformizing charts, normalized by
\begin{equation}\label{eq:curvature-normalization}
                         [\omega_0]=2\pi c_1(L).
\end{equation}
To see existence, take a
projective metric on a very ample multiple and divide its weight by
the multiple. At each isolated quotient point add to the weight a
small positive multiple of the squared coordinate norm in a
uniformizing ball, with an invariant cutoff. The original curvature
is semipositive there and strictly positive on the cutoff annulus,
so this makes it strictly positive throughout. The density
$\Upsilon_0=|\Theta|^2/\|\Theta\|^2$ for a local logarithmic
canonical frame $\Theta$ is independent of that frame. Its
logarithmic curvature on the complement is $\omega_0$.

In these charts we use the Poincar\'e model described by
Auvray~\cite[\S1.1]{Auvray}. With $s_i$ as above, put
\[
        L_i=A-\log\|s_i\|^2,\qquad
        \Upsilon=\Upsilon_0\prod_i L_i^{-2}.
\]
For large $A$ the curvature of $\log\Upsilon$ equals $\omega_0$
plus the nonnegative terms
$2i\,\partial L_i\wedge\bar\partial L_i/L_i^2$ and an error
bounded by $O(A^{-1})\omega_0$. Near $z_1\cdots z_k=0$,
$k=1,2$, this metric is uniformly comparable to
\[
        \sum_{i\le k}\frac{|dz_i|^2}
        {|z_i|^2(A-\log|z_i|^2)^2}+\sum_{i>k}|dz_i|^2 .
\]
Indeed the smooth parts of $\partial L_i$ are bounded, and can
be absorbed into the positive background metric. This proves
completeness, finite volume, and the claimed bound on the ratio of
densities.

Finally $\omega-\omega_0=d\gamma$ with
$\gamma=-2d^c\sum_i\log L_i$, where $dd^c=i\partial\bar\partial$.
The displayed local estimate bounds $\gamma$ and $\omega_0$ in
the complete metric.  Hence
$\gamma\wedge(\omega+\omega_0)$ has integrable norm because the
complete metric has finite volume. Stokes' theorem with compactly supported
distance cutoffs tending to one gives
$\int_{\mathcal O}d(\gamma\wedge(\omega+\omega_0))=0$.
Indeed cutoffs on balls of radii $R,2R$ can be taken Lipschitz
with differential bounded by $2/R$, and the volume is finite.
The compact intersection formula now gives
\[
  \frac12\int_{\mathcal O}\omega^2
  =\frac12\int_S\omega_0^2
  =\frac{(2\pi)^2}{2}L^2=8\pi^2 .
\]
Here integration in a quotient chart divides by the order of the
group. Equivalently the compact formula follows by starting with
the projective metric on a Cartier multiple and integrating the
exact changes of curvature in the charts.
\end{proof}

The same positive norm gives a strictly plurisubharmonic exhaustion
$-\frac14\log\|\sigma\|^2$ of $\mathcal O$. Its leading term at
a boundary component is $-(q_i/4)\log|z_i|^2$ in a logarithmic
frame. The positive orders imply there are no critical points
sufficiently far out. Indeed, in a uniformizing chart with boundary
$z_1\cdots z_k=0$ and
$\phi=-\frac14\log\|\sigma\|^2$, one has
\[
 d\phi=-\frac14\sum_{i=1}^k q_i\,d\log|z_i|^2+O(1).
\]
Since every $q_i$ is positive, the component in a vanishing normal
direction has size $q_i/(2|z_i|)+O(1)$. It therefore dominates the
bounded smooth terms near the boundary, so $d\phi\ne0$ sufficiently
far out. This argument is invariant under the finite quotient groups.
The volume equality above is a statement
about the complete open surface. The estimates across the bars
and the changes of sign on the closed manifold remain separate
requirements.

\subsection{Uniform cusp charts and truncation}\label{subsec:truncate}
We choose charts on the truncated surface so that their
derivative bounds are independent of the truncation level $T$.
We allow the multiplicity to grow at a crossing of two faces.
Here the multiplicity of a parametrization is the maximum number of
preimages in its fixed source ball of a point in its image.  The family
condition $\mathrm{Fam}$ in (H1) requires bounds through order
twelve.

\begin{lemma}\label{lem:quasi}
For $T$ large, the points of $\{\max_i L_i\le T\}$ have local
holomorphic parametrizations from a fixed ball in $\mathbb C^2$
with multiplicity at most $C_0T^2$. In these coordinates the
metric, its inverse and the logarithm of the volume ratio in
Corollary~\ref{thm:cusp} have uniformly bounded derivatives through
order twelve, with bounds independent of $T$.
\end{lemma}
\begin{proof}
Use finitely many relatively compact coordinate charts inside
larger uniformizing charts. Near a crossing and in each punctured
direction take
\[
     z_j=z_j^0\exp(c\,l_j^0\,\xi_j),\qquad
     l_j^0=A-\log|z_j^0|^2 .
\]
In an unpunctured direction use an ordinary translated small ball.
Here $c>0$ is fixed and small enough to stay inside the larger chart.
Then
$(A-\log|z_j|^2)/l_j^0=1-2c\operatorname{Re}\xi_j$.
The derivatives of the smooth background terms after substitution
are bounded in every fixed order, since a power of $l_j^0$ times
$|z_j|$ remains bounded. The same holds for the reciprocals of
$L_j/l_j^0$, using the smooth corrections to the defining norms.
The formula for the curvature in Corollary~\ref{thm:cusp} gives the
metric bounds. The product comparison bounds the inverse. In the
pulled-back density the squared Jacobian cancels the factors
$|z_j|^{-2}$ and contributes $(c\,l_j^0)^2$ in each punctured
direction, which gives the bounds on the logarithmic ratio.
More explicitly, the product comparison gives uniform positive upper
and lower bounds for the eigenvalues of the pulled-back Hermitian
matrix $H$. The identity
\[
                    d(H^{-1})=-H^{-1}(dH)H^{-1}
\]
and its iterates transfer the coefficient bounds through order twelve
to $H^{-1}$. Since $\det H$ is uniformly bounded away from zero,
differentiating $\log\det H$ gives the corresponding bounds for the
logarithmic volume ratio.
Each exponential has multiplicity $O(l_j^0)$, and there are at most
two such directions. The local quotient adds a factor of at most
two. Away from the boundary one uses compactness.
\end{proof}

The multiplicity inequality of Section~6 holds with weight
$c_0T^{-2}$. The positive inverse square root of
the pulled-back Hermitian matrix gives frames with unitary
transitions. The charts can cross the truncation level, so the
estimates apply only where the complete metric is retained.

For the metric of Corollary~\ref{thm:cusp} put
$K_T=\{\max_i L_i\le T\}$ and
$V_T=\operatorname{vol}(\mathcal O\setminus K_T)$.

\begin{prop}\label{prop:tail}
One has
\[
                        V_T=\frac{56\pi^2}{T}+o(T^{-1}) .
\]
\end{prop}

\begin{proof}
Away from crossings the leading normal term near $D_i$ is
$2i\,dz\wedge d\bar z/(|z|^2 L_i^2)$, with
$L_i=A-\log |z|^2+O(1)$. Its integral over $L_i>T$ is
$4\pi/T+O(T^{-2})$ on a normal disk. The tangential limit is
\[
             \omega_0|_{D_i}
                    -2\sum_{j\ne i}dd^c\log L_j|_{D_i}.
\]
To estimate the error, write $L_i=-\log|z|^2+\psi$ with $\psi$
smooth and split off the full rank-one form
$2i\,\partial L_i\wedge\bar\partial L_i/L_i^2$ from $\omega$.
Its square vanishes. On each fixed truncated face chart the
remaining form is bounded and its tangential component differs
from the displayed limit by $O(L_i^{-1})+O(|z|)$. In
$\omega^2/2$ the mixed terms involving $\partial\psi$ have size
$O(1/(|z|L_i^2))$ against smooth volume and hence exponentially
small tail. The tangential error against the leading normal term
contributes $O(T^{-2})$, and bounded terms have exponentially
small tail as well.
At a crossing, logarithmic radial variables
$\lambda_i=L_i$, $\lambda_j=L_j$ give the product bound
\[
 dV_\omega\le
 C\,\frac{d\lambda_i\,d\theta_i}{\lambda_i^2}
      \frac{d\lambda_j\,d\theta_j}{\lambda_j^2},
\]
up to terms already covered by the one-face estimate. Hence
\[
 \operatorname{vol}\{L_i>T,\ L_j>T\}
 \le C
 \int_T^\infty\frac{d\lambda_i}{\lambda_i^2}
 \int_T^\infty\frac{d\lambda_j}{\lambda_j^2}
 =O(T^{-2}).
\]
The same calculation holds upstairs at a quotient point, after which
the integral is divided by the group order. On a compact subset of the
punctured face the expansion is uniform, and the tangential area is
$2\pi L\cdot D_i$ by the same cutoff argument as in
Corollary~\ref{thm:cusp} in complex dimension one. To pass to the
whole face, the product estimate gives
\[
       T\operatorname{vol}\{L_i>T,\ L_j>H\}=O(H^{-1})
\]
for distinct faces and large $T,H$. Thus one first takes the limit on
the portion $L_j\le H$ and then lets $H$ tend to infinity. Since
\[
             \sum_iL\cdot D_i=6+\frac12+\frac12=7,
\]
summing the eight contributions gives
$8\pi^2\cdot7=56\pi^2$ as the coefficient of $T^{-1}$.
\end{proof}

\begin{cor}\label{cor:tail-transfer}
Suppose a sequence of global initial structures as in
Proposition~\ref{prop:test}, with fixed $C$ and $T\to\infty$, has
level one and agrees isometrically with the above metric on $K_T$.
Suppose $K_T\subset\Omega$ and the sign line there is trivial.
If the initial phase gaps are $\gamma_T>0$ and
$\varepsilon_T+v_T=o(\gamma_T)$, then
\[
    \gamma_T=O(T^{-1}),\qquad
    \varepsilon_T+v_T=o(T^{-1}),\qquad
    \operatorname{vol}_{g_0}(X\setminus K_T)
                   =\frac{56\pi^2}{T}+o(T^{-1}).
\]
\end{cor}
\begin{proof}

Write $e_T=\varepsilon_T+v_T$. The level estimate recalled in
Section~\ref{sec:corner} gives
$\operatorname{vol}_{g_0}X=8\pi^2+O(e_T)$. Choose a parallel unit
section on $K_T$ and multiply it by
$\prod_i\psi(L_i/T)$, where $\psi$ is smooth, $0\le\psi\le1$, $\psi=1$ up to $1/2$
and $\psi=0$ from $3/4$ onwards. Extend by zero. The derivatives are
uniformly bounded because $|d\log L_i|$ is bounded in the cusp
metric. This is an allowed test section for the phase-gap functional
of Subsection~\ref{subsec:criterion}. Its phase integrand vanishes on $K_{T/2}$ and is bounded
elsewhere. Consequently
\[
        \gamma_T\le C_1\operatorname{vol}_{g_0}(X\setminus K_{T/2})
                   \le C_2(T^{-1}+e_T).
\]
Absorb the $e_T$ term using $e_T=o(\gamma_T)$. Subtracting the
volume of $K_T$ proves the last claim.
\end{proof}

In particular, under these hypotheses the whole complementary
region cannot be placed in $\{\chi\ne1\}$. The estimate does not
exclude families that change the cusp metric before this depth.

We can now return to the comparison of the two exteriors. The
limiting volume and the sign on the filling meridian agree
with those for $X_L$. Passing to signs loses the
obstruction seen here, since $2[z]$ vanishes modulo two.
Theorem~\ref{prop:chart} rules out an extension through the
marked holomorphic comparison of rank two.
The smooth type of $X_{5,7}$ remains undetermined by our argument.

\section{Braided tori in homotopy four-spheres and four-balls}
\label{sec:braided-balls}

We return to the two slopes $z$ and $3z-\delta$ of
Section~\ref{sec:comparison}. Since $\delta_0=\delta-4z$, the
second slope, up to sign, is $z+\delta_0$. We realize this change
of meridian by surgery on two braided tori.

We use the double and triple sections that the second author and
B.~Doug Park study in their work on small simply connected
four-manifolds. For the braid construction see also
\cite{AkBraids,APodd,FSbraid,HaysPark,SmithBraids}. Gluing two
torus exteriors of Euler characteristic two gives a closed
manifold of Euler characteristic four. Indeed, the intervening
surface bundle over $T^2$, the torus caps and the gluing
three-tori all have Euler characteristic zero. To keep the Euler
characteristic equal to two, we use a single exterior and perform
both surgeries in its cap. A multisection of degree $d$ contributes $d$
times the chosen twist. In particular, the two identities
\[
                         2-1=3-2=1
\]
give the change of slope we need.

\subsection{The meridian of the surgered cap}

Write $V=D^2\times S^1_u$ and $N=V\times S^1_v$. Denote the
positive boundary of a disk fiber by $c$ and take the product
longitude $u$ on $\partial V$. Let $J=\coprod_i J_i$ be a closed
braid in $\Int V$, oriented in the positive $u$ direction, with
$d_i$ sheets in the component $J_i$. The tori
$T_i=J_i\times S^1_v$ are disjoint multisections over
$S^1_u\times S^1_v$. Let $p_i$ be a positive meridian of $J_i$.
For integers $n_i$ let $N(\mathbf n)$ be obtained by replacing the
neighborhood of each $T_i$ by a torus cap with meridian
$p_i+n_i v$. We use linear attaching maps and keep the original
marking of $\partial N$.

\begin{lemma}\label{lem:braid-cap}
There is an orientation-preserving diffeomorphism
$N(\mathbf n)\to N$ which on the outer boundary takes
\[
              c\longmapsto c-kv,\qquad u\longmapsto u,\qquad
              v\longmapsto v,\qquad k=\sum_i d_i n_i.
\]
In particular, the disk slope of $N(\mathbf n)$ in the original
marking is $c+kv$.
\end{lemma}
\begin{proof}
Put $C=V\setminus\Int\nu J$. Regard $V$ as the exterior of an
unknot in $S^3$, with $u$ the meridian of that unknot. The
meridians $u,p_1,\ldots,p_r$ of the resulting link freely generate
$H_1(C)$, where $r$ is the number of components of $J$. A disk
fiber punctured by the braid gives
\[
                        [c]=\sum_i d_i[p_i].
\]
Choose a smooth map $h\colon C\to\mathbb R/\Z$ of degree zero on
$u$ and degree $-n_i$ on $p_i$. Such a map exists since the circle
represents integral first cohomology. We may take it linear on each
boundary torus and constant in the normal direction on collars,
by homotoping the restrictions within their homotopy classes.
The diffeomorphism
\[
        C\times S^1_v\longrightarrow C\times S^1_v,\qquad
                  (x,t)\longmapsto (x,t+h(x))
\]
takes $p_i+n_i v$ to $p_i$. Hence it extends across every new
cap to the original neighborhood of $T_i$. Indeed a linear
three-torus map preserving the disk slope up to sign extends by
a change of basis on the core, a rotation of the disk depending
on the core point and, if necessary, complex conjugation on the
disk. On the outer boundary the degree of $h$ on $c$ is $-k$,
which gives the formula.
\end{proof}

Let $E$ be a compact connected oriented smooth four-manifold with
boundary $T^3$, $\chi(E)=2$ and $\pi_1(E)=\Z$. Fix a basis
$(m,a,b)$ of the boundary group such that $m$ maps to a generator
and $a,b$ map to zero. Attach $N$ by a fixed orientation-reversing
linear map taking $(c,u,v)$ to $(m,\pm a,b)$, choosing the sign
on $a$ accordingly. Write
\[
           M(k)=E(m+kb),\qquad
           B(k)=M(k)\setminus\Int D,
\]
where $D$ is a fixed closed coordinate ball in $\Int E$ and
$E(\gamma)$ denotes torus filling along the unoriented slope
$\gamma$.
By van Kampen's theorem $\pi_1(M(k))=1$, since the map to
the cap group is surjective with kernel generated by $m+kb$.
As $\chi(M(k))=2$, duality and the Hurewicz and Whitehead
theorems make $M(k)$ a homotopy four-sphere. Lemma~\ref{lem:braid-cap}
identifies $E\cup N(\mathbf n)$ with $M(k)$ by a diffeomorphism
fixed on $E$. Thus the same calculation works relative
to $\partial D$. A triple section alone gives slopes $m+3nb$.
To obtain $m+b$ we add a second orbit.

\begin{figure}[htbp]
\centering
\begin{tikzpicture}[x=1cm,y=1cm,>=Stealth,font=\small]
\foreach \x in {0,6.3}{
 \begin{scope}[shift={(\x,0)}]
  \draw[SGink,thick,fill=SGblue!3] (0,0) ellipse (2.50 and 1.24);
  \draw[SGink,->,thick] (0,1.24) arc[start angle=90,end angle=114,x radius=2.5,y radius=1.24];
  \node[above,SGink] at (0,1.24) {$c$};
  \draw[SGblue,thick,fill=SGblue!5] (-1.08,0) circle (.78);
  \draw[SGblue,->,thick] (-.58,0) arc[start angle=0,end angle=163,radius=.5];
  \draw[SGblue,->,thick] (-1.58,0) arc[start angle=180,end angle=343,radius=.5];
  \foreach \a in {0,180}{\fill[SGblue] (-1.08,0) ++(\a:.5) circle (2.35pt);}
 \end{scope}
}
\draw[SGgreen!85!black,thick,fill=SGgreen!6] (1.08,0) circle (.78);
\fill[SGgreen!85!black] (1.08,0) circle (2.35pt);
\draw[SGpurple,thick,fill=SGpurple!6] (7.38,0) circle (.78);
\foreach \a in {90,210,330}{
 \draw[SGpurple,->,thick] (7.38,0) ++(\a:.52) arc[start angle=\a,delta angle=103,radius=.52];
 \fill[SGpurple] (7.38,0) ++(\a:.52) circle (2.35pt);
}
\node[SGblue] at (-1.13,-1.56) {$p_2+v$};
\node[SGgreen!80!black] at (1.13,-1.56) {$p_1-v$};
\node[SGblue] at (5.17,-1.56) {$p_2-v$};
\node[SGpurple] at (7.43,-1.56) {$p_3+v$};
\node[SGink] at (0,-2.08) {$2-1=1$};
\node[SGink] at (6.3,-2.08) {$-2+3=1$};
\end{tikzpicture}
\caption{The arrows in each disk fiber record only the sheet permutations.
Both pairs of surgeries give the disk slope $c+v$ in the original marking.}
\label{fig:braid-cap}
\end{figure}
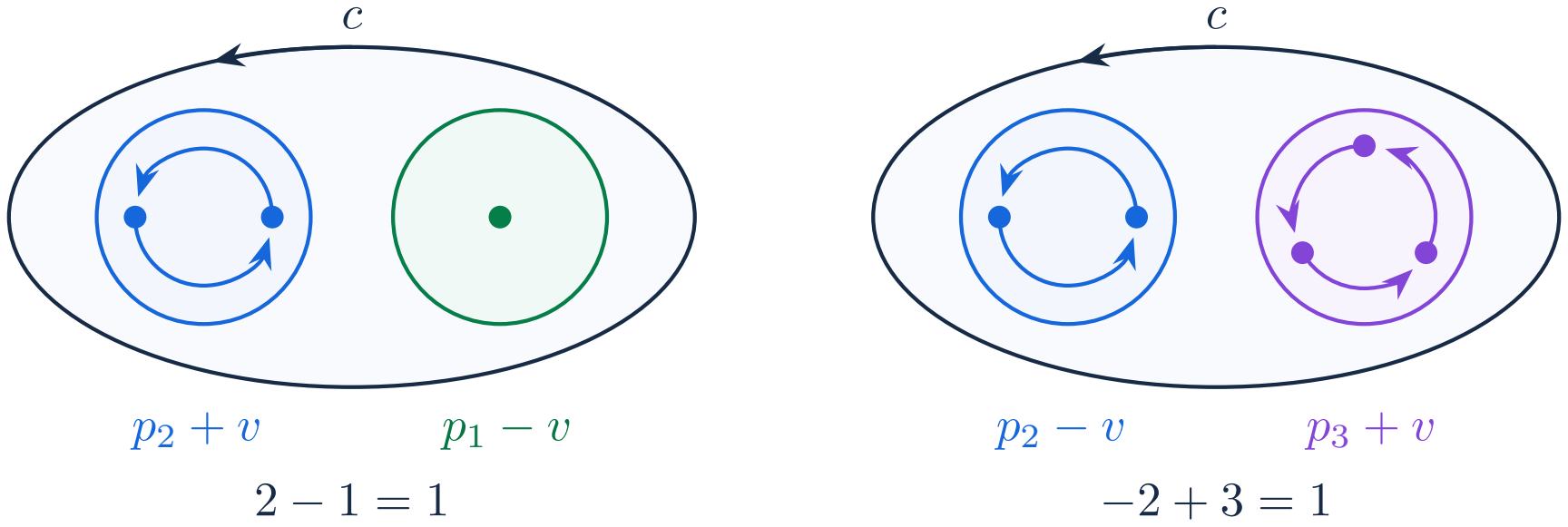

\subsection{Different braids giving the same filling}

In two disjoint subdisks of $D^2$ take a two-strand braid
$\sigma_1^q$, with $q$ an odd prime, and either a stationary
point or the three-strand braid $\sigma_1\sigma_2$. Denote the
second degree by $s=1$ or $3$, respectively. The first picture
in Figure~\ref{fig:braid-cap} is the $2+1+1$ configuration with
the neighborhood of the outer fixed section removed. In the
second we place the moving strands of the $3+1$ configuration
beside the double section in the same disk. Thus the second
picture uses five moving points. We index meridians by the
degrees of the components.

\begin{theorem}\label{thm:braided-presentations}
For either choice of $s$, there are infinitely many pairs of
braided tori in $\Int B(0)$ with pairwise nonhomeomorphic exteriors
such that the two surgeries of Figure~\ref{fig:braid-cap} give
$B(1)$ relative to its boundary. The corresponding surgeries in
$M(0)$ give $M(1)$. The exteriors of the pairs of surgery
cores in $B(1)$ also have pairwise nonisomorphic fundamental groups.
\end{theorem}
\begin{proof}
In the order of the two subdisks take the coefficients $+1,-1$
when $s=1$ and $-1,+1$ when $s=3$. Lemma~\ref{lem:braid-cap} gives $k=1$
in both cases, independently of $q$.

Let $R_{q,s}$ be the exterior of the two tori in $B(0)$. The
inclusion of the outer three-torus into $E\setminus\Int D$ is
surjective on fundamental groups with kernel generated by $u,v$
in the cap coordinates. Van Kampen's theorem gives
\begin{equation}\label{eq:braid-exterior}
 \pi_1(R_{q,s})\cong
 \bigl(\pi_1(C)\times\langle v\rangle\bigr)/
             \langle\!\langle u,v\rangle\!\rangle
 \cong \pi_1(S^3\setminus J).
\end{equation}
Indeed, killing $u$ fills the braid axis by its meridian. We choose
the embedding of $V$ in $S^3$ with product longitude of linking
number zero. The two subdisks trace disjoint solid tori about
parallel zero-framed copies of an unknot. These cores form the
two-component unlink. Shrinking their neighborhoods shows that
$J$ is split. Its components are the $(2,q)$ torus knot and an
unknot, since the closure of $\sigma_1\sigma_2$ destabilizes twice to the
one-strand braid.
Consequently
\[
 \pi_1(R_{q,s})\cong
        \langle x,y\mid x^2=y^q\rangle *\Z .
\]
The relation comes from the annulus on the splitting torus of
the torus knot, whose core runs twice and $q$ times about the
respective solid-torus cores.

For an odd prime $\ell$, write $D_{2\ell}$ for the dihedral group
of order $2\ell$. The number of homomorphisms to this group is
\[
 \bigl|\operatorname{Hom}(\pi_1(R_{q,s}),D_{2\ell})\bigr|
                     =2\ell^2(1+\gcd(q,\ell)).
\]
Indeed $y$ must map to a rotation, since a square is a rotation
and $q$ is odd. For every rotation chosen for $y$ there is a
unique rotation solving the equation for $x$. Each of the $\ell$
reflections is a further choice for $x$ when $y^q=1$. The free
generator has $2\ell$ choices. Taking $\ell=q$ distinguishes this
group from those for all other primes. Finally, deleting smaller
neighborhoods of the new cores adds only collars to $R_{q,s}$.
\end{proof}

\subsection{The four-ball and the inverse sphere surgery}

By Freedman's theorem \cite{Freedman}, $M(k)$ is homeomorphic
to $S^4$. The image of $\partial D$ under such a homeomorphism is
bicollared. Brown's generalized Schoenflies theorem \cite{Brown}
therefore gives $B(k)\cong_{\rm top} B^4$. Moreover,
\begin{equation}\label{eq:braid-ball-criterion}
                B(k)\cong B^4
          \quad\Longleftrightarrow\quad M(k)\cong S^4
\end{equation}
smoothly. In one direction a diffeomorphism $B(k)\to B^4$
extends over the missing ball by Cerf's theorem \cite{Cerf}.
Conversely, the image of the parametrized ball $D$ in the standard
sphere can be shrunk inside itself and straightened in a coordinate
chart by isotopy extension. Its complement is a standard four-ball.
We can prescribe the boundary parametrization by a further
application of Cerf's theorem.

\begin{cor}\label{cor:braid-ball}
For the marked datum fixed in Theorem~\ref{thm:scalar}, take
\[
                 m=z,\qquad a=\mu,\qquad b=\delta_0=\delta-4z .
\]
Each pair of surgeries in Figure~\ref{fig:braid-cap} takes the
standard $S^4$ to $X_L$ and, after puncturing in $E_F$, the
standard four-ball to $X_L^\circ$. Under the hypotheses of Theorem~\ref{thm:scalar}
the resulting sphere and ball are exotic.
\end{cor}
\begin{proof}
Lemma~\ref{lem:XL-homotopy-sphere} and the peripheral calculation
of Section~\ref{sec:comparison} give the required hypotheses on
$E_F$. In particular $\chi(E_F)=\chi(X_L)=2$. For this same
datum and collar, the identity matrix in \cite[Lemma~2.15]{AC}
gives the filling $Q_L$ with meridian $z$. Truncating the product
end does not change the filling. Thus \cite[Theorem~G.1]{AC} gives
\begin{equation}\label{eq:meridional-control}
                  M(0)=E_F(z)=Q_L\cong S^4 .
\end{equation}
The proof uses a circle-valued Morse function with two critical
points of index two and the handle cancellations in
\cite[Lemma~G.3]{AC}. It is independent of the degree calculation.
For the single torus surgery see \cite[Corollary~G.2]{AC}. In the boundary lattice
\[
                  m+b=z+\delta-4z=-(3z-\delta).
\]
Since reversing a meridian does not change the filling, $M(1)\cong
X_L$. Apply Theorem~\ref{thm:braided-presentations} and
\eqref{eq:braid-ball-criterion} at $k=0,1$. The exoticity
assertion follows from Theorem~\ref{thm:scalar} and the same puncture criterion.
\end{proof}

The change of slope alone cannot detect exoticity. For instance, if $E$ is the exterior of
the unknotted torus in $S^4$ with its zero-linking longitudes,
all the slopes $m+kb$ give $S^4$ by the theorem of Montesinos
\cite{Montesinos} (see also \cite[Theorem~5.1]{Larson}). Even in this case the groups in
\eqref{eq:braid-exterior} distinguish the pairs as $q$ varies.
For fixed $q$ the two choices $s=1,3$ give the same group.

The involution construction below gives a second description of
the puncture, independent of \eqref{eq:meridional-control}.

\begin{cor}\label{cor:braid-involution}
Under the hypotheses of Theorem~\ref{thm:scalar}, the puncture
$X_L^\circ$ of Corollary~\ref{cor:braid-ball} is obtained from the
standard four-ball by cutting along an integral homology three-sphere
in its interior and regluing by a free involution. It admits no
Stein domain structure in either orientation.
\end{cor}
\begin{proof}
Take $m=2$ and $J=\{1\}$ in Theorem~\ref{thm:scalar}. Remove a
small coordinate ball from $\Int P$ before making either gluing.
With the identity marking on the common boundary the result is
a punctured $S^4$, hence a standard four-ball. With the other marking
we obtain a punctured $X_L$. The gluing hypersurface and its
involution are disjoint from the boundary of this ball. Any two
oriented coordinate balls in $X_L$ are ambiently isotopic, by
shrinking and moving them along an arc. Cerf's theorem
\cite{Cerf} permits us to match the outer boundary parametrizations.
Finally, a Stein domain structure in either orientation would fill the
unique tight contact structure on $S^3$. The filling argument of
Corollary~\ref{cor:residual} with $\ell=0$ would make the puncture
diffeomorphic to $B^4$, contrary to Corollary~\ref{cor:braid-ball}.
\end{proof}

We now exhibit a common cap for the two fillings after surgery
on a circle and identify the two inverse sphere surgeries.

\begin{prop}\label{prop:braid-belts}
For some oriented $S^2$-bundle $H$ over $S^2$ there is a
diffeomorphism
\[
                  Y=M(0)\ns H\cong M(1)\ns H .
\]
There are two smoothly embedded spheres $F_0,F_1\subset Y$ of
square zero such that surgery on $F_i$ gives $M(i)$.
The pairs $(Y,F_i)$ are homeomorphic. Their exteriors are
diffeomorphic if and only if $M(0)$ and $M(1)$ are
diffeomorphic. Moreover, the pairs $(Y,F_0)$ and $(Y,F_1)$ are
related by the two torus surgeries of
Theorem~\ref{thm:braided-presentations}, away from the sphere.
\end{prop}
\begin{proof}
The slopes $\alpha=m$, $\beta=m+b$ and $a$ form a basis.
Write the caps as $S^1_a\times V_\alpha$ and $S^1_a\times V_\beta$,
where $V_\alpha=D^2_\alpha\times S^1_\beta$ and
$V_\beta=S^1_\alpha\times D^2_\beta$. These are the two solid
tori in $\partial(D^2_\alpha\times D^2_\beta)$.

Split $S^1_a$ into closed arcs $I,J$ with disjoint interiors.
Keep $I\times V_\alpha$ and $J\times V_\beta$. At each common
endpoint attach one copy of $D^2_\alpha\times D^2_\beta$ to
these two pieces along the indicated solid tori by the product
coordinates. Round corners and glue the resulting cap to $E$ by
the original marking on $S^1_a\times S^1_\alpha\times S^1_\beta$.
Call the result $Y$. To check orientations let $\epsilon$ be the
sign of $(a,\alpha,\beta)$ on $\bd E$. Orient the two cap models
by $\epsilon$ and $-\epsilon$ times their displayed product
orientations, respectively. Orient $I,J$ along $S^1_a$. At
$x\in\bd I$ give the four-ball the product orientation multiplied
by $-\epsilon\,\mathrm{sgn}_{\bd I}(x)$. Since the endpoint signs
of $I,J$ are opposite, both attaching maps reverse the boundary
orientations.

In $M(0)$ put $B=J\times D^2_\alpha$. Surgery with the product
framing on $\{p\}\times S^1_\beta$, $p\in\Int B$, replaces
$B\times S^1_\beta$ by
\[
 \partial B\times D^2_\beta
 =(\partial J\times D^2_\alpha\times D^2_\beta)
      \cup(J\times V_\beta).
\]
One may use a smaller ball about $p$ and absorb the intervening
collar, keeping the outer marking fixed. This gives $Y$.
Interchanging $(J,\alpha)$ with $(I,\beta)$ gives the same cap
from $M(1)$. Surgery on the respective belt sphere $F_i$ recovers
$M(i)$.

Move each circle to a fixed round circle in a ball in $\Int E$
off $D$. This is possible since each $M(i)$ is simply connected
and a generic homotopy of circles in dimension four is an isotopy.
Transport the framings independently. Surgery on the round circle
in $S^4$ glues two copies of $D^2\times S^2$ by the framing loop
in $\mathrm{SO}(3)$, with the belt sphere a fiber. Thus
$Y\cong M(i)\ns H_i$, where the two framings give $S^2\times S^2$
and $\mathbb{CP}^2\ns\overline{\mathbb{CP}}^{\,2}$.
Since $H_2(M(i))=0$, the parity of $Y$ selects the same bundle
$H$ and hence the same framing on both sides. Choose the two pair identifications
$\Phi_i\colon(Y,F_i)\to(M(i)\ns H,F)$ independently, with $F$
a fiber. Pull the braided tori back by $\Phi_0$. In the round-circle
model the ball misses $N$, so the torus surgeries commute with
circle surgery and leave $F$ untouched. Use $\Phi_1^{-1}$ on the
result. This requires no simultaneous isotopy fixing the tori.

The exterior of $F_i$ is $(S^2\times D^2)\ns M(i)$, since the
bundle is trivial over the complement of an open disk in its base.
A homeomorphism of the punctured homotopy spheres respecting the boundary
markings gives a homeomorphism of pairs by the identity on the
bundle piece. A diffeomorphism of $M(0)$ with $M(1)$ likewise gives a
diffeomorphism of these exteriors. Conversely, any diffeomorphism
of the exteriors, straightened in collars, extends across the
inverse surgery since every
diffeomorphism of $S^1\times S^2$ extends over $S^1\times B^3$
by Laudenbach-Po\'enaru \cite{LP}.
\end{proof}

By \eqref{eq:meridional-control}, under the hypotheses of
Theorem~\ref{thm:scalar}, one of the two standard sphere bundles
contains topologically equivalent spheres with nondiffeomorphic
exteriors. As $q$ varies the torus pairs in this bundle retain the distinct groups
\eqref{eq:braid-exterior}, since the connected sum with $H$ takes
place in a ball in their exterior. The distinction between the
two inverse surgeries lies in the choice of the belt sphere. The argument does not distinguish
an exotic smooth structure on the rank-two manifold.

\subsection{Twist knots and the stevedore}\label{subsec:stevedore}

The trefoil and the figure-eight admit braid representatives on
two and three strands, respectively. The same difference of one
occurs throughout the twist family. We apply
Lemma~\ref{lem:braid-cap} with two nontrivial twist knots in
place of the knot and unknot of Theorem~\ref{thm:braided-presentations}.

Write $K_n=J(2,2n)$ in the convention of \cite[\S2.3]{MPvL}.
Here $K_0$ is the unknot, $K_1=3_1$, $K_{-1}=4_1$,
$K_2=5_2$ and $K_{-2}=6_1$, the stevedore. We use the knots as
closed braids in $V$, with the product framing used in
\eqref{eq:braid-exterior}. For $r\ge1$ put
$A_r=\sigma_2\cdots\sigma_r$, $A_1=1$, and
$\mathcal B_r=\sigma_r\cdots\sigma_1$. Up to mirror we may take
\[
\begin{aligned}
 \beta_r    &=\sigma_1 A_r\sigma_r \mathcal B_r A_r^{-1}
                                  &&\text{on }r+1\text{ strands},\\
 \beta_{-r} &=\sigma_1 A_r\sigma_{r+1}^{-1}\mathcal B_r A_r^{-1}
                         \sigma_{r+1}^{-1}
                                  &&\text{on }r+2\text{ strands}.
\end{aligned}
\]
For $r\ge2$ these are the twist braids of
Suffczy\'nski \cite[(3.1) and (4.1)]{Suff}. For $r=1$ the words
are $\sigma_1^3$ and $(\sigma_1\sigma_2^{-1})^2$.
Reflecting a braid changes each crossing sign and preserves the
positive covering degree over $S^1_u$.

\begin{samepage}
\begin{prop}\label{prop:twist-cap}
Place $\beta_{-r}$ and $\beta_r$ in disjoint subdisks and let
$p_{-r},p_r$ be the meridians of their product tori. For every
$r\ge1$, the two fillings along
\begin{equation}\label{eq:twist-unit}
                      p_{-r}+v,\qquad p_r-v
\end{equation}
give $M(1)$ and, relative to $\partial D$, $B(1)$. As $r$ varies,
the exteriors of the unordered pairs have pairwise nonisomorphic
fundamental groups, both before and after surgery.
\end{prop}
\end{samepage}
\begin{proof}
The two contributions to $k$ in Lemma~\ref{lem:braid-cap} are
$r+2$ and $-(r+1)$. Their sum is one. Write
$G_n=\pi_1(S^3\setminus K_n)$. By \eqref{eq:braid-exterior}
and the splitting of the two subdisks, the group of the exterior
is $G_{-r}*G_r$. Removing the surgery cores gives the same group.

We compute the dihedral counts for all odd $\ell\ge3$, including
composite $\ell$. By \cite[(4)-(5)]{MPvL},
\[
      G_n=\langle x,y\mid xw^n=w^ny\rangle,\qquad
      w=xy^{-1}x^{-1}y .
\]
Write $D_{2\ell}=\langle R,S\mid R^\ell=S^2=1,\ SRS=R^{-1}\rangle$.
Since $x$ and $y$ are conjugate, their images are both rotations
or both reflections. Rotations give $\ell$ choices, as they
commute and must coincide. For $x\mapsto R^iS$ and $y\mapsto R^jS$,
the word $w$ maps to $R^{2(i-j)}$ and the relation becomes
$(4n-1)(i-j)=0$ modulo $\ell$. Hence
\[
 \bigl|\operatorname{Hom}(G_n,D_{2\ell})\bigr|
              =\ell\bigl(1+\gcd(\ell,4n-1)\bigr).
\]
The counts multiply for a free product. Dividing the count for
$G_{-r}*G_r$ by $\ell^2$ and taking the maximum over odd $\ell$
gives $(4r+2)(4r)$, attained at $\ell=(4r+1)(4r-1)$.
This strictly increasing number recovers $r$ without marking
either torus.
\end{proof}

\begin{figure}[htbp]
\centering
\begin{tikzpicture}[font=\small]
\begin{scope}[shift={(0,0)}]
\node[SGink] at (2.925,1.68) {$K_{-2}=6_1$};
\node[font=\scriptsize,SGink] at (0.4179,1.14) {$\sigma_3^{-1}$};
\draw[SGblue,line width=1.3pt,line cap=round] (0.0000,0.7050) .. controls (0.4011,0.7050) and (0.4346,0.7050) .. (0.8357,0.7050);
\draw[SGred,line width=1.3pt,line cap=round] (0.0000,0.2350) .. controls (0.4011,0.2350) and (0.4346,0.2350) .. (0.8357,0.2350);
\draw[SGgreen,line width=1.3pt,line cap=round] (0.0000,-0.2350) .. controls (0.4011,-0.2350) and (0.4346,-0.7050) .. (0.8357,-0.7050);
\draw[white,line width=4.7pt,line cap=butt] (0.0000,-0.7050) .. controls (0.4011,-0.7050) and (0.4346,-0.2350) .. (0.8357,-0.2350);
\draw[SGpurple,line width=1.3pt,line cap=round] (0.0000,-0.7050) .. controls (0.4011,-0.7050) and (0.4346,-0.2350) .. (0.8357,-0.2350);
\node[font=\scriptsize,SGink] at (1.2536,1.14) {$\sigma_1$};
\draw[SGred,line width=1.3pt,line cap=round] (0.8357,0.2350) .. controls (1.2369,0.2350) and (1.2703,0.7050) .. (1.6714,0.7050);
\draw[SGpurple,line width=1.3pt,line cap=round] (0.8357,-0.2350) .. controls (1.2369,-0.2350) and (1.2703,-0.2350) .. (1.6714,-0.2350);
\draw[SGgreen,line width=1.3pt,line cap=round] (0.8357,-0.7050) .. controls (1.2369,-0.7050) and (1.2703,-0.7050) .. (1.6714,-0.7050);
\draw[white,line width=4.7pt,line cap=butt] (0.8357,0.7050) .. controls (1.2369,0.7050) and (1.2703,0.2350) .. (1.6714,0.2350);
\draw[SGblue,line width=1.3pt,line cap=round] (0.8357,0.7050) .. controls (1.2369,0.7050) and (1.2703,0.2350) .. (1.6714,0.2350);
\node[font=\scriptsize,SGink] at (2.0893,1.14) {$\sigma_2$};
\draw[SGred,line width=1.3pt,line cap=round] (1.6714,0.7050) .. controls (2.0726,0.7050) and (2.1060,0.7050) .. (2.5071,0.7050);
\draw[SGpurple,line width=1.3pt,line cap=round] (1.6714,-0.2350) .. controls (2.0726,-0.2350) and (2.1060,0.2350) .. (2.5071,0.2350);
\draw[SGgreen,line width=1.3pt,line cap=round] (1.6714,-0.7050) .. controls (2.0726,-0.7050) and (2.1060,-0.7050) .. (2.5071,-0.7050);
\draw[white,line width=4.7pt,line cap=butt] (1.6714,0.2350) .. controls (2.0726,0.2350) and (2.1060,-0.2350) .. (2.5071,-0.2350);
\draw[SGblue,line width=1.3pt,line cap=round] (1.6714,0.2350) .. controls (2.0726,0.2350) and (2.1060,-0.2350) .. (2.5071,-0.2350);
\node[font=\scriptsize,SGink] at (2.9250,1.14) {$\sigma_1^{-1}$};
\draw[SGred,line width=1.3pt,line cap=round] (2.5071,0.7050) .. controls (2.9083,0.7050) and (2.9417,0.2350) .. (3.3429,0.2350);
\draw[SGblue,line width=1.3pt,line cap=round] (2.5071,-0.2350) .. controls (2.9083,-0.2350) and (2.9417,-0.2350) .. (3.3429,-0.2350);
\draw[SGgreen,line width=1.3pt,line cap=round] (2.5071,-0.7050) .. controls (2.9083,-0.7050) and (2.9417,-0.7050) .. (3.3429,-0.7050);
\draw[white,line width=4.7pt,line cap=butt] (2.5071,0.2350) .. controls (2.9083,0.2350) and (2.9417,0.7050) .. (3.3429,0.7050);
\draw[SGpurple,line width=1.3pt,line cap=round] (2.5071,0.2350) .. controls (2.9083,0.2350) and (2.9417,0.7050) .. (3.3429,0.7050);
\node[font=\scriptsize,SGink] at (3.7607,1.14) {$\sigma_3^{-1}$};
\draw[SGpurple,line width=1.3pt,line cap=round] (3.3429,0.7050) .. controls (3.7440,0.7050) and (3.7774,0.7050) .. (4.1786,0.7050);
\draw[SGred,line width=1.3pt,line cap=round] (3.3429,0.2350) .. controls (3.7440,0.2350) and (3.7774,0.2350) .. (4.1786,0.2350);
\draw[SGblue,line width=1.3pt,line cap=round] (3.3429,-0.2350) .. controls (3.7440,-0.2350) and (3.7774,-0.7050) .. (4.1786,-0.7050);
\draw[white,line width=4.7pt,line cap=butt] (3.3429,-0.7050) .. controls (3.7440,-0.7050) and (3.7774,-0.2350) .. (4.1786,-0.2350);
\draw[SGgreen,line width=1.3pt,line cap=round] (3.3429,-0.7050) .. controls (3.7440,-0.7050) and (3.7774,-0.2350) .. (4.1786,-0.2350);
\node[font=\scriptsize,SGink] at (4.5964,1.14) {$\sigma_2$};
\draw[SGpurple,line width=1.3pt,line cap=round] (4.1786,0.7050) .. controls (4.5797,0.7050) and (4.6131,0.7050) .. (5.0143,0.7050);
\draw[SGgreen,line width=1.3pt,line cap=round] (4.1786,-0.2350) .. controls (4.5797,-0.2350) and (4.6131,0.2350) .. (5.0143,0.2350);
\draw[SGblue,line width=1.3pt,line cap=round] (4.1786,-0.7050) .. controls (4.5797,-0.7050) and (4.6131,-0.7050) .. (5.0143,-0.7050);
\draw[white,line width=4.7pt,line cap=butt] (4.1786,0.2350) .. controls (4.5797,0.2350) and (4.6131,-0.2350) .. (5.0143,-0.2350);
\draw[SGred,line width=1.3pt,line cap=round] (4.1786,0.2350) .. controls (4.5797,0.2350) and (4.6131,-0.2350) .. (5.0143,-0.2350);
\node[font=\scriptsize,SGink] at (5.4321,1.14) {$\sigma_1$};
\draw[SGgreen,line width=1.3pt,line cap=round] (5.0143,0.2350) .. controls (5.4154,0.2350) and (5.4489,0.7050) .. (5.8500,0.7050);
\draw[SGred,line width=1.3pt,line cap=round] (5.0143,-0.2350) .. controls (5.4154,-0.2350) and (5.4489,-0.2350) .. (5.8500,-0.2350);
\draw[SGblue,line width=1.3pt,line cap=round] (5.0143,-0.7050) .. controls (5.4154,-0.7050) and (5.4489,-0.7050) .. (5.8500,-0.7050);
\draw[white,line width=4.7pt,line cap=butt] (5.0143,0.7050) .. controls (5.4154,0.7050) and (5.4489,0.2350) .. (5.8500,0.2350);
\draw[SGpurple,line width=1.3pt,line cap=round] (5.0143,0.7050) .. controls (5.4154,0.7050) and (5.4489,0.2350) .. (5.8500,0.2350);
\node[SGink] at (2.925,-1.13) {$p_{-2}+v$};
\end{scope}
\begin{scope}[shift={(6.65,0)}]
\node[SGink] at (2.925,1.68) {$K_2=5_2$};
\node[font=\scriptsize,SGink] at (0.4875,1.14) {$\sigma_1$};
\draw[SGturq!90!black,line width=1.3pt,line cap=round] (0.0000,0.0000) .. controls (0.4680,0.0000) and (0.5070,0.4700) .. (0.9750,0.4700);
\draw[SGred,line width=1.3pt,line cap=round] (0.0000,-0.4700) .. controls (0.4680,-0.4700) and (0.5070,-0.4700) .. (0.9750,-0.4700);
\draw[white,line width=4.7pt,line cap=butt] (0.0000,0.4700) .. controls (0.4680,0.4700) and (0.5070,0.0000) .. (0.9750,0.0000);
\draw[SGpurple,line width=1.3pt,line cap=round] (0.0000,0.4700) .. controls (0.4680,0.4700) and (0.5070,0.0000) .. (0.9750,0.0000);
\node[font=\scriptsize,SGink] at (1.4625,1.14) {$\sigma_2$};
\draw[SGturq!90!black,line width=1.3pt,line cap=round] (0.9750,0.4700) .. controls (1.4430,0.4700) and (1.4820,0.4700) .. (1.9500,0.4700);
\draw[SGred,line width=1.3pt,line cap=round] (0.9750,-0.4700) .. controls (1.4430,-0.4700) and (1.4820,0.0000) .. (1.9500,0.0000);
\draw[white,line width=4.7pt,line cap=butt] (0.9750,0.0000) .. controls (1.4430,0.0000) and (1.4820,-0.4700) .. (1.9500,-0.4700);
\draw[SGpurple,line width=1.3pt,line cap=round] (0.9750,0.0000) .. controls (1.4430,0.0000) and (1.4820,-0.4700) .. (1.9500,-0.4700);
\node[font=\scriptsize,SGink] at (2.4375,1.14) {$\sigma_2$};
\draw[SGturq!90!black,line width=1.3pt,line cap=round] (1.9500,0.4700) .. controls (2.4180,0.4700) and (2.4570,0.4700) .. (2.9250,0.4700);
\draw[SGpurple,line width=1.3pt,line cap=round] (1.9500,-0.4700) .. controls (2.4180,-0.4700) and (2.4570,0.0000) .. (2.9250,0.0000);
\draw[white,line width=4.7pt,line cap=butt] (1.9500,0.0000) .. controls (2.4180,0.0000) and (2.4570,-0.4700) .. (2.9250,-0.4700);
\draw[SGred,line width=1.3pt,line cap=round] (1.9500,0.0000) .. controls (2.4180,0.0000) and (2.4570,-0.4700) .. (2.9250,-0.4700);
\node[font=\scriptsize,SGink] at (3.4125,1.14) {$\sigma_2$};
\draw[SGturq!90!black,line width=1.3pt,line cap=round] (2.9250,0.4700) .. controls (3.3930,0.4700) and (3.4320,0.4700) .. (3.9000,0.4700);
\draw[SGred,line width=1.3pt,line cap=round] (2.9250,-0.4700) .. controls (3.3930,-0.4700) and (3.4320,0.0000) .. (3.9000,0.0000);
\draw[white,line width=4.7pt,line cap=butt] (2.9250,0.0000) .. controls (3.3930,0.0000) and (3.4320,-0.4700) .. (3.9000,-0.4700);
\draw[SGpurple,line width=1.3pt,line cap=round] (2.9250,0.0000) .. controls (3.3930,0.0000) and (3.4320,-0.4700) .. (3.9000,-0.4700);
\node[font=\scriptsize,SGink] at (4.3875,1.14) {$\sigma_1$};
\draw[SGred,line width=1.3pt,line cap=round] (3.9000,0.0000) .. controls (4.3680,0.0000) and (4.4070,0.4700) .. (4.8750,0.4700);
\draw[SGpurple,line width=1.3pt,line cap=round] (3.9000,-0.4700) .. controls (4.3680,-0.4700) and (4.4070,-0.4700) .. (4.8750,-0.4700);
\draw[white,line width=4.7pt,line cap=butt] (3.9000,0.4700) .. controls (4.3680,0.4700) and (4.4070,0.0000) .. (4.8750,0.0000);
\draw[SGturq!90!black,line width=1.3pt,line cap=round] (3.9000,0.4700) .. controls (4.3680,0.4700) and (4.4070,0.0000) .. (4.8750,0.0000);
\node[font=\scriptsize,SGink] at (5.3625,1.14) {$\sigma_2^{-1}$};
\draw[SGred,line width=1.3pt,line cap=round] (4.8750,0.4700) .. controls (5.3430,0.4700) and (5.3820,0.4700) .. (5.8500,0.4700);
\draw[SGturq!90!black,line width=1.3pt,line cap=round] (4.8750,0.0000) .. controls (5.3430,0.0000) and (5.3820,-0.4700) .. (5.8500,-0.4700);
\draw[white,line width=4.7pt,line cap=butt] (4.8750,-0.4700) .. controls (5.3430,-0.4700) and (5.3820,0.0000) .. (5.8500,0.0000);
\draw[SGpurple,line width=1.3pt,line cap=round] (4.8750,-0.4700) .. controls (5.3430,-0.4700) and (5.3820,0.0000) .. (5.8500,0.0000);
\node[SGink] at (2.925,-1.13) {$p_2-v$};
\end{scope}
\end{tikzpicture}
\caption{The stevedore knot and $5_2$. Read from left to right and join ends
at equal heights. For $\sigma_i$ the upper incoming strand passes over.}
\label{fig:stevedore}
\end{figure}
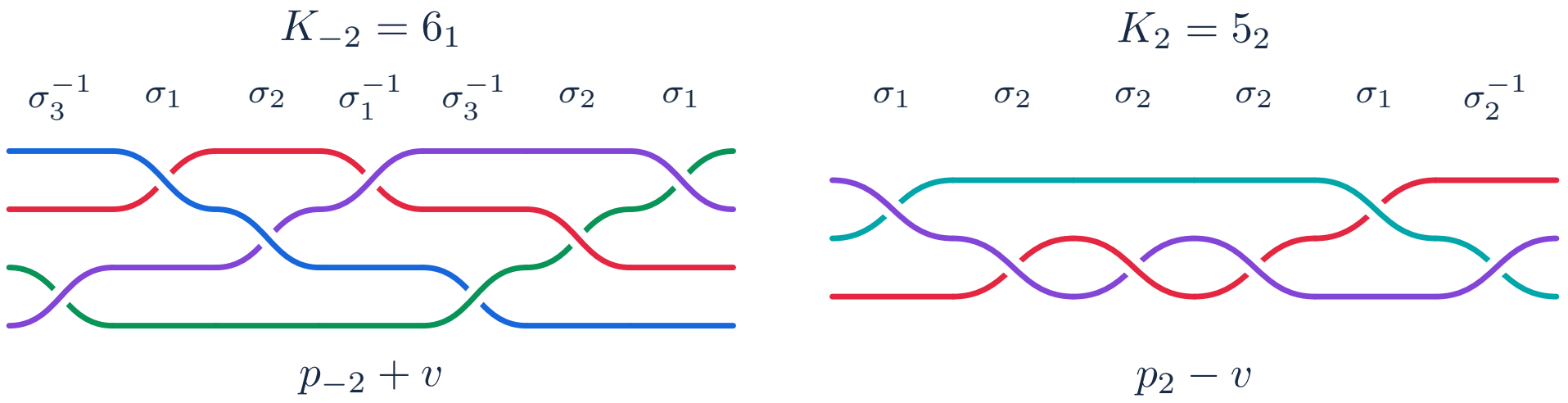

For $r=2$ the contribution is $4-3=1$ from $6_1$ and $5_2$. Figure~\ref{fig:stevedore}
uses the four-strand word of Dennis and Bode \cite[\S6]{DennisBode}.
To obtain it from $\beta_{-2}$ move the final $\sigma_3^{-1}$
to the front, use
$\sigma_2\sigma_1\sigma_2^{-1}=\sigma_1^{-1}\sigma_2\sigma_1$,
and commute $\sigma_1^{-1}$ past $\sigma_3^{-1}$.
The integers $9$ and $7$ in the two dihedral counts are also
the determinants of $6_1$ and $5_2$. Indeed
$\Delta_{K_n}(t)=n(t+t^{-1})+1-2n$ by
\cite[Lemma~7.3]{MPvL}.

One can instead keep a stationary point in a separate
subdisk beside any $d$-strand representative of $K_n$. With $p_*$ the corresponding section
meridian, take $p_n+v$ and $p_*-(d-1)v$. This gives the same
change of slope, including for $n=0$ with $d=1$. In particular,
the stevedore and a single section use $p_{-2}+v$ and $p_*-3v$.
Here the group is $G_n*\Z$. Its dihedral count divided by
$2\ell^2$ has maximum $1+|4n-1|$ over odd $\ell$. This determines
even the sign of $n$, since $4n-1$ is always $-1$ modulo four.

We may even keep the four-strand stevedore torus fixed while
varying its companion through the entire twist family.

\begin{cor}\label{cor:fixed-stevedore}
For every $n\in\Z$ there is a pair with closed braid components
$6_1$ and $K_n$ giving $M(1)$ and $B(1)$. The stevedore torus is
independent of $n$ and the exterior group determines $n$.
\end{cor}
\begin{proof}
In the other subdisk stabilize a braid for $K_n$ to the first
strand number $d=4h-1$ at least as large as its initial degree.
Each stabilization adds a last strand with a single crossing and
preserves the knot closure. Use meridians $p$ on the fixed torus
and $p'$ on the companion. The slopes $p+hv$ and $p'-v$ give
$k=4h-d=1$. For $K_2=5_2$ this recovers Figure~\ref{fig:stevedore}
with $h=1$. The exterior group is $G_{-2}*G_n$. Its dihedral
count divided by $\ell^2$ has maximum $10(1+|4n-1|)$, attained
when $\ell$ is an odd multiple of both $9$ and $|4n-1|$.
\end{proof}

For the single marked datum of Corollary~\ref{cor:braid-ball}
all these constructions give
\[
             E_F(z+\delta_0)=E_F(3z-\delta)\cong X_L
\]
with unoriented filling slopes. Under the hypotheses of
Theorem~\ref{thm:scalar} for this choice of $L$, this is an exotic
four-sphere, and
deleting $D$ gives the exotic ball of Corollary~\ref{cor:braid-involution}.
The starting sphere is $S^4$ by \eqref{eq:meridional-control}. Varying the twist knot changes the exterior group and
leaves the filled manifold fixed. For the unknotted exterior the
same surgeries give the standard sphere for every $n$.

\section*{AI disclosure}
We used a large language model (LLM) to prepare figures, edit
grammar, and check references. The mathematical ideas we introduce
are our own and build on our prior work. We take full responsibility
for the content of this paper.


\begin{thebibliography}{99}
\setlength{\itemsep}{0pt}
\raggedright
\bibitem{ABDP}
P.~Aceto, C.~Bregman, C.~W.~Davis, J.~Park and A.~Ray,
\hyp{https://doi.org/10.1112/jlms.70600}{Isotopy and equivalence of
knots in $3$-manifolds}, J. Lond. Math. Soc. (2) \textbf{113}
(2026), no.~6, Paper No.~e70600.
\bibitem{AkHomology}
S.~Akbulut,
\hyp{https://doi.org/10.1017/S0305004100053718}{On $2$-dimensional
homology classes of $4$-manifolds},
Math. Proc. Cambridge Philos. Soc. \textbf{82} (1977), no.~1, 99-106.
\bibitem{AkExotic}
S.~Akbulut,
\hyp{https://doi.org/10.4310/jdg/1214446321}{An exotic $4$-manifold},
J. Differential Geom. \textbf{33} (1991), 357-361.
\bibitem{AAPY}
S.~Akbulut, A.~Akhmedov, B.~D.~Park and E.~Z.~Y{\i}ld{\i}z,
\emph{Contractible fillings, exotic embeddings of homology
three-spheres, and braided surface bundles},
\href{https://arxiv.org/abs/2612.17198v1}{arXiv:2612.17198v1} (2026).
\bibitem{AAYAnalyticAppendix}
S.~Akbulut, A.~Akhmedov and E.~Z.~Y{\i}ld{\i}z,
\emph{Using the OpenAI and Alp\"oge-Claude computations: an analytic
appendix to Absolutely exotic Stein domains and the smooth
four-dimensional Poincar\'e conjecture}, companion preprint,
version 1.5, December 13, 2026. An earlier
\href{https://github.com/akhmedov-coder/Stein-Gluings-Analytic-Appendix/blob/af644d80ba002bd038a10697f563345798d1e1a8/Stein_Gluings_Analytic_Appendix.pdf}{version 1.2}
is available at commit \texttt{af644d8}.
\bibitem{AM}
S.~Akbulut and R.~Matveyev,
\hyp{https://arxiv.org/abs/math/0010166}{A convex decomposition theorem
for $4$-manifolds}, Internat. Math. Res. Notices \textbf{1998}, no.~7,
371-381.
\bibitem{AMAdj}
S.~Akbulut and R.~Matveyev,
\hyp{https://arxiv.org/abs/math/0011055}{Exotic structures and adjunction
inequality}, Turkish J. Math. \textbf{21} (1997), no.~1, 47-53.
\bibitem{AR}
S.~Akbulut and D.~Ruberman,
\hyp{https://arxiv.org/abs/1410.1461}{Absolutely exotic compact
$4$-manifolds}, Comment. Math. Helv. \textbf{91} (2016), 1-19.
\bibitem{AYasui}
S.~Akbulut and K.~Yasui,
\hyp{https://www.gokovagt.org/journal/2012/jggt12-akbuyasu.pdf}{Stein
$4$-manifolds and corks}, J. G\"okova Geom. Topol. GGT \textbf{6}
(2012), 58-79.
\bibitem{AY}
S.~Akbulut and E.~Z.~Y{\i}ld{\i}z,
\hyp{https://www.gokovagt.org/journal/2019/jggt19-akbuyildiz.pdf}{Knot
concordances in $S^1\times S^2$ and exotic smooth $4$-manifolds},
J. G\"okova Geom. Topol. GGT \textbf{13} (2019), 41-52.
\bibitem{AkSmall}
A.~Akhmedov,
\hyp{https://doi.org/10.2140/agt.2008.8.1781}{Small exotic $4$-manifolds},
Algebr. Geom. Topol. \textbf{8} (2008), 1781-1794.
\bibitem{AkRuled}
A.~Akhmedov,
\emph{Braided multisections and symplectic four-manifolds with the
rational cohomology of $S^2\times S^2$},
\href{https://arxiv.org/abs/2609.11727}{arXiv:2609.11727} (2026).
\bibitem{AkBraids}
A.~Akhmedov,
\emph{Braided surfaces and small exotic $4$-manifolds},
Proc. 30th G\"okova Geometry-Topology Conference (G\"okova, 2025),
74-97, \href{https://arxiv.org/abs/2610.00409}{arXiv:2610.00409}.
\bibitem{AkStein}
A.~Akhmedov,
\emph{Braided multisections and aspherical Stein fillings},
\href{https://arxiv.org/abs/2611.01833}{arXiv:2611.01833} (2026).
\bibitem{APsmall}
A.~Akhmedov and B.~D.~Park,
\hyp{https://doi.org/10.1007/s00222-008-0118-x}{Exotic smooth structures
on small $4$-manifolds}, Invent. Math. \textbf{173} (2008), 209-223.
\bibitem{APodd}
A.~Akhmedov and B.~D.~Park,
\hyp{https://doi.org/10.1007/s00222-010-0254-y}{Exotic smooth structures
on small $4$-manifolds with odd signatures},
Invent. Math. \textbf{181} (2010), 577-603.
\bibitem{APsphere}
A.~Akhmedov and B.~D.~Park,
\emph{Homotopy four-spheres, projective planes, and circle surgery},
\href{https://arxiv.org/abs/2612.08655v2}{arXiv:2612.08655v2} (2026).
\bibitem{APYbraids}
A.~Akhmedov, B.~D.~Park and S.-K.~Yeung,
\emph{Fibered-knot braids and symplectic fake quadrics},
\href{https://arxiv.org/abs/2611.31820}{arXiv:2611.31820} (2026).
\bibitem{AC}
\hyp{https://github.com/manolesc/ExoticFourSphere/blob/42f406f07f63d6769da9ccfefe877257e7a2a8ec/exotic4sphere.pdf}{An
exotic $4$-sphere}, full manuscript accompanying the Alp\"oge-Claude
construction, 259 pp., in the
\href{https://github.com/manolesc/ExoticFourSphere}{ExoticFourSphere}
repository, accessed December 12, 2026.
\bibitem{AKMR}
D.~Auckly, H.~J.~Kim, P.~Melvin and D.~Ruberman,
\hyp{https://arxiv.org/abs/1602.07650}{Equivariant corks},
Algebr. Geom. Topol. \textbf{17} (2017), 1771-1783.
\bibitem{Auvray}
H.~Auvray,
\hyp{https://arxiv.org/abs/1109.3159}{The space of Poincar\'e type
K\"ahler metrics on the complement of a divisor},
J. Reine Angew. Math. \textbf{722} (2017), 1-64.
\bibitem{BH}
C.~B\"ar and B.~Hanke,
\hyp{https://arxiv.org/abs/2012.09127}{Boundary conditions for scalar curvature},
arXiv:2012.09127.
\bibitem{Brown}
M.~Brown, \hyp{https://doi.org/10.1090/S0002-9904-1960-10420-X}{A proof
of the generalized Schoenflies theorem},
Bull. Amer. Math. Soc. \textbf{66} (1960), 74-76.
\bibitem{CalcutDu}
J.~S.~Calcut and Y.~Du,
\emph{Mazur's knot and the octahedron},
\href{https://arxiv.org/abs/2606.17335v3}{arXiv:2606.17335v3} (2026).
\bibitem{Cerf}
J.~Cerf, \emph{Sur les diff\'eomorphismes de la sph\`ere de dimension
trois ($\Gamma_4=0$)}, Lecture Notes in Mathematics, vol.~53,
Springer-Verlag, Berlin-New York, 1968.
\bibitem{CE}
K.~Cieliebak and Y.~Eliashberg,
\emph{From Stein to Weinstein and back: symplectic geometry of affine
complex manifolds}, American Mathematical Society Colloquium
Publications, vol.~59, American Mathematical Society, Providence, RI,
2012.
\bibitem{CM}
C.~Ciliberto and R.~Miranda,
\hyp{https://www.math.colostate.edu/~miranda/preprints/HomogeneousInterpolationOnTenPoints-JAG.pdf}{Homogeneous interpolation on ten points},
J. Algebraic Geom. \textbf{20} (2011), 685-726.
\bibitem{DennisBode}
M.~R.~Dennis and B.~Bode,
\hyp{https://arxiv.org/abs/1612.06801}{Constructing a polynomial
whose nodal set is the three-twist knot $5_2$},
J. Phys. A \textbf{50} (2017), no.~26, 265204.
\bibitem{DG}
F.~Ding and H.~Geiges,
\hyp{https://arxiv.org/abs/math/0610284}{A unique decomposition theorem
for tight contact $3$-manifolds}, Enseign. Math. (2) \textbf{53} (2007),
333-345.
\bibitem{Eli}
Y.~Eliashberg, \emph{Filling by holomorphic discs and its applications},
Geometry of low-dimensional manifolds, 2 (Durham, 1989), London Math.
Soc. Lecture Note Ser., vol.~151, Cambridge Univ. Press, Cambridge,
1990, pp.~45-67.
\bibitem{EliTight}
Y.~Eliashberg, \hyp{https://doi.org/10.5802/aif.1288}{Contact
$3$-manifolds twenty years since J. Martinet's work},
Ann. Inst. Fourier (Grenoble) \textbf{42} (1992), 165-192.
\bibitem{FN}
E.~Fadell and L.~Neuwirth,
\hyp{https://doi.org/10.7146/math.scand.a-10517}{Configuration spaces},
Math. Scand. \textbf{10} (1962), 111-118.
\bibitem{FSbraid}
R.~Fintushel and R.~J.~Stern,
\hyp{https://doi.org/10.4310/jdg/1214425276}{Symplectic surfaces in a
fixed homology class}, J. Differential Geom. \textbf{52} (1999), 203-222.
\bibitem{FS}
R.~Fintushel and R.~J.~Stern,
\hyp{https://doi.org/10.2140/agt.2011.11.1649}{Pinwheels and nullhomologous surgery on $4$-manifolds with $b^+=1$},
Algebr. Geom. Topol. \textbf{11} (2011), 1649-1699.
\bibitem{Freedman}
M.~H.~Freedman, \emph{The topology of four-dimensional manifolds},
J. Differential Geom. \textbf{17} (1982), 357-453.
\bibitem{Gabai}
D.~Gabai, \emph{Foliations and the topology of $3$-manifolds.~III},
J. Differential Geom. \textbf{26} (1987), 479-536.
\bibitem{Gompf}
R.~E.~Gompf,
\hyp{https://arxiv.org/abs/1110.1865}{Smooth embeddings with Stein
surface images}, J. Topol. \textbf{6} (2013), 915-944.
\bibitem{GompfActions}
R.~E.~Gompf,
\hyp{https://arxiv.org/abs/1705.06644}{Group actions, corks and exotic
smoothings of $\mathbb R^4$}, Invent. Math. \textbf{214} (2018),
1131-1168.
\bibitem{HaysPark}
C.~S.~Hays and B.~D.~Park,
\hyp{https://doi.org/10.1090/S0002-9947-08-04717-X}{Non-isotopic
symplectic surfaces in product $4$-manifolds},
Trans. Amer. Math. Soc. \textbf{360} (2008), no.~11, 5771-5788.
\bibitem{Larson}
K.~Larson, \hyp{https://arxiv.org/abs/1502.06834}{Surgery on tori in
the $4$-sphere}, Math. Proc. Cambridge Philos. Soc. \textbf{164}
(2018), 109-124.
\bibitem{LP}
F.~Laudenbach and V.~Po\'enaru,
\hyp{https://www.numdam.org/item/10.24033/bsmf.1741.pdf}{A note on
$4$-dimensional handlebodies}, Bull. Soc. Math. France
\textbf{100} (1972), 337-344.
\bibitem{LS}
T.~Lidman and S.~Sivek,
\hyp{https://arxiv.org/abs/1410.0303}{Contact structures and reducible
surgeries}, Compos. Math. \textbf{152} (2016), 152-186.
\bibitem{MPvL}
M.~L.~Macasieb, K.~L.~Petersen and R.~M.~van Luijk,
\hyp{https://arxiv.org/abs/0902.2195}{On character varieties of
two-bridge knot groups}, Proc. Lond. Math. Soc. (3)
\textbf{103} (2011), 473-507.
\bibitem{Smooth}
K.~Mann, \hyp{https://arxiv.org/abs/1709.03359}{Unboundedness of some
higher Euler classes}, Algebr. Geom. Topol. \textbf{20} (2020), 1221-1234.
\bibitem{McDuffSymington}
D.~McDuff and M.~Symington,
\hyp{https://arxiv.org/abs/dg-ga/9602002}{Associativity properties of the
symplectic sum}, Math. Res. Lett. \textbf{3} (1996), 591-608.
\bibitem{MS}
P.~Melvin and H.~Schwartz,
\hyp{https://arxiv.org/abs/1902.02840}{Higher order corks},
Invent. Math. \textbf{224} (2021), 291-313.
Numbering refers to \href{https://arxiv.org/pdf/1902.02840}{arXiv:1902.02840}.
\bibitem{Montesinos}
J.~M.~Montesinos, \hyp{https://doi.org/10.1093/qmath/34.2.171}{On twins in the four-sphere.~I},
Quart. J. Math. Oxford Ser. (2) \textbf{34} (1983), 171-199.
\bibitem{Neo}
C.~Neofytidis, \hyp{https://doi.org/10.1007/s00209-020-02485-w}{Virtual
Betti numbers of mapping tori of $3$-manifolds},
Math. Z. \textbf{296} (2020), 1691-1700.
\bibitem{Oer}
U.~Oertel, \hyp{https://arxiv.org/abs/math/0607444}{Mapping class
groups of compression bodies and $3$-manifolds}, arXiv:math/0607444.
\bibitem{Geom}
OpenAI, \hyp{https://github.com/openai/math/blob/231fff3d84657fd4e36282e32c099d048bbe6b68/preprints/Exotic-four-spheres-detected-by-Khovanov-homology-December-4-2026/paper.pdf}{Exotic
four-spheres detected by Khovanov homology}, preprint, December 4, 2026.
\bibitem{SmithBraids}
I.~Smith,
\hyp{https://doi.org/10.2140/pjm.2001.198.197}{Symplectic submanifolds
from surface fibrations}, Pacific J. Math. \textbf{198} (2001), no.~1,
197-205.
\bibitem{Suff}
M.~Suffczy\'nski,
\hyp{https://przyrbwn.icm.edu.pl/APP/PDF/98/a098z6p01.pdf}{Braids
for pretzel knots}, Acta Phys. Polon. A \textbf{98} (2000), 663-671.
\bibitem{Sym}
M.~Symington,
\hyp{https://doi.org/10.1016/S0166-8641(97)00197-1}{A new symplectic surgery: the $3$-fold sum},
Topology Appl. \textbf{88} (1998), 27-53.
\bibitem{Trace}
B.~S.~Trace,
\hyp{https://msp.org/pjm/1982/99-1/pjm-v99-n1-p13-s.pdf}{On attaching
$3$-handles to a $1$-connected $4$-manifold}, Pacific J. Math.
\textbf{99} (1982), no.~1, 175-181.
\bibitem{YasuiGenus}
K.~Yasui, \hyp{https://arxiv.org/abs/2501.18584}{Corks, exotic
$4$-manifolds and genus functions}, arXiv:2501.18584 (2025).
\bibitem{Yasui}
K.~Yasui, \hyp{https://arxiv.org/abs/1505.02551v4}{Corks, exotic
$4$-manifolds and knot concordance}, arXiv:1505.02551v4 (2017).
\end{thebibliography}
\end{document}